\documentclass[12pt, twoside, reqno]{amsart}
\calclayout
\usepackage[utf8]{inputenc}
\usepackage[T1]{fontenc}

\usepackage{amssymb,amscd,verbatim,color}
\usepackage[noabbrev,capitalize]{cleveref}
\newif\ifpaperfigures
\IfFileExists{tikz.sty}{\paperfigurestrue}{\paperfiguresfalse}
\ifpaperfigures
  \usepackage{tikz}
  \definecolor{orbitblue}{RGB}{27,83,142}
  \definecolor{orbitred}{RGB}{169,47,45}
\fi
\definecolor{orbitline}{gray}{0.42}
\definecolor{orbitshade}{gray}{0.88}

\providecommand{\mathscr}[1]{\mathcal{#1}}

\newtheorem{mainthm}{Theorem}

\theoremstyle{plain}
\newtheorem{theorem}{Theorem}[section]
\newtheorem*{theorem*}{Theorem}
\newtheorem{lemma}[theorem]{Lemma}
\newtheorem{proposition}[theorem]{Proposition}
\newtheorem{corollary}[theorem]{Corollary}
\newtheorem*{corollary*}{Corollary}

\newtheorem*{definition*}{Definition}

\newtheorem{conjecture}[theorem]{Conjecture}

\newtheoremstyle{claim}%
  {3pt}%
  {3pt}%
  {}%
  {0pt}%
  {\itshape}%
  {.}%
  {.5em}%
  {\thmname{#1}\thmnumber{ #2}\thmnote{ (#3)}}%
\theoremstyle{claim}
\newtheorem*{remark*}{Remark}
\newtheorem*{remarks*}{Remarks}
\newtheorem{remark}[theorem]{Remark}

\newtheorem{example}[theorem]{Example}

\newtheorem*{example*}{Example}
\newtheorem*{examples*}{Examples}

\theoremstyle{plain}

\newcommand{\proofend}{\hspace*{\fill}~$\Box$\\}

\newcommand{\ign}[1]{}

\def\1{\:\!}
\def\2{\;\!}

\def\im{\operatorname {im}}

\def\pt{\operatorname{pt}}

\def\Diffc0{\operatorname{Diff^c_0}}

\def\Sympc0{\operatorname{Symp^c_0}}

\def\End{\operatorname{End}}

\def\HF{\operatorname{HF}}

\def\H{\operatorname{H}}

\def\Sp{\operatorname{Sp}}

\def\Hom{\operatorname{Hom}}

\def\ord{\operatorname{ord}}

\def\C\P{\operatorname{CP}}

\def\ga{\alpha}

\def\gS{\Sigma}

\def\C\P{{\mathcal P}}

\def\C{\mathbb{C}}

\def\H{\mathbb{H}}

\def\P{\mathbb{P}}
\def\Q{\mathbb{Q}}
\def\R{\mathbb{R}}

\def\Z{\mathbb{Z}}

\def\SU{\operatorname{SU}}

\def\ddt0{\left. \frac{d}{dt} \right\vert_{t=0}}
\def\dds0{\left. \frac{d}{ds} \right\vert_{s=0}}
\def\ddt{\frac{d}{dt} }
\def\dds{\frac{d}{ds} }

\def\ni{\noindent}

\def\.{\mskip1mu}
\def\?{\mskip-1mu}

\def\id{\operatorname{id}}

\def\proof{\noindent {\it Proof. \;}}
\newcommand{\proofof}[1]{\ni {\it Proof of #1. }}

\newcommand{\Gr}{\operatorname{Gr}}
\newcommand{\QH}{\operatorname{QH}}
\newcommand{\CO}{\mathcal{CO}}

\newcommand{\Perf}{\operatorname{Perf}}

\newcommand{\HH}{\operatorname{HH}}
\newcommand{\OC}{\mathcal{OC}}

\newcommand{\Stab}{\operatorname{Stab}}
\newcommand{\Fuk}{\mathcal F}

\newcommand{\OP}{\mathbb{OP}}

\newcommand{\Cl}{\operatorname{Cl}}

\newcommand{\one}{\mathbf 1}

\title{Graded Quantum Cohomology and Lagrangian Branes}
\author{Andrea Piccirilli}
\address{Institut de math\'ematiques, Universit\'e de Neuch\^atel, Switzerland}
\email{andrea.piccirilli@unine.ch}

\begin{document}
\begin{abstract}
We show how the graded Frobenius algebra structure of quantum
cohomology can be used to determine the topology of monotone
Lagrangians, constrain their superpotentials and describe their
contribution to the Fukaya category.

Our approach relies on three features of quantum
cohomology:
homogeneous quantum units induce periodicity in the Floer cohomology of Lagrangians
and their covering spaces;
the Cardy relation links quantum factors to the Floer algebras of the branes
detecting them; 
and the cyclic symmetry induced by the grading corresponds geometrically to twisting
local systems by the Maslov character.

Combining periodicity with the Cardy relation, we prove the topological
version of a conjecture of Biran--Cornea for even-dimensional quadrics
under a weaker homological hypothesis, together with an odd-dimensional
analogue. More generally, we use periodicity to prove a Lagrangian analogue of
the Hopf invariant one theorem. From the grading symmetry, we obtain restrictions on
the topology of Lagrangians with large minimal Maslov number and
a criterion for the non-constancy of Lagrangian superpotentials.
This criterion depends only on the graded quantum algebra and requires
no semisimplicity assumption.

We also use the Cardy relation to show that every
non-zero field summand of the split-closed derived Fukaya category is
equivalent to the category of perfect modules over a nondegenerate
Clifford algebra.
Together with the grading symmetry, this shows that
$\mathbb{H}P^{m-1}$ split-generates the curvature-zero summand of
$\mathrm{Gr}(2,2m)$, which is invisible to monotone tori.
This yields homological mirror symmetry for $\mathrm{Gr}(2,2m)$ and,
together with the results of Castronovo--Gorsky--Simental--Speyer~\cite{CGSS},
for all Grassmannians of two-planes.
\end{abstract}

\maketitle
\tableofcontents

\section{Introduction}

A basic problem in symplectic topology is to determine which manifolds 
admit Lagrangian embeddings into a given symplectic manifold $(X,\omega)$. 
A related problem is to understand which of the Lagrangian submanifolds of~$(X,\omega)$, equipped with local systems, suffice to generate its Fukaya category. 
In this paper we study both problems through the graded Frobenius algebra
structure of quantum cohomology.

For example, we show that a closed connected Lagrangian $L$ in a smooth
complex quadric $Q^n$ with its monotone K\"ahler form is homeomorphic
to $S^n$ as soon as $H_1(L;\Z/n)=0$. Here $n\geq2$, and for odd
$n\geq5$ we assume that $L$ is spin (Theorem~\ref{main:BC}). More
generally, we prove a Lagrangian analogue of the Hopf invariant one
theorem (Theorem~\ref{main:hopf}).

In $Q^4\cong\Gr(2,4)$, the condition $H_1(L;\Z/4)=0$
also tells us what $L$ generates. Indeed, Theorem~\ref{main:BC}
identifies $L$ with the real form $\H\P^1$, up to shift in the
derived Fukaya category. Thus any such $L$ can replace $\H\P^1$
as a split-generator of the curvature-zero summand in the proof
of homological mirror symmetry for $\Gr(2,4)$.

For arbitrary $m\geq2$, every closed connected monotone Lagrangian
in~$\Gr(2,2m)$ with minimal Maslov number greater than~$4m-3$ has the integral
cohomology ring of the standard real form $\H\P^{m-1}$
(Corollary~\ref{cor:intro-Gr}). This same real form split-generates
the curvature-zero summand of the Fukaya category, which is invisible
to monotone tori. Identifying this generator is the key step in proving
homological mirror symmetry for $\Gr(2,2m)$ (Theorem~\ref{main:HMS}).

\subsection{From quantum cohomology to Lagrangian geometry}

Let $(X,\omega)$ be a closed monotone symplectic manifold and let
$K=(L,\rho)$ be a monotone Lagrangian brane. Our starting point is
the length-zero closed--open string map
\[
    \CO^0_K\colon\QH^*(X;\Lambda)\longrightarrow\HF^*(K,K),
\]
which is a unital algebra homomorphism. Here $L\subset X$ is a closed
connected spin monotone Lagrangian and $\rho$ is a rank-one local
system with valuation-zero holonomies over the complex Novikov field
$\Lambda$. We use three features of quantum cohomology.

\smallskip
\noindent\textbf{Periodicity from homogeneous units.}
An invertible homogeneous quantum class maps to an invertible Floer
class. Seidel elements \cite{AppSeidel97} are a natural source of such
quantum units. Multiplication by the Floer class induces periodicity
in $\HF^*(K,K)$ and, via the Oh spectral sequence \cite{Oh96},
constrains the cohomology of $L$. Extending the argument to covering
spaces \cite{Damian12} gives information about $\pi_1(L)$ as well. For example, this approach shows that every
monotone Lagrangian of minimal Maslov number $n+1$ in $\C\P^n$ is
homotopy equivalent to $\R\P^n$ \cite{AppKonstantinovSmith21}.

\smallskip
\noindent\textbf{The Frobenius pairing and the Cardy relation.}
The primitive idempotents $e$ of quantum cohomology give a decomposition
into factors $e\QH^*(X;\Lambda)$ and a corresponding decomposition of
the split-closed derived Fukaya category $D^\pi\Fuk(X)$ into orthogonal
summands. Sheridan also makes use of this decomposition in his work on Fano
hypersurfaces \cite{She16}. A brane $K$ has a non-zero component in
the summand associated to $e$ precisely when $\CO^0_K(e)\neq0$.
In this case, we say that $K$ \emph{detects} $e$. We say that $L$
detects $e$ if some brane $(L,\rho)$ does.

We call $e$ a \emph{field factor} if $e\QH^*(X;\Lambda)=\Lambda e$.
The Cardy relation compares two ways of cutting an annulus.
Up to sign, it equates the quantum pairing of two open--closed
images with a supertrace on Floer cohomology.
Combining this relation with the duality between the closed--open
and open--closed maps, we show that if $K$ detects a field
factor $e$, then $\CO^0_K(e)\HF^*(K,K)$ is a simple superalgebra
(Corollary~\ref{cor:field-factor-rigidity}).

\smallskip
\noindent\textbf{Grading symmetry and Maslov twisting.}
Write $N_X$ and $N_L$ for the minimal Chern number of $X$ and the
minimal Maslov number of $L$, respectively. For the grading symmetry
we assume $2\leq N_X<\infty$ and put $\eta=e^{\pi i/N_X}$. The
$\Z/2N_X$-grading defines an algebra automorphism
\[
    \sigma\colon\QH^*(X;\Lambda)\longrightarrow\QH^*(X;\Lambda),
    \qquad \sigma(x)=\eta^{|x|}x
\]
on homogeneous elements. Although primitive idempotents need not be
homogeneous, $\sigma$ permutes them. For each eigenvalue $w$ of
quantum multiplication by $c_1(X)$, let $Q_w(X)$ denote the corresponding
generalized eigenspace. Since $\sigma(c_1(X))=\eta^2c_1(X)$, we have
\[
    \QH^*(X;\Lambda)=\bigoplus_w Q_w(X),\qquad
    \sigma(Q_w(X))=Q_{\eta^{-2}w}(X).
\]

Assume that the inclusion
induces the trivial homomorphism $\pi_1(L)\to\pi_1(X)$. The Maslov
index then determines a character of order $2N_X/N_L$,
\[
    \chi_L\colon H_1(L;\Z)\longrightarrow\C^\times,
    \qquad \chi_L(\partial\beta)=\eta^{\mu_L(\beta)}.
\]
We show that twisting by the \emph{Maslov character} corresponds to
the grading automorphism (Theorem~\ref{prop:equivariance}). More precisely,
\[
    \CO^0_{(L,\rho\chi_L^j)}
    = S_\eta^j\circ\CO^0_{(L,\rho)}\circ\sigma^j,
\]
where $S_\eta^j$ is the degree-rescaling isomorphism between the
corresponding Floer algebras. Thus, if $(L,\rho)$ detects $e$, then
$(L,\rho\chi_L^j)$ detects $\sigma^{-j}(e)$. Neither the construction
of $\chi_L$ nor this identity requires an ambient Maslov cover.
Moreover, we do not need that quantum cohomology is semisimple, or that
there is an integrable system.

\subsection{Lagrangian topology}

Using periodicity, Biran--Cornea showed that a Lagrangian with
$H_1(L;\Z)=0$ in an even-dimensional quadric $Q^n$ is a
$\Z/2$-homology sphere \cite[Theorem~6.3.4]{BirCor09}. They observed
that all known examples are diffeomorphic to spheres and proposed
the following.

\begin{conjecture}[{Biran--Cornea~\cite[\S 6.3]{BirCor09}}]
\label{conj:BC}
Let $L\subset Q^n$ be a closed connected Lagrangian in a smooth complex
quadric of even complex dimension $n\geq2$, with its monotone K\"ahler
form. If $H_1(L;\Z)=0$, then $L$ is diffeomorphic to $S^n$.
\end{conjecture}

We prove the topological version of this conjecture under a weaker
homological hypothesis, together with an odd-dimensional analogue.

\begin{mainthm}\label{main:BC}
Let $n\geq2$, and let $L\subset Q^n$ be a closed connected Lagrangian,
where $Q^n$ carries its monotone K\"ahler form. If $n\geq5$ is odd,
assume that $L$ is spin. Then the following are equivalent.
\begingroup\renewcommand{\theenumi}{\roman{enumi}}
\renewcommand{\labelenumi}{\textup{(\theenumi)}}\begin{enumerate}
\item $H_1(L;\Z/n)=0$.
\item $L$ is monotone and $N_L=2n$.
\item $L$ is homeomorphic to $S^n$.
\end{enumerate}\endgroup
If these equivalent conditions hold, then $L$ is isomorphic to the
vanishing sphere in $D^\pi\Fuk(Q^n)$, up to shift, and without shift
if $n$ is odd. In particular, $L$ intersects every Lagrangian sphere
in $Q^n$, in at least two points if the intersection is transverse.
\end{mainthm}

The hypothesis $H_1(L;\Z/n)=0$ allows nontrivial integral first
homology of order coprime to $n$. Thus Theorem~\ref{main:BC} excludes,
for instance, Lagrangian embeddings of lens spaces $L(p,q)$ with
$p>1$ and $3\nmid p$, including $\R\P^3$, into $Q^3$. 
In dimensions $2,6,12$ and~$56$, 
in which it is known that~$S^n$ has only one smooth structure, 
we obtain the original smooth conjecture.%

The proof uses an invertible Floer class of degree~$n$ to induce
periodicity on covering spaces. For even~$n$, this class comes
from the integral quantum unit Poincar\'e dual to a maximal linear
subspace $\C\P^{n/2}\subset Q^n$. Biran--Cornea use the same class
modulo two to obtain $n$-periodicity
\cite[proof of Theorem~6.3.4]{BirCor09}.
For odd $n$, this argument breaks down because the quantum
cohomology of $Q^n$ is concentrated in even degrees and hence
contains no unit of degree $n$ \cite[cf.~Remark~6.3.5]{BirCor09}.
We obtain the required unit directly in Floer cohomology by using
the signed Cardy relation to show that the top-degree class $u$
satisfies $u\star u=\pm q\,1_L$.
Working over every characteristic allows us to recover the integral
topology of $L$ and rule out nontrivial fundamental groups.
Theorem~\ref{main:BC} follows from Theorem~\ref{thm:quadric-topological}
and Corollary~\ref{cor:quadric-uniqueness}.

In Theorem~\ref{main:BC}, adding the period $n$ to any degree
$0<j<n$ takes it into the vanishing range $n<j+n<N_L=2n$.
For a shorter period $a=N_L-n$ dividing~$N_L$, the multiples 
of~$a$ form the only orbit that avoids the vanishing range.
Under the hypotheses below, multiplication by a class of degree~$a$ 
identifies the successive surviving groups. Hence the cohomology
ring is a truncated polynomial ring on one generator, and the
Hopf invariant one theorem of Adams~\cite{Adams60} and a theorem 
of Adem~\cite[Theorem~2.2]{Adem53}
leave only the following possibilities.

\begin{mainthm}\label{main:hopf}
Let $L\subset X$ be a closed connected monotone Lagrangian of dimension
$n\geq2$ with $N_L>n+1$. Assume that $a:=N_L-n$ divides $N_L$, and
that $\QH^*(X;\Z[q,q^{-1}])$ contains a homogeneous unit of degree
$\pm a$ modulo $N_L$. If $a=2$, assume also that $L$ is spin. Then $L$
is simply connected and
\[
    H^*(L;\Z)\cong\Z[y]/(y^r),\qquad |y|=a,\quad r:=N_L/a.
\]
Moreover, one of the following holds.
\begingroup\renewcommand{\theenumi}{\roman{enumi}}
\renewcommand{\labelenumi}{\textup{(\theenumi)}}\begin{enumerate}
\item $r=2$, and $L$ is homeomorphic to $S^n$.
\item $a=2$, and $L$ is homotopy equivalent to $\C\P^{r-1}$.
\item $a=4$, and $L$ has the integral cohomology ring of $\H\P^{r-1}$.
\item $a=8$, $r=3$, and $L$ has the integral cohomology ring of $\OP^2$.
\end{enumerate}\endgroup
\end{mainthm}

All four cases occur. They are realized, respectively, by the vanishing
sphere in $Q^n$ for even $n$, the antidiagonal
$\C\P^k\subset\C\P^k\times\C\P^k$ for odd $k$, the quaternionic
projective space $\H\P^{m-1}\subset\Gr(2,2m)$, and the Cayley plane
$\OP^2\subset E_6/P_1$. Each is the fixed point set of an
antiholomorphic involution and has $N_L=2N_X$.
For $X=\Gr(2,2m)$ and $X=E_6/P_1$, we obtain stronger conclusions
in cases~(iii) and~(iv), see Corollary~\ref{cor:intro-Gr} and
Corollary~\ref{cor:Cayley}.

In case~(ii), if $X$ is Fano, we can show that $X$ is biholomorphic 
to $\C\P^m \times \C\P^m$ and determine the Pontryagin classes of~$L$.

\begin{corollary}\label{cor:intro-Fano-product}
Under the hypotheses of Theorem B with $a=2$, assume in addition that $X$ is a Fano manifold equipped with a monotone Kähler form.
Put $m=r-1=\frac12\dim L$. Then $m$ is odd, $X$ is biholomorphic
to $\C\P^m\times\C\P^m$, and
$$
    p(TL)=(1+y^2)^{m+1},
    \qquad y\ \text{a generator of } H^2(L;\Z).
$$
Moreover, for some integer $k\geq 0$, the manifolds $L\times\R^k$
and $\C\P^m\times\R^k$ are diffeomorphic.
For $m=1,3$, $L$ itself is diffeomorphic to $\C\P^m$,
and for $m=5,7$ it is homeomorphic to~$\C\P^m$.
\end{corollary}

We prove Corollary~\ref{cor:intro-Fano-product} in \S\ref{subsec:hopf}.

For Grassmannians of planes, the unit is the Schubert class
$\sigma_{11}$. Its restriction generates the cohomology of $L$ and
determines its first Pontryagin class. The classification of Kramer--Stolz
\cite{KramerStolz07} then gives smooth rigidity for $m=3$.
For $m=4$, we obtain it from the work of Basu--Kasilingam
\cite{BKHP} and Brumfiel \cite{Brumfiel}, together with an obstruction
of Ekholm--Kragh--Smith \cite{EKSExotic}. Moreover, $L$ is
homeomorphic to $\H\P^{m-1}$ for all $m$.

\begin{corollary}
\label{cor:intro-Gr}
Let $m\geq2$, and equip $\Gr(2,2m)$ with its standard Kähler form,
up to scaling. Let $L\subset\Gr(2,2m)$ be a closed connected
Lagrangian. Assume that $H_1(L;\Z/2m)=0$, or that $L$ is monotone
with $N_L>4m-3$. Then $L$ is simply connected, spin and monotone
with $N_L=4m$, and
$$
    H^*(L;\Z)\cong H^*(\H\P^{m-1};\Z),\qquad
    p_1(L)=\pm(2m-4)\,y,
$$
where $y$ generates $H^4(L;\Z)$. In fact, $L$ is homeomorphic
to $\H\P^{m-1}$, diffeomorphic to $\H\P^2$ for $m=3$, and diffeomorphic to
$\H\P^3$ for $m=4$.
\end{corollary}

For the proofs, see Theorem~\ref{thm:hopf} and Corollary~\ref{cor:Gr-HP}.

\subsection{Lagrangians with large minimal Maslov number}

Theorem B uses an integral unit of the ambient quantum cohomology. 
When working over~$\Lambda$, we can replace this assumption by the assumption 
that $L$ detects at least one field factor. 
The grading symmetry and the Cardy relation then produce an invertible class in the Floer algebra itself.

From now on we assume that each inclusion $L \subset X$ induces the
trivial homomorphism $\pi_1(L) \to \pi_1(X)$. In this and the next
subsection we also assume $2 \leq N_X < \infty$.

The action of $\sigma$ on primitive idempotents factors through
$\Z/N_X$. We denote by $\Stab(e)$ the stabilizer of $e$ in this group
and by $s(e)$ its order. The homogeneous units in the corresponding
orbit summand have precisely the degrees divisible by $2s(e)$
(Lemma~\ref{lem:orbit-units}).

Recall that a brane $K=(L,\rho)$ is called \emph{wide} if
$\HF^*(K,K)\cong H^*(L;\Lambda)$ as $\Z/N_L$-graded vector spaces.

\begin{mainthm}\label{main:gradable}
Let $L\subset X$ be a closed connected spin monotone Lagrangian of
dimension $n\geq2$ with $N_L>n$. Assume that a brane $K$ on $L$
detects a field factor. Then $K$ is wide.
\begingroup\renewcommand{\theenumi}{\alph{enumi}}
\renewcommand{\labelenumi}{\textup{(\theenumi)}}\begin{enumerate}
\item If $n$ is even, then $L$ is simply connected, $N_L=2N_X$ and
      $K$ detects precisely one full $\sigma$-orbit of field factors.
      If $s$ is the order of its stabilizer, then
      \[
          H^*(L;\C)\cong\C[y]/(y^{N_X/s}),\qquad |y|=2s=2N_X-n.
      \]
\item If $n$ is odd, then $N_L=2n$, $\pi_1(L)$ is finite and
      $H^*(L;\C)\cong H^*(S^n;\C)$. The brane $K$ detects a single
      field factor. If $N_X<2n$, then $N_X=n$ and this factor is
      fixed by $\sigma$.
\end{enumerate}\endgroup
Any two such branes detecting a common factor are isomorphic in
$D^\pi\Fuk(X)$ up to shift, and without shift in odd dimension.
In particular, their Lagrangians intersect.
\end{mainthm}

The proof of Theorem~\ref{main:gradable} uses that for $N_L>n$ the
degree-zero part of the Floer algebra of a non-zero brane is
one-dimensional. Maslov equivariance then forces the detected factors
to form a single orbit under the subgroup generated by
$\sigma^{2N_X/N_L}$. If one of these factors is a field, so are all
the others. The Cardy relation now gives semisimplicity of the Floer
algebra, and its grading yields the required periodicity
(Theorem~\ref{thm:gradable} and Corollary~\ref{cor:gradable-uniqueness}).%

The theorem applies to every non-zero brane with $N_L>n\geq2$ whenever
the zero sector $Q_0(X)$ is semisimple. Indeed, such a brane has
curvature zero and detects only factors in $Q_0(X)$. In part~(a),
$N_L=2N_X$ means that $\chi_L$ is trivial. When $X$ admits a $2N_X$-fold Maslov cover, this is equivalent to gradability
in the sense of Seidel \cite{Seidel00}.

Theorem~\ref{main:BC} determines the topology of $L$ in a quadric.
Conversely, we can recognize a quadric among Fano manifolds by
its Lagrangians. Let $X$ be a Fano manifold of complex dimension
$n\geq2$ with a monotone K\"ahler form. If $X$
contains a closed connected spin monotone Lagrangian~$L$ detecting a field
factor, with $N_L>n$ for odd $n$ or $N_L>3n/2$ for even~$n$, then
$X$ is biholomorphic to $Q^n$ and $L$ is homeomorphic to~$S^n$.
This follows by combining Theorem~\ref{main:gradable} with the theorem
of Kobayashi--Ochiai \cite{KobayashiOchiai73}
(Corollary~\ref{cor:quadric-characterization}).

\subsection{Lagrangian tori and superpotentials}

By Theorem~\ref{main:gradable}(a), if $n$ is even and $N_L>n$,
a brane on $L$ that detects a field factor~$e$ 
detects the entire $\sigma$-orbit of~$e$.
We next shall show that a brane on a monotone Lagrangian torus
can detect a field factor~$e$ only if $\Stab(e)$ is trivial
(Theorem~\ref{main:detection}(b)).

For a monotone Lagrangian torus $L$, counting disks of Maslov index
two with weights determined by the local system defines a regular
function, the \emph{superpotential},
$$
W_L\colon\mathcal X(L)=\Hom(H_1(L;\Z),\C^\times)\longrightarrow\C.
$$
The local systems with non-zero Floer cohomology are precisely its
critical points \cite{BirCor12,FOOO09}. For Novikov-valued local
systems we use the same function after extension of scalars.

\begin{mainthm}\label{main:detection}
Let $K=(L,\rho)$ be a monotone brane detecting a field factor $e$.
\begingroup\renewcommand{\theenumi}{\alph{enumi}}
\renewcommand{\labelenumi}{\textup{(\theenumi)}}\begin{enumerate}
\item For every $j\in\Stab(e)$, the twisted cohomology
      $H^*(L;\chi_L^j)$ is non-zero.
\item If $L$ is a torus, then $s(e)=1$, $N_L=2$, and $\rho$ is a
      nondegenerate critical point of $W_L$. In particular, $W_L$
      is nonconstant.
\end{enumerate}\endgroup
\end{mainthm}

Indeed, for $j\in\Stab(e)$ both $(L,\rho)$ and $(L,\rho\chi_L^j)$
detect $e$. The mixed Cardy relation forces the Floer cohomology
between them to be non-zero, giving~(a) (Corollary~\ref{thm:support}).
On a torus only the trivial rank-one local system has non-zero
cohomology. Since $N_L=2$ by Corollary~\ref{cor:degree-one-rigidity},
$\chi_L$ has order $N_X$, so the stabilizer is trivial.

More generally, let $L$ be a closed connected spin monotone Lagrangian
of positive dimension $n$ with torsion-free $H_1(L;\Z)$ and $H^*(L;\C)$
generated in degree one. The same disk count defines $W_L$. Its first
derivatives determine whether a brane is wide, and its Hessian determines
the Clifford relations in Floer cohomology. By
Corollary~\ref{cor:degree-one-rigidity}, detection of a field factor
by $K=(L,\rho)$ forces
$$
    H^*(L;\C)\cong H^*(T^n;\C),\qquad
    \HF^*(K,K)\cong\Cl_n(\Lambda).
$$
Moreover, $N_L=2$ and $\rho$ is a nondegenerate critical point of $W_L$.

Tonkonog asks whether the superpotential of every monotone Lagrangian
torus is nonconstant \cite[Hypothesis~3.2]{Tonkonog19}. We give a
criterion which depends only on the graded quantum algebra and is
independent of the quantum period.

\begin{mainthm}\label{main:vanishing}
Assume that every primitive idempotent fixed by $\sigma$ generates a field factor. 
Then every monotone Lagrangian torus in $X$ has nonconstant
superpotential.

More generally, let $L\subset X$ be a closed connected spin monotone
Lagrangian of positive dimension with torsion-free $H_1(L;\Z)$ and
$H^*(L;\C)$ generated in degree one. Then $W_L$ is nonconstant and
$N_L=2$. Moreover, for every tame almost complex structure $J$, every
point of $L$ lies on the boundary of a $J$-holomorphic disk of Maslov
index two.
\end{mainthm}

If $W_L$ were constant, the identity $W_L(\rho\chi_L)=\eta^2W_L(\rho)$
would force $W_L=0$. Every brane on $L$ would then be wide, with local
supercommutative Floer algebra. By Proposition~\ref{prop:wide-support},
each detects a unique primitive idempotent, constant on each connected
component of the critical locus. Here the critical locus is all of
$\mathcal X(L)$, which is connected. 
Thus all branes would detect the same idempotent $e$.
Maslov equivariance would then give $\sigma(e)=e$,
yet $e$ could not generate a field factor by
Corollary~\ref{cor:degree-one-rigidity}.
Thus, if every primitive idempotent fixed by $\sigma$
generates a field factor, then $W_L$ is nonconstant
and hence $N_L=2$ (Theorem~\ref{thm:vanishing-potential}).
The statement about disks follows by compactness.

Since every $\sigma$-fixed primitive idempotent belongs to $Q_0(X)$,
the hypothesis of Theorem~\ref{main:vanishing} is satisfied whenever
$Q_0(X)$ is split semisimple. It is also satisfied if $\sigma$ fixes
no primitive idempotent, for instance in the presence of a homogeneous
quantum unit of nonzero degree modulo $2N_X$.

Theorem~\ref{main:vanishing} applies, in particular, to
$X_m=\Gr(2,2m)\times V_m$, where $m\geq2$ and $V_m$
is a smooth cubic hypersurface of dimension $2m+1$, with the forms
scaled to have the same monotonicity constant. Here $Q_0(X_m)$ is
nonsemisimple and quantum cohomology has no homogeneous unit of
degree two (Corollary~\ref{cor:cubic-products}).

\subsection{Field summands and homological mirror symmetry}

We now pass from the Floer cohomology of individual branes to the
structure of the split-closed derived Fukaya category. The Cardy
relation gives the simplicity of the Floer algebra associated to a
field factor. The parity of the Floer trace then determines its
graded Morita equivalence class.

\begin{mainthm}\label{main:field}
Let $X$ be a closed monotone symplectic manifold of dimension $2n$
and let $e$ be a field factor of $\QH^*(X;\Lambda)$. If
$eD^\pi\Fuk(X)\neq0$, there is a $\Z/2$-graded $\Lambda$-linear
equivalence
\[
    eD^\pi\Fuk(X)\simeq\Perf(\Cl_n),
\]
where the right-hand side is the category of perfect modules over
a nondegenerate Clifford algebra on $n$ generators over $\Lambda$.
Every non-zero object split-generates this summand and has formal
$A_\infty$-endomorphism algebra.
\end{mainthm}

Theorem~\ref{main:field} follows from Lemma~\ref{lem:field} and
Theorem~\ref{thm:field-rigidity}. Combined with Maslov equivariance
for $2\leq N_X<\infty$, it shows that a single brane detecting a field
factor, together with its Maslov twists, split-generates the summands
of the entire $\sigma$-orbit (Corollary~\ref{cor:orbit-generation}).

We now consider $D^\pi\Fuk(\Gr(2,2m))_0$, the curvature-zero summand of $\Gr(2,2m)$, and show that it is
split-generated by the real form $\H\P^{m-1}$ of Corollary~\ref{cor:intro-Gr}. The $m$ field factors of the zero
sector form a single $\sigma$-orbit with stabilizer of order two.
By Theorem~\ref{main:detection}, no monotone torus detects any of
them. On the other hand, $\H\P^{m-1}$ has minimal Maslov number $4m$,
so the brane with trivial local system is wide and has curvature zero.
It therefore detects at least one of these factors and hence, by
Theorem~\ref{main:gradable}, all of them. Theorem~\ref{main:field}
now gives
\[
    D^\pi\Fuk(\Gr(2,2m))_0\simeq\Perf(\Lambda)^{\oplus m},
\]
with $\H\P^{m-1}$ as a split-generator (Corollary~\ref{cor:Gr-zero}).

Castronovo--Gorsky--Simental--Speyer proved homological mirror symmetry
for $\Gr(2,n)$ with $n$ odd \cite[Theorem~7.2]{CGSS}. Their argument
uses two facts: quantum multiplication by $c_1$ has simple spectrum,
and every critical point of the mirror superpotential lies in a
cluster chart. For $\Gr(2,2m)$ both properties fail precisely at zero.
Their argument therefore applies at every non-zero eigenvalue. The remaining
case is the curvature-zero summand, which we described above.

\begin{mainthm}\label{main:HMS}
Let $m\geq2$, and let $W$ be the Landau--Ginzburg model of
Marsh--Rietsch for $\Gr(2,2m)$ \cite{MarshRietsch20}, normalized as
in \S\ref{subsec:Gr-HMS}. For every $\lambda\in\Lambda$ there is a
$\Z/2$-graded $\Lambda$-linear equivalence
\[
D^\pi\Fuk(\Gr(2,2m))_\lambda
    \simeq D^\pi_{\mathrm{Sg}}(W^{-1}(\lambda)).
\]
Here $D^\pi_{\mathrm{Sg}}$ denotes the idempotent completion of the
category of singularities. The summand with $\lambda=0$ is
split-generated by $\H\P^{m-1}$.
For every non-zero eigenvalue $\lambda$ of quantum multiplication by
$c_1$, the corresponding summand is split-generated by a monotone
Lagrangian torus with a local system.
\end{mainthm}

We prove Theorem~\ref{main:HMS} in \S\ref{subsec:Gr-HMS}
(Theorem~\ref{thm:Gr-HMS}).
Together with \cite[Theorem~7.2]{CGSS}, this gives homological mirror
symmetry for every Grassmannian of two-planes $\Gr(2,n)$ with $n\geq3$.

\subsection*{Statement on the use of LLMs}
Large language models were used during the preparation of this
manuscript to search and compare the literature and to verify
computations. The author assumes full responsibility for all the mathematical content. 

\subsection*{Acknowledgements}

The author warmly thanks his PhD advisor Felix Schlenk for the support and for the many questions and comments. Moreover, he would like to thank Mohammed Abouzaid and Paul Biran for insightful discussions and their interest in his work.

\section{Floer-theoretic preliminaries}
\label{sec:algebra-formalism}

We collect the Floer-theoretic constructions
used throughout the paper. We first establish
our conventions and recall how the closed--open
string map relates the decomposition of quantum
cohomology to that of the Fukaya category.
We then describe the pearl model and Floer
cohomology with local coefficients.
Finally, we recall the Cardy relation and derive
some consequences for the structure of Floer
algebras.

\subsection{Coefficients and branes}
\label{subsec:novikov-fields}

For a field $\mathbb K$, we denote by
$\Lambda_{\mathbb K}$ the universal Novikov field
\[
    \Lambda_{\mathbb K}:=
    \left\{
        \sum_{j=0}^{\infty}a_jT^{\lambda_j}
        \ \middle|\
        a_j\in\mathbb K,\ 
        \lambda_j\in\R,\ 
        \lambda_j<\lambda_{j+1},\
        \lambda_j\to+\infty
    \right\},
\]
allowing finite sums as well.
Unless otherwise specified, we work over
$\Lambda:=\Lambda_{\C}$.
We write $\nu$ for its lowest-exponent valuation,
$\Lambda_0$ for the valuation ring, $\Lambda_+$
for the maximal ideal and
$\operatorname{red}\colon\Lambda_0\to\C$
for reduction modulo $\Lambda_+$.
The field $\Lambda$ is algebraically closed
\cite[Lemma~A.1]{FOOO10}.

Extension of scalars from $\Lambda_0$ to $\Lambda$
is exact, so for any complex $C$ of
$\Lambda_0$-modules we have
\[
    H^*(C\otimes_{\Lambda_0}\Lambda)
    \cong H^*(C)\otimes_{\Lambda_0}\Lambda.
\]
Moreover, a map between finite free
$\Lambda_0$-modules is an isomorphism if its
reduction modulo $\Lambda_+$ is an isomorphism.

Throughout, $(X,\omega)$ is a closed monotone
symplectic manifold, i.e.,
there exists $\lambda>0$ such that
\[
\omega(A) = \lambda c_1(X)(A)
\qquad\text{for all } A \in \pi_2(X).
\]
We assume that the inclusion
of each Lagrangian under consideration induces
the trivial homomorphism
$\pi_1(L)\to\pi_1(X)$, so that monotone Floer
theory is defined for pairs of such Lagrangians
\cite[Remark~1.8(iii)]{Smi25}. It ensures the monotonicity of mixed
Floer operations and will also be used in the
construction of the Maslov character.

We write $N_X$ and $N_L$ for the minimal Chern
number of $X$ and the minimal Maslov number of
$L$, respectively. We take $X$ connected and all periods positive and finite when used as grading moduli.

We denote by $\Fuk(X)$ the $\Z/2$-graded
monotone Fukaya category over $\Lambda$.
Its objects are branes $K=(L,\rho)$, where $L$
is a closed, connected, oriented, spin, monotone
Lagrangian and
\[
    \rho\colon H_1(L;\Z)\longrightarrow\Lambda_0^\times
\]
is a rank-one local system with valuation-zero
holonomies. We fix a spin structure on each $L$
and use the associated relative spin structure
with zero background class. Therefore, all quantum
module actions and closed--open and open--closed
string maps are taken with respect to the
untwisted quantum cohomology of $X$.
We do not consider bounding cochains.

The curvature $w(K)\in\Lambda$ of a brane
$K=(L,\rho)$ is obtained by counting Maslov-two
disks with weights determined by $\rho$.
In particular, $w(K)=0$ if $N_L>2$.
We write $\Fuk(X)_w$ for the subcategory of
branes of curvature $w$ and $D^\pi\Fuk(X)$
for the split-closed derived Fukaya category.
A brane $K$ is called \emph{non-zero} if
$\HF^*(K,K)\neq0$.

For the arguments over arbitrary coefficient
fields, we use the integral Floer and pearl
constructions with trivial local systems.
For spin Lagrangians, the signed operations
are defined over $\Z[t,t^{-1}]$, with $|t|=N_L$.
The corresponding operations over
$\Lambda_{\mathbb K}$ are obtained by change
of coefficients at chain level, sending $t$
to the Novikov monomial corresponding to
the area of a disk of Maslov index $N_L$.
In characteristic two, with $N_L\geq2$, neither orientability
nor spin is required; when $L$ is spin, the
construction agrees with reduction modulo
two of the signed integral construction.
For these constructions and their compatibility
with coefficient changes, we refer to
\cite{Zap15}.

It is sometimes convenient to work with coefficients in the group ring of relative homology classes. In
that case, we recover the operations for the brane $(L,\rho)$ by mapping a class $B$ to
$T^{\omega(B)}\rho(\partial B)$. Since this is multiplicative in $B$, it is compatible with the breaking
of trajectories. We use the same spin structure to define the product, the module action and the PSS map.
Whenever $N_L$ is finite and we want to keep track of the grading, the quantum variable $q$ is mapped to $t^{2N_X/N_L}$.

\subsection{Closed--open string maps and quantum summands}
\label{subsec:CO-OC}
\label{subsec:categorical-CO}

We work with the uncurved $A_\infty$-structures
on the fixed-curvature subcategories $\Fuk(X)_w$,
obtained by suppressing their common scalar curvature.
In categorical constructions, we regard $\Fuk(X)$
as their orthogonal direct sum.

For an $A_\infty$-category $\mathcal G$, write
$CC^*(\mathcal G)$ for its Hochschild
cochain complex and $\delta$ for its differential.
A cochain $\varphi=(\varphi^k)_{k\geq0}$ consists
of multilinear maps on composable Floer morphisms.
Its length-zero component assigns an endomorphism
to each object. We denote its cohomology by
$\HH^*(\mathcal G)$, with the usual cup product.

In the topological A-model of string theory, quantum cohomology describes
the closed string sector, while Lagrangian Floer cohomology describes
the open string states between branes.

Quantum cohomology acts centrally on the Fukaya
category through the closed--open string map,
a unital algebra homomorphism
\[
    \CO\colon\QH^*(X;\Lambda)
    \longrightarrow\HH^*(\Fuk(X)).
\]
For a full $A_\infty$-subcategory
$\mathcal G\subset\Fuk(X)$, we obtain
a map $\CO_{\mathcal G}\colon\QH^*(X;\Lambda)
    \to\HH^*(\mathcal G)$ by restriction.
At chain level, the component $\CO^k_{\mathcal G}$
takes $k$ composable Floer morphisms as inputs.

For an object $K$ of $\mathcal G$, evaluation
of the length-zero component at $K$ gives
an algebra homomorphism. The composition
\[
\underbrace{\QH^*(X;\Lambda)
    \xrightarrow{\CO_{\mathcal G}} \HH^*(\mathcal G)
    \xrightarrow{\operatorname{ev}_K} \HF^*(K,K)}_{\CO_K^0}
\]
is the \emph{length-zero closed--open string map}.
In particular, if $\CO_K^0(x)\neq0$ for some
$K\in\mathcal G$, then $\CO_{\mathcal G}(x)\neq0$.

The length-zero map is compatible with Floer
composition: for homogeneous classes
$x\in\QH^*(X;\Lambda)$ and
$a\in\HF^*(K_0,K_1)$, we have
\begin{equation}
\label{eq:quantum-action-morphisms}
    \CO^0_{K_1}(x)\circ a
    =(-1)^{|x||a|}\,a\circ\CO^0_{K_0}(x).
\end{equation}
Therefore, the image of $\CO_K^0$ lies in the
graded center of $\HF^*(K,K)$.
Moreover, if a quantum class acts on $K_0$
and $K_1$ by distinct scalars, then
$\HF^*(K_0,K_1)=0$.

\medskip

For $w\in\Lambda$, let $Q_w(X)$ denote the
generalized $w$-eigenspace of quantum multiplication
by $c_1(X)$.
Since $\QH^*(X;\Lambda)$ is a finite-dimensional
supercommutative algebra over an algebraically
closed field, we have
$$
\QH^*(X;\Lambda)=\bigoplus_w Q_w(X),
$$
where each non-zero $Q_w(X)$ is a unital ideal.
In particular, $Q_0(X)$ is the generalized
zero eigenspace. The curvature identity
\cite[Lemma~2.7]{She16} states that
\[
    \CO_K^0(c_1(X))=w(K)\,\one_K.
\]
Therefore, for a brane of curvature $w$,
the length-zero map factors through $Q_w(X)$:
on every other summand $c_1(X)-w$ is invertible,
whereas its closed--open image vanishes.
More generally, if $\mathcal G\subset\Fuk(X)_w$,
then $\CO_{\mathcal G}$ vanishes on $Q_{w'}(X)$
for $w'\neq w$, and induces a unital algebra
homomorphism
\[
    \CO_{\mathcal G}\colon
    Q_w(X)\longrightarrow\HH^*(\mathcal G)
\]
\cite[Proposition~2.9]{She16}.
Quantum cohomology further decomposes into local
algebras
\[
    \QH^*(X;\Lambda)
    =\bigoplus_e e\QH^*(X;\Lambda),
\]
where $e$ runs over the primitive idempotents.
We call $e\QH^*(X;\Lambda)$ a \emph{field factor}
if it equals $\Lambda e$.
All idempotents are even. We also refer to the
corresponding primitive idempotent $e$ as a field
factor when no confusion is possible.

We say that a brane $K$ \emph{detects} a primitive
idempotent $e$ if $\CO_K^0(e)\neq0$, and write
\[
    \mathcal D(K):=
    \{e\text{ primitive}\:|\:\CO_K^0(e)\neq0\}.
\]
If $K$ has curvature $w$, then $\mathcal D(K)$
consists of primitive idempotents of~$Q_w(X)$.
Since $\CO_K^0$ is unital, $\mathcal D(K)$ is
nonempty precisely when $K$ is non-zero.

For a quantum idempotent $e$, we write
\[
    \theta_e:=\langle e,e\rangle_X
    =\langle\one_X,e\rangle_X.
\]
If $e\QH^*(X;\Lambda)=\Lambda e$, then
$\theta_e\neq0$ by nondegeneracy of the
quantum Poincar\'e pairing.

\medskip

By Morita invariance of Hochschild cohomology,
the closed--open string map extends to the
split-closed pretriangulated envelope via
the canonical identification
\[
    \HH^*(\Fuk(X)_w)
    \cong
    \HH^*(\Pi\operatorname{Tw}\Fuk(X)_w).
\]
We use the same notation for the extended
closed--open map and its length-zero components.
Hochschild cohomology of a derived Fukaya category
is understood with respect to its $A_\infty$-enhancement.
Here $\operatorname{Tw}$ denotes the category of
twisted complexes and $\Pi$ its split closure.

An idempotent $e\in Q_w(X)$ determines a summand
$eD^\pi\Fuk(X)_w$ consisting of the objects $K$
satisfying $\CO_K^0(e)=\one_K$.
For any object $K$ of curvature $w$, the class $\CO_K^0(e)\in\HF^0(K,K)$
is a central idempotent, and we denote by $K^e:=(K,\CO_K^0(e))$
the corresponding object of the split closure.
Thus $K^e$ belongs to $eD^\pi\Fuk(X)_w$ and,
for primitive $e$, is non-zero precisely when
$K$ detects $e$.
For objects $K,K'$ of curvature $w$, splitting the
idempotents yields
\[
    \HF^*(K^e,K'^e)
    =\CO_{K'}^0(e)\circ\HF^*(K,K')\circ\CO_K^0(e).
\]
By \eqref{eq:quantum-action-morphisms}, this is
precisely the image of the action of $e$ on
$\HF^*(K,K')$. In particular,
\[
    \HF^*(K^e,K^e)=\CO_K^0(e)\HF^*(K,K).
\]
An orthogonal decomposition $e=\sum_i e_i$
induces an orthogonal decomposition
\[
    eD^\pi\Fuk(X)_w
    \simeq\bigoplus_i e_iD^\pi\Fuk(X)_w.
\]
In particular,
\[
    D^\pi\Fuk(X)_w
    \simeq\bigoplus_e eD^\pi\Fuk(X)_w,
    \qquad
    K\cong\bigoplus_e K^e,
\]
where $e$ runs over the primitive idempotents
of $Q_w(X)$.
We refer to \cite[Appendix~A.1]{SmithHH}
for the construction of this decomposition.
When the curvature is understood, we simply write
$eD^\pi\Fuk(X)$.

For a full subcategory $\mathcal G\subset\Fuk(X)_w$,
let $\mathcal G^e$ denote the full subcategory
of the split-closed envelope on the objects
$K^e$, $K\in\mathcal G$.

A collection of objects split-generates a
triangulated category if every object can be
obtained from them by shifts, cones, finite
direct sums and direct summands.
We use the following version of the
split-generation criterion of Abouzaid--Sheridan~\cite{Abouzaid10,She16},
formulated in this generality in
\cite[Theorem~A.4]{SmithHH}.

\begin{proposition}
\label{prop:generation}
Let $e\in Q_w(X)$ be an idempotent, and let
$\mathcal G$ be a full $A_\infty$-subcategory of
$e\Pi\operatorname{Tw}\Fuk(X)_w$.
If the restricted closed--open string map
\[
    \CO_{\mathcal G}\colon
    e\QH^*(X;\Lambda)
    \longrightarrow\HH^*(\mathcal G)
\]
is injective, then $\mathcal G$ split-generates
$eD^\pi\Fuk(X)_w$.
\end{proposition}

Therefore, if $\mathcal G\subset\Fuk(X)_w$
and $\CO_{\mathcal G}$ is injective on
$e\QH^*(X;\Lambda)$, then the objects $K^e$,
$K\in\mathcal G$, split-generate
$eD^\pi\Fuk(X)_w$. The proposition also applies if the objects of $\mathcal{G}$ are only retracts $Y=(T,p)$ of twisted complexes.
Indeed, we can replace $Y$ by the twisted complex
\[
\mathrm{Cone}(1-p\colon T\to T)\cong Y\oplus Y[1],
\]
which still belongs to the summand corresponding to $e$. This does not change the split closure of $\mathcal{G}$, and therefore, by Morita invariance, it does not change
its Hochschild cohomology; see \cite[Appendix~A]{SmithHH}.

\subsection{Pearl models and degree counting}
\label{subsec:pearl}

Let $K=(L,\rho)$ be a monotone brane.
We compute its self-Floer cohomology using
the positive pearl complex of Biran--Cornea
\cite{BirCor07}, with the holonomy weights
determined by $\rho$ inserted in the disk
counts.

The pearl complex is a finite free complex $(C^*_{\mathrm{Morse}}(L)\otimes\Lambda_0,d)$
over $\Lambda_0$, with differential
\[
    d:=d_{\mathrm{Morse}}
      +\sum_{j\geq1}T^{j\lambda_L}d_j, \qquad
      |d_j|=1-jN_L,
\]
where $\lambda_L$ is the symplectic area
corresponding to Maslov index $N_L$.
The operator $d_j$ counts pearly trajectories
of total Maslov index $jN_L$, with their
holonomy weights. Reduction modulo $\Lambda_+$ recovers the
classical Morse complex, while extension
of scalars to $\Lambda$ computes $\HF^*(K,K)$.

Although our categorical statements use
only the $\Z/2$-grading, we retain the
classical degrees on the underlying
Morse complexes.
In a model whose operations are decomposed
according to relative disk classes, the
contribution of a class $\beta$ to the
operation $\mu^k$ has degree
\[
    |\mu^k_\beta|=2-k-\mu_L(\beta).
\]
Similarly, the $\beta$-contribution to
the length-zero closed--open string map has $|(\CO_K^0)_\beta|=-\mu_L(\beta)$.
In particular, these operations respect
the grading modulo $N_L$.

The decomposition by Maslov index yields
the Oh spectral sequence
\cite{Oh96}.
To keep this filtration distinct from
the Novikov valuation filtration, one
may introduce a formal variable $t$ of
degree $N_L$ and consider the differential
\[
    d_t:=d_{\mathrm{Morse}}+\sum_{j\geq1}t^jd_j
\]
on
$C^*_{\mathrm{Morse}}(L)\otimes\Lambda[t,t^{-1}]$.
The filtration by Laurent exponents at least $p$ (as $p$ varies) is finite
in each total degree and yields a
multiplicative spectral sequence with
first page
\[
    E_1\cong H^*(L;\Lambda)\otimes\Lambda[t,t^{-1}].
\]
Specializing $t=T^{\lambda_L}$ recovers
the Floer complex, with its grading
modulo $N_L$. In total degree $d$, this is an isomorphism onto the component of degree $d\bmod N_L$ since the exponent $(d-i)/N_L$ is unique for each contributing Morse degree $i$ and its weight is invertible.
The first differential is induced by
$d_1$, and the $r$-th differential
changes the classical degree by
$1-rN_L$.

We call $K$ \emph{wide} if
\[
    \HF^*(K,K)\cong H^*(L;\Lambda)
\]
as $\Z/N_L$-graded vector spaces.

The classical degree decomposition allows us
to identify the length-zero closed--open string map
with classical restriction in degrees below
the minimal Maslov number.

The quantum module structure of Biran--Cornea
induces a unital algebra homomorphism
\[
    \QH^*(X;\Lambda)\longrightarrow\HF^*(K,K),
    \qquad a\longmapsto a\bullet1_L.
\]
Under the module-compatible PSS
identification \cite{Zap15}, this agrees
with the length-zero closed--open string map
$\CO_K^0$ of Section~\ref{subsec:CO-OC}.
The zero-energy part of the quantum
module action is the classical action
\[
    a\bullet_0 b=i_L^*(a)\smile b.
\]
If $x\in H^a(X;\C)$ with $a<N_L$, every
positive-Maslov contribution to $\CO_K^0(x)$
vanishes by degree counting.
Thus $\CO_K^0(x)$ is represented by
the classical restriction of $x$:
\[
    \CO_K^0(x)=[i_L^*(x)]_{\mathrm{Floer}},
    \qquad |x|<N_L.
\]
In particular, if $i_L^*(x)=0$ in classical
cohomology, its Morse representative is
the differential of a cochain of degree
$a-1$.
The Floer differential of this cochain
has no positive-Maslov contributions,
so $\CO_K^0(x)=0$.

By filtered homological perturbation, the pearl model transfers to
$H^*(L;\C)\otimes\Lambda_0$, with differential of positive energy and product
reducing to the classical cup product. We will repeatedly use the following
form of the wide/narrow criterion of Biran--Cornea \cite{BirCor09}.

\begin{lemma}
\label{lem:wide}\label{lem:filtered-generation}
Let $K=(L,\rho)$ be a monotone brane.
\begingroup\renewcommand{\theenumi}{\alph{enumi}}
\renewcommand{\labelenumi}{\textup{(\theenumi)}}\begin{enumerate}
\item If homogeneous algebra generators of $H^*(L;\C)$ admit filtered
Floer cocycle lifts, then $K$ is wide and these lifts generate $\HF^*(K,K)$.
Conversely, if $K$ is wide, the transferred differential vanishes and
filtered lifts of classical generators generate its Floer algebra.
\item If $H^*(L;\C)$ is generated in degrees at most $\ell$, where
$\ell\geq1$, and $N_L>\ell+1$, then every brane
on $L$ is wide of curvature zero.
\end{enumerate}\endgroup
\end{lemma}

\proof
For (a), the products of the cocycle lifts corresponding to a classical
monomial basis are cocycles and reduce to that basis. Therefore, they form
 a basis of the transferred module over $\Lambda_0$, forcing its differential
 to vanish. On the other hand, wideness forces the transferred differential to
vanish by dimension counting after extension to $\Lambda$; the same basis
argument gives multiplicative generation. For (b), the degree of the
Maslov-$jN_L$ contribution to the transferred differential is $1-jN_L$.
Therefore, all classical generators are cocycles, and (a) applies. Since $N_L>\ell+1\geq2$, there are no disks of Maslov
index two, so the curvature is zero.
\proofend

\subsection{Twisted cohomology and local systems}
\label{subsec:twisted-cohomology}

We recall some facts about cohomology with local
coefficients which will be used to obtain
Floer-orthogonal branes supported on the same
Lagrangian.

For a rank-one local system over a commutative ring $R$, write
$\xi:H_1(L;\Z)\to R^\times$ for its holonomy and $H^*(L;\xi)$ for its
cohomology. More explicitly, if $\widetilde L$ denotes the
universal cover of $L$, the twisted cochain
complex can be written as
\[
    C^*(L;\xi)
    =
    \operatorname{Hom}_{\Z[\pi_1(L)]}
    (C_*(\widetilde L;\Z),R_\xi),
\]
where $\pi_1(L)$ acts on $R_\xi$ through $\xi$.
Using a finite CW decomposition of $L$, we
obtain a finite free cochain complex over $R$.
  We call $\xi$ \textit{acyclic} if $H^*(L;\xi)=0$. 
For two rank-one local systems $\rho,\rho'$
over $R$, their relative local system is
\[
    \operatorname{Hom}(R_\rho,R_{\rho'})
    \cong R_{\rho^{-1}\rho'}.
\]
For a valuation-zero
local system $\rho$, denote its residue by $\bar\rho$. For a finite cellular
cochain model, we obtain
\[
 C^*(L;\rho)\otimes_{\Lambda_0}\C\cong C^*(L;\bar\rho).
\]

\begin{lemma}
\label{lem:twisted-torus}
Let $L\cong T^k\times Y$ with $Y$ simply connected. Then every nontrivial
complex rank-one local system on $L$ is acyclic.
\end{lemma}
\proof
Let $\gamma_1,\ldots,\gamma_k$ be the standard generators
of $\pi_1(T^k)$, and set $\lambda_i:=\xi(\gamma_i)$.
Writing $V:=H^1(T^k;\C)$ and denoting by $x_i$ the
basis dual to the $\gamma_i$, the twisted cellular
cochain complex of $T^k$ is the Koszul complex
\[
    \left(\bigwedge\nolimits^* V,\theta_\xi\wedge-\right),
    \qquad
    \theta_\xi:=\sum_{i=1}^k(\lambda_i-1)x_i.
\]
Since $\xi$ is nontrivial, $\theta_\xi\neq 0$.
Choose $v\in V^\vee$ such that $v(\theta_\xi)=1$.
The identity
\[
    \iota_v(\theta_\xi\wedge-)
    +(\theta_\xi\wedge-)\iota_v
    =\mathrm{id}
\]
shows that contraction with $v$ defines a contracting
homotopy.

Since $Y$ is simply connected, every rank-one local
system on $L\cong T^k\times Y$ is pulled back from $T^k$.
Therefore, by the twisted K\"unneth formula,
\[
    H^*(L;\xi)
    \cong H^*(T^k;\xi)\otimes_\C H^*(Y;\C)=0,
\]
proving the claim.
\proofend

\begin{lemma}
\label{lem:filtered-orthogonality}
Let $K=(L,\rho)$ and $K'=(L,\rho')$ be branes
of equal curvature supported on the same
monotone Lagrangian $L$.
If
\[
    H^*(L;\bar\rho^{-1}\bar\rho')=0,
\]
then $\HF^*(K,K')=0$.
\end{lemma}
\proof
Choose a positive-energy Floer model $(C,d)$ for
$CF^*(K,K')$ over $\Lambda_0$, whose zero-energy
differential is the classical differential with
coefficients in the relative local system
$\rho^{-1}\rho'$. Since $K$ and $K'$ have equal
curvature, we have $d^2=0$.

Reducing modulo $\Lambda_+$, we obtain the classical
cochain complex with coefficients in
$\xi=\bar\rho^{-1}\bar\rho'$. By assumption, this
complex is acyclic and hence admits a contracting
homotopy $\bar h$.

Choose a degree $-1$ lift $h$ of $\bar h$ and set
$P:=dh+hd$. Since $P$ reduces to the identity modulo
$\Lambda_+$ and $C$ is finite free over $\Lambda_0$,
the endomorphism $P$ is invertible. Moreover, $d^2=0$
implies that $P$ commutes with $d$, and hence
\[
    d(hP^{-1})+(hP^{-1})d
    =(dh+hd)P^{-1}=\mathrm{id}.
\]
Therefore, $(C,d)$ is contractible. By extending scalars to
$\Lambda$, the claim $HF^*(K,K')=0$ follows.
\proofend

In particular, by Lemma~\ref{lem:twisted-torus},
two branes of equal curvature supported on the
same monotone torus have vanishing Floer
cohomology between them if their local systems
have distinct reductions.

\subsection{Floer trace and the Cardy relation}
\label{subsec:cardy-tools}

We recall the Frobenius structures on quantum and
Floer cohomology and their compatibility with the
closed--open and open--closed string maps.
These structures allow us to relate the algebraic
properties of quantum factors to those of the
Floer algebras of their detecting branes.

For a full subcategory $\mathcal G\subset\Fuk(X)_w$,
write
\[
    \OC_{\mathcal G}\colon\HH_*(\mathcal G)
    \longrightarrow\QH^{*+n}(X;\Lambda),
    \qquad n=\tfrac12\dim_{\R}X,
\]
for the open--closed string map, with $\HH_*$ denoting
Hochschild homology. We write $\OC$ for this map when
the subcategory is understood. On length-zero
Hochschild chains, it induces the map used below.

For a brane $K$, denote by
\[
    \OC_K^0\colon \HF^*(K,K)\longrightarrow\QH^{*+n}(X;\Lambda)
\]
the length-zero open--closed map.
The functional
\[
    \tau_K(a):=
    \langle\one_X,\OC_K^0(a)\rangle_X
\]
is a graded cyclic trace of parity $n\bmod 2$,
and the pairing
\[
    \langle a,b\rangle_K:=\tau_K(a\star b)
\]
is nondegenerate
\cite[Lemma~2.4]{She16}.
In particular, $\HF^*(K,K)$ is a graded Frobenius algebra.

More generally, for branes $K,J$ of equal curvature,
composition followed by the Floer trace gives a
nondegenerate pairing between $\HF^*(J,K)$ and
$\HF^*(K,J)$.

We use the adjunction convention
\[
    \langle x,\OC_K^0(b)\rangle_X
    =\langle\CO_K^0(x),b\rangle_K
    =\tau_K(\CO_K^0(x)\star b),
\]
see \cite[Proposition~2.6]{She16} for more details. For every even
$x\in\QH^*(X;\Lambda)$,
$y\in\QH^*(X;\Lambda)$ and $b\in\HF^*(K,K)$,
Frobenius invariance and multiplicativity of
$\CO_K^0$ give
\[
\begin{aligned}
    \langle y,x\star\OC_K^0(b)\rangle_X
    &=\langle y\star x,\OC_K^0(b)\rangle_X\\
    &=\tau_K(\CO_K^0(y)\star\CO_K^0(x)\star b)\\
    &=\langle y,\OC_K^0(\CO_K^0(x)\star b)\rangle_X.
\end{aligned}
\]
By nondegeneracy of the quantum Poincaré pairing, we obtain the projection formula
\[
    x\star\OC_K^0(b)
    =\OC_K^0(\CO_K^0(x)\star b).
\]

Moreover, nondegeneracy of the Floer pairing and
adjunction imply $(\im\OC_K^0)^\perp=\ker\CO_K^0$, or equivalently, $\im\OC_K^0=(\ker\CO_K^0)^\perp$.
Since the orthogonal complement of an ideal in a
Frobenius algebra is again an ideal,
the image of $\OC_K^0$ is an ideal of
$\QH^*(X;\Lambda)$.
In particular, if $K$ detects only the idempotent
$e$, then $\im\OC_K^0\subseteq e\QH^*(X;\Lambda)$.

If $e$ is a field factor detected by $K$, the
projection formula implies that
\[
    \OC_K^0(a)=\frac{\tau_K(a)}{\theta_e}\,e,
    \qquad
    a\in\CO_K^0(e)\HF^*(K,K).
\]

We use the compatibility of the open--closed map
with the Mukai and quantum Poincar\'e pairings,
established by Ganatra--Perutz--Sheridan
\cite[Equation~(15)]{Ganatra16} and proved in the
monotone setting by Ganatra
\cite[Theorem~31 and Appendix~B]{GAuto};
see also \cite[Proposition~2.5]{Smi25}.
With $n=\dim_{\R}L$, we obtain
\[
    \langle \alpha,\beta\rangle_{\mathrm{Muk}}
    =
    (-1)^{n(n+1)/2}
    \langle \OC(\alpha),\OC(\beta)\rangle_X.
\]
Here we identify the Mukai pairing with the
Shklyarov pairing as in
\cite[Propositions~5.20--5.22]{Sheridan20}.

Let $K$ be a brane.
We compute the Mukai pairing in a finite-dimensional
minimal model of its endomorphism algebra,
using the composition convention of
\cite[Equation~(A.1.8)]{She16}.
In particular, writing juxtaposition for the
associative cohomological product $uv=u\circ v$,
we have
\[
    \mu^2(u,v)=(-1)^{|v|}uv.
\]
For homogeneous $a,b\in\HF^*(K,K)$, viewed as
length-zero Hochschild chains,
the Mukai pairing vanishes if $a$ and $b$ have
different parities. If they have the same parity,
the formulas of
\cite[Equations~(B.4)--(B.5)]{GAuto}
specialize to
\[
    \langle a,b\rangle_{\mathrm{Muk}}
    =
    \operatorname{tr}\left(
        x\longmapsto
        (-1)^{|x||b|}
        \mu^2(a,\mu^2(x,b))
    \right),
\]
where $\operatorname{tr}$ is the ordinary trace.
Since
\[
    \mu^2(a,\mu^2(x,b))
    =(-1)^{|b|+|x|+|b|}axb=(-1)^{|x|}axb,
\]
the total sign exponent reduces modulo two to
$|x|+|x||b|$. Therefore,
\[
    \langle a,b\rangle_{\mathrm{Muk}}
    =
    \operatorname{Str}\left(
        x\longmapsto(-1)^{|b||x|}axb
    \right),
\]
where $\operatorname{Str}$ denotes the supertrace,
defined for an arbitrary endomorphism $\Phi$ of
a $\Z/2$-graded vector space
$A=A^{\text{ev}}\oplus A^{\text{odd}}$ by
\[
    \operatorname{Str}(\Phi)
    :=
    \operatorname{tr}(\Phi_{\mathrm{ev},\mathrm{ev}})
    -
    \operatorname{tr}(\Phi_{\mathrm{odd},\mathrm{odd}}),
\]
where $\Phi_{\mathrm{ev},\mathrm{ev}}$ and
$\Phi_{\mathrm{odd},\mathrm{odd}}$ are its diagonal
blocks. In particular, the supertrace of an odd
endomorphism vanishes, so the preceding identity
also holds when $a$ and $b$ have different parities.
We obtain the signed
length-zero Cardy relation
\begin{equation}\label{eq:signed-cardy}
    \langle \OC_K^0(a),\OC_K^0(b)\rangle_X
    =
    (-1)^{n(n+1)/2}
    \operatorname{Str}\left(
        x\longmapsto(-1)^{|b||x|}axb
    \right).
\end{equation}
We will also use this formula for odd inputs.

In particular, if $n$ is even and $a,b\in \HF^*(K,K)$
are even, this becomes
\[
    \langle \OC_K^0(a),\OC_K^0(b)\rangle_X
    =
    (-1)^{n(n+1)/2}
    \operatorname{Str}(x\longmapsto axb).
\]

The same computation applies to two branes $K,J$
of equal curvature. For homogeneous
$a\in\HF^*(K,K)$ and $b\in\HF^*(J,J)$,
the mixed-object Cardy relation reads
\begin{equation}\label{eq:mixed-cardy}
    \langle\OC_K^0(a),\OC_J^0(b)\rangle_X
    =
    (-1)^{n(n+1)/2}
    \operatorname{Str}_{\HF^*(J,K)}
    \left(
        x\longmapsto(-1)^{|b||x|}axb
    \right).
\end{equation}
Indeed, the sign computation above is unchanged,
with the trace now taken over the mixed Floer
cohomology $\HF^*(J,K)$.

The Cardy relation and Frobenius nondegeneracy impose complementary restrictions on the ideals of the Floer algebra. 

\begin{lemma}\label{lem:cardy-nilpotent-ideals}
Let $K$ be a brane, set $A:=\HF^*(K,K)$,
and let $J\subset A$ be a graded nilpotent
two-sided ideal. Then
\[
    \OC_K^0(J)\perp\OC_K^0(A).
\]
Moreover, $\OC_K^0$ does not vanish identically
on any non-zero right ideal of $A$.
\end{lemma}

\proof
For homogeneous $a \in J$ and $b \in A$, consider the
Cardy operator
\[
    \Phi_{a,b}(x) = (-1)^{|b||x|}axb.
\]
Since $J$ is a graded two-sided ideal, we have
\[
    \Phi_{a,b}(J^k) \subseteq J^{k+1},
    \qquad J^0 := A.
\]
As $J$ is nilpotent, there exists $m \geq 1$ such that
$J^m = 0$. Therefore, $\Phi_{a,b}^m = 0$.
If $\Phi_{a,b}$ is even, its restrictions to the even and
odd parts of $A$ are nilpotent and hence have vanishing
trace. If it is odd, its diagonal blocks vanish.
In either case, its supertrace is zero. Therefore, it follows from the Cardy
relation \eqref{eq:signed-cardy} that
\[
    \langle \OC_K^0(a), \OC_K^0(b) \rangle_X = 0,
\]
proving the first claim.

For the second claim, let $I \subseteq A$ be a
non-zero right ideal and choose $0 \neq a \in I$.
By nondegeneracy of the Floer pairing, there exists
$b \in A$ such that
\[
    0 \neq \tau_K(ab)
    = \langle 1_X, \OC_K^0(ab) \rangle_X.
\]
Since $I$ is a right ideal, $ab \in I$, and the above
identity implies $\OC_K^0(ab) \neq 0$.
Thus $\OC_K^0(I) \neq 0$.
\proofend

\begin{corollary}\label{cor:field-factor-rigidity}
Let $e$ be a field factor detected by a brane $K$.
Then the algebra
\[
    A_e:=\CO_K^0(e)\HF^*(K,K)
\]
is a simple superalgebra.
\end{corollary}

\proof
As before, set $A = \HF^*(K,K)$.
Since $\CO_K^0(e)$ is an even central idempotent, we have a
decomposition of graded algebras
\[
    A = A_e \oplus (1-\CO_K^0(e))A.
\]
The two factors are orthogonal with respect to the
Floer pairing, so the restriction of this pairing
to $A_e$ is nondegenerate. Moreover, it follows by the quantum
module property that $\OC_K^0(A_e) \subseteq \Lambda e$.

Assume that $A_e$ contains a non-zero proper graded
two-sided ideal $I$. Consider its right annihilator
$$
    J := \{b \in A_e \mid Ib = 0\},
$$
which is again a graded two-sided ideal.
We claim that $J = I^\perp$ with respect to the
restricted Floer pairing, where the orthogonal
complement is taken in the second variable.
Indeed, the inclusion $J \subseteq I^\perp$ is
immediate. Conversely, if $b \in I^\perp$, then $ \tau_K(xab) = 0$
for every $a \in I$ and $x \in A_e$, since $xa \in I$.
Nondegeneracy implies $ab = 0$ for every $a \in I$,
proving the claim. In particular,
$$
    \dim_\Lambda J
    = \dim_\Lambda A_e - \dim_\Lambda I > 0.
$$
Since $A_e$ is a direct factor of $A$, both $I$ and
$J$ are non-zero graded two-sided ideals of $A$.
By \cref{lem:cardy-nilpotent-ideals}, their open--closed images are non-zero,
and hence
\[
    \OC_K^0(I) = \OC_K^0(J) = \Lambda e.
\]
Choose homogeneous elements $a \in I$ and $b \in J$
such that $ \OC_K^0(a) = e$, and $\OC_K^0(b) = e$.
Since $ax \in I$ for every $x \in A$, we have
$axb = 0$. Therefore, from the Cardy relation,
\[
    0 = \langle \OC_K^0(a),\OC_K^0(b)\rangle_X  = \theta_e.
\]
This contradicts $\theta_e \neq 0$. Therefore, $A_e$ is a simple superalgebra.
\proofend

Recall that a finite-dimensional simple superalgebra
is semisimple as an ungraded algebra. Indeed, let $I$
be a minimal non-zero two-sided ideal and let $\gamma$
be the parity automorphism. The ideal $I+\gamma(I)$
is graded and non-zero, hence equals the whole algebra.
By minimality, either $I=\gamma(I)$ or
$I\cap\gamma(I)=0$. Thus the underlying algebra is
either simple or a direct sum of two simple algebras.

Assume that $K$ and $J$ both detect
a field factor $e$. By nondegeneracy of the restricted
Floer pairings and the module property, there exist
homogeneous elements
\[
    a\in\CO_K^0(e)\HF^*(K,K),\qquad
    b\in\CO_J^0(e)\HF^*(J,J)
\]
such that $\OC_K^0(a)=\OC_J^0(b)=e$.
The mixed-object Cardy relation
\eqref{eq:mixed-cardy} yields
\[
    0\neq\theta_e
    =
    (-1)^{n(n+1)/2}
    \operatorname{Str}_{\HF^*(J,K)}
    \left(x\longmapsto(-1)^{|b||x|}axb\right).
\]
Since the operator on the right vanishes on the
complementary quantum summand, it follows that
\[
    \HF^*(J^e,K^e)\neq 0.
\]
Moreover, consider the graded two-sided ideal
\[
    I_J:=
    \operatorname{span}_\Lambda
    \left\{
        yx\ \middle|\
        x\in\HF^*(J^e,K^e),\
        y\in\HF^*(K^e,J^e)
    \right\}
    \subseteq\HF^*(J^e,J^e).
\]
The mixed Floer pairing restricts to a nondegenerate
pairing between $\HF^*(J^e,K^e)$ and
$\HF^*(K^e,J^e)$.
Therefore, $I_J$ is nonzero.
By \cref{cor:field-factor-rigidity},
$\HF^*(J^e,J^e)$ is a simple superalgebra, so
$I_J=\HF^*(J^e,J^e)$. In particular, we can write
\[
    \one_{J^e}=\sum_{i=1}^r y_i x_i,
\]
where $x_i$ and $y_i$ are homogeneous morphisms
of equal parity. Regarding each such pair as
degree-zero morphisms through the appropriate
shift of $K^e$, this exhibits $J^e$ as a direct
summand of a finite direct sum of shifts of $K^e$.

\section{Floer periodicity and Lagrangian topology}\label{sec:topology}

An invertible homogeneous Floer class induces
periodicity in Floer cohomology. From this, we obtain
constraints on the ordinary cohomology of the
Lagrangians with  sufficiently large minimal
Maslov number. By extending the argument to covering
spaces, we obtain information about its fundamental
group as well.

We first develop this argument over arbitrary
coefficient fields and then study the periodicity
induced by invertible quantum classes.
Our main application is the topological
classification of Lagrangians in quadrics.

\subsection{Covering spaces and Floer cohomology}

The purpose of introducing covering spaces is to
retain the module action of ordinary Floer
cohomology while replacing the underlying
cohomology of $L$ by that of a covering space.
When $N_L$ is sufficiently large, this construction
reduces to ordinary cohomology with compact support
on the covering space.

We use the lifted Floer cohomology of \cite[Section~3.5]{AppKonstantinovSmith21},
which is a version of Damian's construction \cite{Damian12}.
Let $R$ be either $\Z$ or a field, and write $S:=R[t,t^{-1}]$, with
$|t|=N_L$. Unless $R$ has characteristic two, we fix a spin
structure. As in Subsection~\ref{subsec:novikov-fields}, the
associated relative spin structure has zero
background class, so we use untwisted quantum
cohomology.

Recall from \cite[Sections~7.3--7.4]{Zap15} (see also the discussion
following \cite[Lemma~14]{AppKonstantinovSmith21}) that the spin
structure trivializes the even-degree part of the quotiented
orientation local system. Since $N_L$ is even in the spin case,
this gives the constant coefficient system $S$. In characteristic two
all signs disappear, so we may use $S$ without a spin assumption, also
when $N_L$ is odd. In particular, the triviality of the
$\pi_1(L,x)$-action on $\pi_2(X,L,x)$ assumed in
\cite[Proposition~15]{AppKonstantinovSmith21} is not needed here.

For a covering $p:\widehat L\to L$, let $E_p:=p_!\underline R$ be the
local system with fiber
\[
    (E_p)_x=\bigoplus_{\widehat x\in p^{-1}(x)}R\,\widehat x,
\]
with parallel transport given by path lifting. We write
$\HF^*(L,\widehat L;R)$ for the mixed Floer cohomology with coefficient
systems $\underline R$ and $E_p$ on the two copies of $L$, over $S$.
In particular, $\HF^*(L,L;R)$ is ordinary self-Floer cohomology with
trivial local coefficients, over $S$.

\begin{lemma}
\label{lem:cover-module}
Let $L$ be a closed connected monotone Lagrangian of dimension $n$ with
$N_L>n+1$, with the orientation assumptions above. For every covering
$p:\widehat L\to L$:
\begingroup\renewcommand{\theenumi}{\alph{enumi}}
\renewcommand{\labelenumi}{\textup{(\theenumi)}}\begin{enumerate}
\item $\HF^*(L,\widehat L;R)$ is a unital graded right module over
$\HF^*(L,L;R)$, and hence over quantum cohomology via $\CO^0$.
\item There is an isomorphism of graded $S$-modules
\[
    \HF^*(L,\widehat L;R)\cong
    H_c^*(\widehat L;R)\otimes_R S.
\]
\end{enumerate}\endgroup
When $L$ is spin the constructions are compatible, at chain
level, with change of coefficients from $\Z$.
\end{lemma}

\proof
By the orientation assumptions above, the Maslov
quotient of the twisted pearl complex of
\cite[Section~3.5]{AppKonstantinovSmith21}
has underlying graded $S$-module
\[
    C_p^*
    :=C^*_{\mathrm{Morse}}(L;E_p)\otimes_R S,
    \qquad |t|=N_L.
\]
Here we use the canonical identification
$\operatorname{Hom}_R(R,(E_p)_x)\cong(E_p)_x$
at each critical point $x$.

The differential and the right action of the ordinary
pearl complex are defined by the usual signed pearly
counts, with parallel transport in $E_p$ along the
distinguished boundary arc. This construction also
applies to infinite covers: the relevant rigid moduli
spaces downstairs are finite, and parallel transport
acts by permutations of the basis indexed by the
sheets of the covering. In particular, each operation
preserves finite support.

Since $N_L\geq3$, there are no Maslov-two bubbling
terms. The usual compactification arguments therefore
give the differential, associativity and unit identities
on cohomology, with compatibility of parallel transport
under breaking. We obtain a unital graded right action
\[
    \HF^*(L,\widehat L;R)
    \otimes_S\HF^*(L,L;R)
    \longrightarrow
    \HF^*(L,\widehat L;R).
\]
The quantum module structure is given by composition with the unital algebra homomorphism $\CO^0$, as in
\cite[Proposition~17(E)]{AppKonstantinovSmith21}.
This proves (a).

For (b), decompose the pearl differential according
to the total Maslov index:
\[
    d_p=d_{p,0}+\sum_{k\geq1}t^k d_{p,k},
    \qquad |d_{p,k}|=1-kN_L,
\]
where $d_{p,0}$ is the Morse differential with
coefficients in $E_p$.
Since the classical Morse degrees lie in $[0,n]$
and $N_L>n+1$, we have $d_{p,k}=0$ for every $k\geq1$.
Thus, as graded complexes,
\[
    (C_p^*,d_p)
    =
    \bigl(C^*_{\mathrm{Morse}}(L;E_p),d_{p,0}\bigr)
    \otimes_R S.
\]
Since $S$ is free over $R$, taking cohomology we obtain
\[
    \HF^*(L,\widehat L;R)
    \cong H^*(L;E_p)\otimes_R S.
\]
To identify the latter cohomology, fix a finite
triangulation of $L$ and lift it to $\widehat L$.
A cellular cochain on $L$ with coefficients in $E_p$
assigns to each cell a finitely supported family of
coefficients indexed by its lifts. Since the
triangulation downstairs is finite, this is precisely
a compactly supported cellular cochain on $\widehat L$.
Moreover, the cellular differentials agree by the
definition of parallel transport. Therefore, $H^*(L;E_p)\cong H_c^*(\widehat L;R)$, 
which proves (b).

Finally, assume that $L$ is spin and
fix the relative spin structure throughout.
The signed pearly counts are integral, and the
parallel transport maps are induced by permutations
of the sheets, independently of the coefficient ring.
Therefore, writing $C_{p,R}^*$ for the complex
constructed over $R$, we have
\[
    C_{p,R}^*\cong C_{p,\Z}^*\otimes_\Z R
\]
as graded complexes, compatibly with the right module
operations. The ordinary pearl operations and $\CO^0$
are likewise obtained from their integral counterparts
by extension of scalars.
\proofend

The construction extends over $\Lambda$ to an
arbitrary brane
$K=(L,\rho)$. Namely, consider the mixed pearl
complex with coefficient systems $\rho$ and
$\rho\otimes E_p$ on the two copies of $L$.
The canonical identification of local systems
\[
    \operatorname{Hom}(\rho,\rho\otimes E_p) \cong \rho^\vee \otimes \rho \otimes E_p
    \cong E_p
\]
shows that its classical differential is the
Morse differential with coefficients in $E_p$.
The holonomy factors of $\rho$ preserve finite
support, so the same pearly counts define a
unital right module over $\HF^*(K,K)$.
Since $N_L>n+1$, positive-Maslov corrections
to the differential vanish as before. Thus
\[
    \HF^*((L,\rho),(L,\rho\otimes E_p))
    \cong H_c^*(\widehat L;\C)\otimes_\C\Lambda
\]
as $\Z/N_L$-graded vector spaces, where the
left-hand side denotes the mixed Floer group
with covering coefficients.

The large-Maslov-number assumption eliminates quantum
corrections to the differential, but not necessarily
to the product or the module action. Therefore, the underlying
cohomology of the covering is classical, while its
module structure retains quantum information.
This is why invertible Floer classes give periodicity in the cohomology of
covering spaces.

For a field $\mathbb K$, we can extend scalars to $\Lambda_{\mathbb K}$ to obtain the
$\Z/N_L$-graded group
\[
HF^*_p(L):=\HF^*((L,\mathbf1),(L,E_p);\Lambda_{\mathbb K}).
\]
By part (b),
\[
HF^j_p(L)\cong H_c^j(\widehat L;\mathbb K)\otimes_{\mathbb K}\Lambda_{\mathbb K}
\]
for $0\le j<N_L$. 

\begin{proposition}
\label{prop:floer-periodicity}
Let $L\subset X$ be a closed connected monotone
Lagrangian of dimension $n\geq 2$, with $N_L>n+1$,
and set $a:=N_L-n$. Let $\mathbb K$ be a field, and let $L$ be spin
if $\operatorname{char}\mathbb K\neq 2$.
Assume that
\[
    \HF^*((L,\mathbf 1),(L,\mathbf 1);
    \Lambda_{\mathbb K})
\]
contains an invertible element $Y$ of degree $a$
modulo $N_L$. Then $a$ divides $N_L$. Moreover, setting $r:=N_L/a$, the following hold:

\begingroup\renewcommand{\theenumi}{\alph{enumi}}
\renewcommand{\labelenumi}{\textup{(\theenumi)}}\begin{enumerate}
\item $L$ is orientable, and there is a class
$y\in H^a(L;\mathbb K)$ such that
\[
    H^*(L;\mathbb K)\cong \mathbb K[y]/(y^r)
\]
as graded rings, and $Y=f\,y$ for some
$f\in\Lambda_{\mathbb K}^{\times}$.

\item Every connected covering $\widehat L\to L$
is finite. In particular, $\pi_1(L)$ is finite.
Moreover,
\[
    H^j(\widehat L;\mathbb K)\cong
    \begin{cases}
        \mathbb K, & j\in\{0,a,\ldots,(r-1)a\},\\
        0, & \text{otherwise}.
    \end{cases}
\]

\item If $a$ is even, then $L$ is simply connected.
If $\operatorname{char}\mathbb K=\ell>0$, then
$\ell$ does not divide $|\pi_1(L)|$.

\item If $\operatorname{char}\mathbb K=2$ and
$a\geq 3$, then $L$ is spin.

\item If the above Floer invertibility hypothesis
holds over a field of every positive
characteristic, then $L$ is simply connected and
\[
    H^*(L;\Z)\cong\Z[y]/(y^r),
    \qquad |y|=a.
\]
In particular, $L$ is a homotopy sphere if $r=2$,
and is homotopy equivalent to $\C\P^{r-1}$ if $a=2$.
\end{enumerate}\endgroup
\end{proposition}

\proof
Write $N=N_L$. For a connected covering
$p:\widehat L\to L$, put $M_p^*=HF_p^*(L)$.
By Lemma~\ref{lem:cover-module}, we have
\[
    M_p^j\cong H_c^j(\widehat L;\mathbb K)
    \otimes_{\mathbb K}\Lambda_{\mathbb K},
    \qquad 0\leq j<N.
\]
In particular, $M_p^j=0$ for $n<j<N$.
Since $M_p^*$ is a unital right module over the
ordinary Floer algebra, multiplication by $Y$ yields
isomorphisms
\[
    M_p^j\xrightarrow{\;\cdot Y\;}M_p^{j+a},
\]
with inverse given by multiplication by $Y^{-1}$,
where the degrees are understood modulo $N$.

First, we show that $a$ divides $N$.
Set $d:=\gcd(a,N)$ and consider the identity covering.
The orbit of zero under addition by $a$ contains
$N-d$. Since the Floer group in degree zero is
non-zero, periodicity implies that the group in
degree $N-d$ is also non-zero. Thus $N-d\leq n$,
and hence
\[
    a=N-n\leq d\leq a.
\]
It follows that $d=a$, so $a$ divides $N$.
Setting $r=N/a$, we have $n=(r-1)a$.

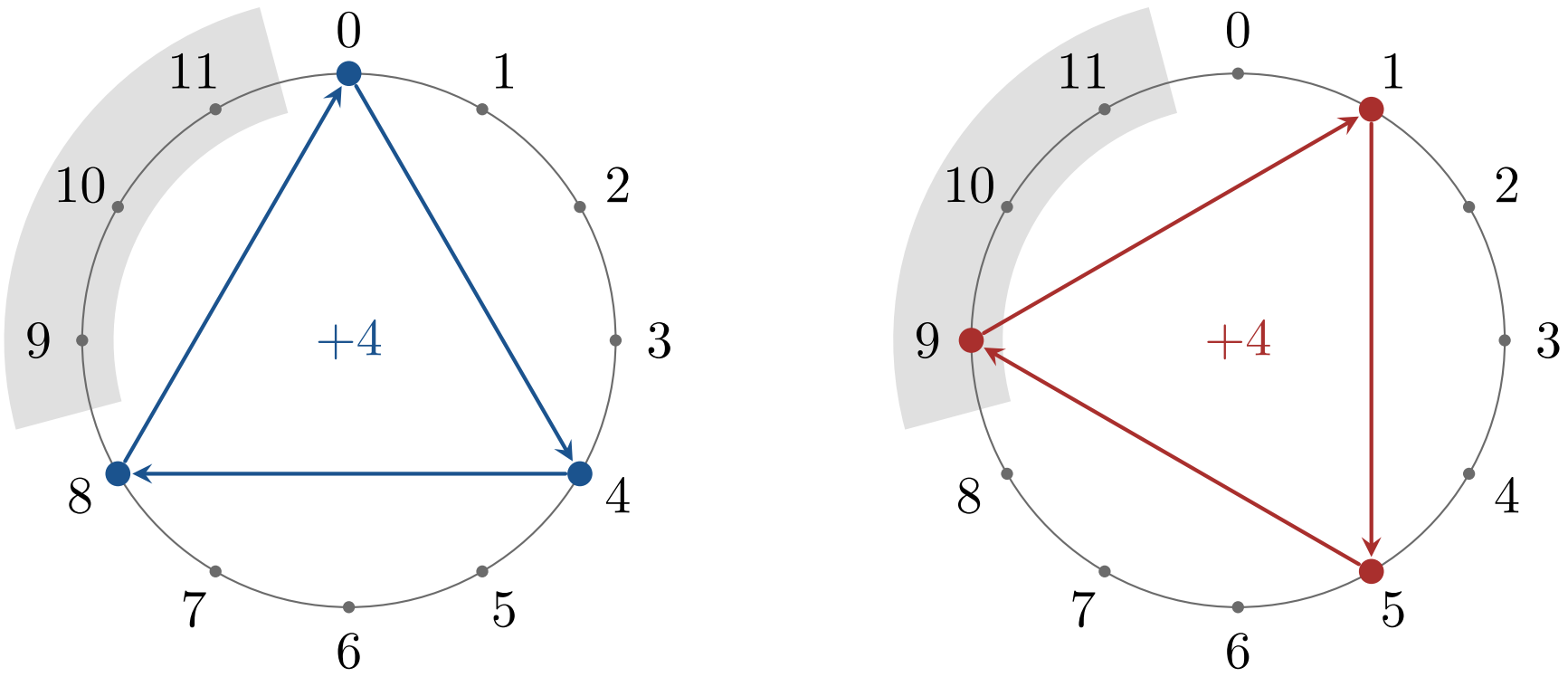
\begin{figure}[htbp]
\centering
\begin{tikzpicture}[font=\small,>=stealth,line cap=round]
  \foreach \offset/\startdeg/\ink in {0/0/orbitblue,6.5/1/orbitred}{
    \begin{scope}[xshift=\offset cm]
      \fill[orbitshade] (105:2.52) arc (105:195:2.52)
          -- (195:1.72) arc (195:105:1.72) -- cycle;
      \draw[orbitline] (0,0) circle (1.95);
      \foreach \j in {0,...,11}{
        \fill[orbitline] ({90-30*\j}:1.95) circle (1.25pt);
        \node at ({90-30*\j}:2.27) {$\j$};
      }
      \foreach \k in {0,4,8}{
        \pgfmathsetmacro{\thetaA}{90-30*(\startdeg+\k)}
        \draw[->,draw=\ink,thick,shorten >=3pt,shorten <=3pt]
          (\thetaA:1.95) -- ({\thetaA-120}:1.95);
        \fill[\ink] (\thetaA:1.95) circle (2.6pt);
      }
      \node[text=\ink] at (0,0) {$+4$};
    \end{scope}
  }
\end{tikzpicture}
\caption{Addition by $a=4$ modulo $N=12$ for $n=8$.
The orbit of $0$ avoids the shaded degrees $9,10,11$.
The orbit of $1$ meets them at $9$, so the Floer groups
vanish throughout that orbit.}
\label{fig:degree-orbits}
\end{figure}

For any connected covering, the orbit of a degree
$0<s<a$ under addition by $a$ contains $n+s$,
where the Floer group vanishes.
For example, in Figure~\ref{fig:degree-orbits}, vanishing in
degree $9$ forces vanishing in degrees $1$ and $5$.

Thus periodicity implies $H_c^j(\widehat L;\mathbb K)=0$ if $a\nmid j$
and the groups
\[
    H_c^0(\widehat L;\mathbb K),\,
    H_c^a(\widehat L;\mathbb K),\,
    \ldots,\,
    H_c^n(\widehat L;\mathbb K)
\]
all have the same dimension.

Taking $\widehat L=L$, these groups are
one-dimensional by connectedness.
Since $a>1$, we have $H^1(L;\mathbb K)=0$.
For characteristic two, we use
$H^1(L;\mathbb F_2)=0$, so $w_1(L)=0$.
In other characteristics, $L$ is spin by assumption.
Thus $L$ is orientable.

Choose a generator $y\in H^a(L;\mathbb K)$.
Since the Floer group in degree $a$ is
one-dimensional, we have $Y=fy$ for some
$f\in\Lambda_{\mathbb K}^\times$.
In particular, $y$ is invertible in the Floer algebra.
For $0\leq i<r$, the Floer powers of $y$ coincide
with its classical cup powers, since their degrees
$ia$ are strictly smaller than $N$ and hence
admit no positive-Maslov corrections.
By invertibility, these powers are non-zero and
therefore generate the corresponding cohomology
groups. Since $ra=N>n$, we obtain
\[
    H^*(L;\mathbb K)\cong\mathbb K[y]/(y^r),
    \qquad |y|=a.
\]
This proves (a).

Now let $\widehat L\to L$ be any connected covering.
Since $L$ is orientable, it follows by Poincar\'e duality that
\[
    H_c^n(\widehat L;\mathbb K)
    \cong H_0(\widehat L;\mathbb K)
    \cong\mathbb K.
\]
By periodicity, $H_c^0(\widehat L;\mathbb K)$
is also one-dimensional.
But a connected manifold admits a non-zero compactly
supported locally constant function only if it is
compact. Hence $\widehat L$ is compact, and the
covering is finite.
In particular, $\pi_1(L)$ is finite.
The claimed cohomology groups now follow from
the periodicity established above. This proves (b).

Let $\widetilde L$ be the
universal cover.
If $a$ is even, parts (a) and (b) give
$\chi(L)=\chi(\widetilde L)=r$.
By multiplicativity of the Euler characteristic,
\[
    r=\chi(\widetilde L)=|\pi_1(L)|\chi(L)=|\pi_1(L)|r,
\]
so $\pi_1(L)=1$.

If $\ell=\operatorname{char}\mathbb K>0$ divides
$|\pi_1(L)|$, Cauchy's theorem provides a subgroup
$C_\ell\subseteq \pi_1(L)$ of order $\ell$.
The connected covering $L'=\widetilde L/C_\ell$
then satisfies
\[
    H^1(L';\mathbb K)
    \cong\operatorname{Hom}(C_\ell,(\mathbb K,+))
    \cong\mathbb K,
\]
contradicting (b), since $a>1$.
This proves (c).

If $\operatorname{char}\mathbb K=2$ and $a\geq3$,
it follows from part (a) that $H^1(L;\mathbb F_2)=H^2(L;\mathbb F_2)=0$. Therefore, $w_1(L)=w_2(L)=0$, proving (d).

Finally, assume that the Floer invertibility
hypothesis holds over a field of every positive
characteristic.
By (c), no prime divides $|\pi_1(L)|$, so $L$ is
simply connected.

For each prime $p$, extension of scalars from
$\mathbb F_p$ to a field of characteristic $p$
satisfying the invertibility hypothesis shows,
by (a), that
\[
    H^*(L;\mathbb F_p)
    \cong\mathbb F_p[y_p]/(y_p^r),
    \qquad |y_p|=a.
\]
Indeed, any non-zero class in degree $a$ becomes
an algebra generator after extension of scalars
and hence already generates over $\mathbb F_p$.

The mod-$p$ Betti numbers are therefore independent
of $p$. For all sufficiently large primes they
coincide with the rational Betti numbers.
Since torsion in integral cohomology would increase
the mod-$p$ Betti numbers for some prime $p$,
the universal coefficient theorem implies that
$H^*(L;\Z)$ is torsion-free, with the same ranks.

Choose an integral generator $y\in H^a(L;\Z)$.
Its reduction modulo every prime generates the
corresponding mod-$p$ cohomology ring.
Therefore, each power $y^i$, for $0\leq i<r$,
is an integral generator: its coefficient with
respect to any generator of $H^{ia}(L;\Z)$
is not divisible by any prime and is therefore
equal to $\pm1$.
We conclude that
\[
    H^*(L;\Z)\cong\Z[y]/(y^r),
    \qquad |y|=a.
\]
If $r=2$, then $L$ is a simply connected integral
homology sphere and hence a homotopy sphere by
the Hurewicz and Whitehead theorems.

If $a=2$, let $f\colon L\to\C\P^\infty$ be the
classifying map of $y\in H^2(L;\Z)$.
Since $\dim L=2(r-1)$, cellular approximation
allows us to homotope $f$ to a map $f\colon L\to\C\P^{r-1}$.
By construction, $f^*$ sends the standard
degree-two generator to $y$, and is therefore
an isomorphism of integral cohomology rings.
Since both spaces are simply connected,
the homological Whitehead theorem implies
that $f$ is a homotopy equivalence.
This proves (e).
\proofend

Over $\Lambda$, the conclusions of parts~(a)--(c)
also hold when the homogeneous invertible class
$Y$ belongs to $\HF^*(K,K)$ for an arbitrary
brane $K=(L,\rho)$.
Indeed, the covering module constructed above
gives the same periodicity on the compactly
supported cohomology of every connected covering,
and the proof is unchanged.

\subsection{Periodicity from quantum units}
\label{subsec:quantum-units}

Proposition~\ref{prop:floer-periodicity} applies as soon as the ambient
quantum cohomology contains a unit of the right degree, defined over $\Z$.
By an \emph{integral homogeneous unit} of degree $b$ we mean a class $u\in H^*(X;\Z)\otimes\Z[q,q^{-1}]$
that is homogeneous of degree $b$, where $q$ has degree $2N_X$, and that is
invertible for the quantum product. Integral Seidel elements \cite{AppSeidel97}, whenever the Seidel representation is defined over the integral
quantum ring, provide examples of such units.

An integral homogeneous quantum unit gives periodicity over every coefficient
field, and thus we can determine the integral cohomology.

\begin{corollary}
\label{prop:integral-periodicity}
Let $L\subset X$ be a closed connected monotone
Lagrangian of dimension $n\geq2$, with $N_L>n+1$.
Let $a:=N_L-n$. Assume that $\QH^*(X;\Z[q,q^{-1}])$ contains a
homogeneous unit of degree $\pm a$ modulo $N_L$.
Then $a$ is even and divides $N_L$, and $L$ is
simply connected. Let $r:=N_L/a$. It holds
\[
    H^*(L;\mathbb F_2)
    \cong\mathbb F_2[y]/(y^r),
    \qquad |y|=a.
\]
Moreover, $L$ is spin if $a>2$, and whenever
$L$ is spin,
\[
    H^*(L;\Z)\cong\Z[y]/(y^r),
    \qquad |y|=a.
\]
\end{corollary}

\proof
Let $u$ be the given homogeneous quantum unit,
of degree $b$. Replacing $u$ by its inverse if
necessary, we may assume that $b\equiv a\pmod{N_L}$.

Since $u$ is invertible over the integral quantum
ring, its image $u_R$ under change of coefficients
is invertible over every coefficient ring $R$.

The quantum module and PSS constructions give
a unital graded algebra homomorphism
\[
    \iota_{L,R}\colon
    QH^*(X;R[q,q^{-1}])
    \longrightarrow QH^*(L;R[t,t^{-1}]),
    \qquad x\longmapsto x\bullet 1_L,
\]
defined without a spin assumption when
$R=\mathbb F_2$, and also over other coefficients
when $L$ is spin.
Here $|q|=2N_X$, $|t|=N_L$, and
$q\mapsto t^{2N_X/N_L}$.

Since $\iota_{L,R}$ is unital and multiplicative,
it sends $u_R$ to an invertible homogeneous class.
If $R$ is a field, under PSS and extension to Novikov coefficients \cite[Appendix~A]{BirCor12},
\cite[Theorem~1.3 and Sections~5.2, 7.2--7.4]{Zap15},
we obtain a Floer unit of degree $a$ modulo $N_L$.

Applying Proposition~\ref{prop:floer-periodicity} over
$\mathbb F_2$, we deduce that $a$ divides $N_L$,
that $L$ is orientable, and that
\[
    H^*(L;\mathbb F_2)
    \cong\mathbb F_2[y]/(y^r),
    \qquad |y|=a.
\]

On the other hand, the image of $u$ in rational
quantum cohomology is invertible. Graded
commutativity therefore forces its degree $b$
to be even. Since $L$ is orientable, $N_L$ is
even, and hence $a\equiv b\pmod{N_L}$ is even.
Parts (c) and (d) of Proposition~\ref{prop:floer-periodicity}
now imply that $L$ is simply connected and
is spin if $a>2$.

Finally, assume that $L$ is spin.
The same construction over $\mathbb F_p$,
using the reduction of $u$ modulo $p$,
yields an invertible Floer class of degree $a$
for every prime $p$.
Thus the Floer invertibility hypothesis of
Proposition~\ref{prop:floer-periodicity} holds in every
positive characteristic, and the integral cohomology ring follows from part (e).

We will also use the fact that the image of $u$ is an integral generator in degree $a$. Indeed, in the integral pearl algebra the homogeneous unit $\iota_{L,\Z}(u)$ can be multiplied by a power of $t$ to obtain a unit $Y_{\Z}$ of total degree $a$. Since $N_L>n+1$, the integral pearl differential has no positive-Maslov terms, and in degree $a$ this class is represented by a class in $H^a(L;\Z)$. Its reduction modulo every prime $p$ is a Floer unit of degree $a$, and hence a nonzero class in $H^a(L;\mathbb F_p)$ by \cref{prop:floer-periodicity}(a). As $H^a(L;\Z)\cong\Z$, this class is an integral generator.
\proofend

\subsection{Quadrics and the conjecture of Biran--Cornea}
\label{subsec:quadrics-BC}

We now turn to the conjecture of Biran--Cornea
\cite{BirCor09}, stated as Conjecture \ref{conj:BC}.
We show that a monotone Lagrangian in $Q^n$
is homeomorphic to a sphere precisely when
$N_L=2n$.

The proof uses the periodicity argument developed
above, but the source of periodicity depends on
the parity of $n$. For even $n$, it comes from
an integral quantum unit; for odd $n$, we construct
an invertible Floer class using the Cardy relation.

\begin{lemma}\label{lem:even-maslov}
Let $L\subset X$ be a closed connected Lagrangian
such that $\pi_1(L)\to\pi_1(X)$ is trivial.
\begingroup\renewcommand{\theenumi}{\alph{enumi}}
\renewcommand{\labelenumi}{\textup{(\theenumi)}}\begin{enumerate}
\item If every Maslov index of a disk with boundary
      on $L$ is even, then $L$ is orientable.
      In particular, monotone Lagrangians with
      $N_L$ even are orientable.

\item Let $X=Q^n$ with $n\geq2$. Assume that
      $H_1(L;\Z/n)=0$ and that $L$ is orientable.
      This is automatic if $n$ is even or $n=3$.
      Then $L$ is monotone and $N_L=2n$.
\end{enumerate}\endgroup
\end{lemma}

\proof
(a) For every $\beta\in\pi_2(X,L)$, we have
\[
    \mu_L(\beta)\equiv
    \langle w_1(L),\partial\beta\rangle\pmod 2.
\]
Since the inclusion induces the trivial homomorphism
on fundamental groups, the boundary map
$\partial\colon\pi_2(X,L)\to\pi_1(L)$ is surjective.
Thus evenness of the Maslov index implies $w_1(L)=0$.

(b) The hypothesis $H_1(L;\Z/n)=0$ implies that
$H_1(L;\Z)$ is finite of order prime to $n$.
In particular, $H^1(L;\R)=0$.

If $n$ is even, we also have $H^1(L;\mathbb F_2)=0$,
so $L$ is orientable.
If $n=3$ and $L$ were non-orientable, its rational
Betti numbers would satisfy $b_0=1$ and $b_1=b_3=0$.
Since every closed odd-dimensional manifold has
Euler characteristic zero, we would obtain
$0=\chi(L)=1+b_2(L)$, a contradiction.

The relative symplectic and Maslov classes
$[\omega]_L,\mu_L\in H^2(Q^n,L;\R)$ map to
$[\omega]$ and $2c_1(TQ^n)$, respectively.
Since $H^1(L;\R)=0$, the natural map
$H^2(Q^n,L;\R)\to H^2(Q^n;\R)$ is injective.
Ambient monotonicity therefore implies
$[\omega]_L=\lambda\mu_L$ for some $\lambda>0$,
so $L$ is monotone.

Since $Q^n$ is simply connected and
$\mu_L(\pi_2(Q^n))=2n\Z$, reduction of the Maslov
homomorphism modulo $2n$ descends, by orientability,
to a homomorphism
\[
    \overline{\mu}_L\colon H_1(L;\Z)
    \longrightarrow 2\Z/2n\Z\cong\Z/n.
\]
But $H^1(L;\Z/n)=0$, so $\overline{\mu}_L=0$.
Together with the contribution of spherical classes,
we obtain $N_L=2n$.

The same argument applies in a simply connected monotone ambient manifold $X$ with minimal Chern number $N_X$: if $L$ is orientable and $H_1(L;\Z)$ is finite of order prime to $N_X$, the relative classes give monotonicity, and the reduced Maslov homomorphism takes values in $2\Z/2N_X\Z$. It therefore vanishes and $N_L=2N_X$.
\proofend

To apply Floer periodicity when $N_L=2n$, we need
an invertible Floer class of degree $n$ over every
coefficient field. The construction of this class
depends on the parity of $n$.

\medskip
\noindent\textbf{Even-dimensional quadrics.}
Let $n=2m$ and let $H\in H^2(Q^n;\Z)$ be the
hyperplane class. Denote by $\alpha,\beta\in H^n(Q^n;\Z)$
the Poincar\'e duals of the two families of maximal
linear subspaces.

Writing $R=\Z[q,q^{-1}]$, the quantum product identities
of \cite[Proposition~6.3.1]{BirCor09} give the presentation
\[
    \QH^*(Q^n;R)
    \cong
    \frac{R[H,\alpha,\beta]}
         {(H^m-\alpha-\beta,\ H(\alpha-\beta),\ f_m)},
\]
where
\[
    f_m=
    \begin{cases}
        \alpha^2-q, & m\text{ odd},\\
        \alpha\beta-q, & m\text{ even}.
    \end{cases}
\]
The generators have degrees $|H|=2$,
$|\alpha|=|\beta|=n$ and $|q|=2n$.
Since $\alpha^2-\beta^2=H^m(\alpha-\beta)=0$,
we obtain
\[
    \begin{cases}
        \alpha^2=\beta^2=q, & m\text{ odd},\\
        \alpha\beta=q, & m\text{ even}.
    \end{cases}
\]
In particular, both $\alpha$ and $\beta$ are integral
homogeneous quantum units of degree $n$.

\medskip
\noindent\textbf{Odd-dimensional quadrics.}
For odd $n$, quantum cohomology is concentrated
in even degrees, so no homogeneous quantum unit
of degree $n$ exists. Instead, we use the signed
Cardy relation to prove directly that the top-degree
Floer class is invertible.

Recall that
\[
    \QH^*(Q^n;\Lambda)
    \cong\frac{\Lambda[H]}{(H^{n+1}-4qH)}
\]
by \cite{Bea95}, where $H$ is the hyperplane class
and $q$ is the quantum parameter associated to a line.
The primitive idempotents correspond to the eigenvalues
of $H$, namely $0$ and the $n$th roots of $4q$.
We have $Q_0(Q^n)=\Lambda e_0$, where
\[
    e_0=1_X-\frac{H^{\star n}}{4q}.
\]
Indeed, from the relation $H^{\star(n+1)}=4qH$ we obtain
$H\star e_0=0$ and $e_0\star e_0=e_0$.
Since $|H|=2$ and $|q|=2n$, the only possible quantum
correction to $H^{\smile n}$ is a multiple of $q1_X$.
As the classical top-degree part of $H^{\star n}$
is $2[\pt]$, we have
\begin{equation}\label{eq:theta-odd-quadric}
    \theta_{e_0}
    =\langle1_X,e_0\rangle_X
    =-\frac{1}{4q}\langle1_X,H^{\star n}\rangle_X
    =-\frac{1}{2q}.
\end{equation}

\begin{lemma}\label{lem:odd-quadric-square}
Let $n\geq3$ be odd, and let $L\subset Q^n$ be a
closed connected spin monotone Lagrangian with
$N_L=2n$. Consider a brane $K_0=(L,\mathbf 1)$ and let
$u_0\in\HF^n(K_0,K_0)$ be the Floer lift of the
positive generator of $H^n(L;\Z)$.
Then $\mathcal D(K_0)=\{e_0\}$, and
\[
    u_0\star u_0=\varepsilon q\,1_{K_0},
    \qquad
    \varepsilon=(-1)^{n(n+1)/2+1}.
\]
The same identity holds over the Novikov field
of any coefficient field $\mathbb K$, with the
sign reduced to $\mathbb K$.
\end{lemma}

\proof
Work first over $\Lambda$.
Since $N_L=2n>n+1$, the pearl differential has
no positive-Maslov terms. For $j=0,n$ or $n<j<2n$,
\[
    \HF^j(K_0,K_0)=
    \begin{cases}
        \Lambda1_{K_0}, & j=0,\\
        \Lambda u_0, & j=n,\\
        0, & n<j<2n.
    \end{cases}
\]
By the curvature identity,
$\CO^0_{K_0}(c_1(Q^n))=0$.
Since $c_1(Q^n)=nH$ and $Q_0(Q^n)=\Lambda e_0$,
the unital closed--open map detects exactly $e_0$.

A contribution of Maslov index $\mu$ to
$\OC^0_{K_0}(u_0)$ has classical degree $2n-\mu$.
Thus only the Maslov-zero contribution can pair
nontrivially with $\one_X$. This contribution
is the classical Gysin map, up to sign.
Indeed, the constant disk with one boundary input and one interior output has a rigid marked domain.
We obtain
$\tau_{K_0}(u_0)=\pm1$.
Since $\OC^0_{K_0}(u_0)\in\Lambda e_0$ by
adjunction, we obtain
$\OC^0_{K_0}(u_0)=\pm\theta_{e_0}^{-1}e_0$.
Hence, by \eqref{eq:theta-odd-quadric},
\[
    \langle\OC^0_{K_0}(u_0),
    \OC^0_{K_0}(u_0)\rangle_X
    =\theta_{e_0}^{-1}=-2q.
\]

By the $\Z/2n$-grading, write
$u_0\star u_0=c\,1_{K_0}$.
The Cardy operator
$\Phi(x)=(-1)^{|x|}u_0\star x\star u_0$
vanishes on $\HF^j(K_0,K_0)$ for $0<j<n$,
since $\HF^{n+j}(K_0,K_0)=0$.
On the two remaining degrees,
\[
    \Phi(1_{K_0})=c\,1_{K_0},
    \qquad
    \Phi(u_0)=-c\,u_0.
\]
As $n$ is odd, $\operatorname{Str}(\Phi)=2c$.
From the signed Cardy identity \eqref{eq:signed-cardy}, it follows that $c=\varepsilon q$.

To establish the identity over arbitrary
coefficient fields, fix a spin structure and
consider the integral pearl algebra over
$S_\Z=\Z[t,t^{-1}]$, with $|t|=2n$.
Since its differential has no positive-Maslov
terms, the integral orientation generator
$u_\Z$ satisfies
\[
    u_\Z\star u_\Z=c_\Z\,t\,1_{K_0}
\]
for some $c_\Z\in\Z$.
Under the module-compatible PSS isomorphism and extension to
complex Novikov coefficients, $u_\Z$ maps to
$u_0$ and $t$ to $q$. From the preceding computation, we obtain $c_\Z=\varepsilon$.

Compatibility of the pearl operations with
change of coefficients now proves the claim over every
coefficient field.
In characteristic two the signed counts reduce
to the corresponding unoriented counts.
\proofend

We can now apply the periodicity results in
both parities.

\begin{theorem}\label{thm:quadric-topological}
Let $n\geq2$ and let $L\subset Q^n$ be a closed
connected Lagrangian. If $n\geq5$ is odd, assume
that $L$ is spin.
Then the following are equivalent:
\begingroup\renewcommand{\theenumi}{\roman{enumi}}
\renewcommand{\labelenumi}{\textup{(\theenumi)}}\begin{enumerate}
    \item $H_1(L;\Z/n)=0$;
    \item $L$ is monotone and $N_L=2n$;
    \item $L$ is homeomorphic to $S^n$.
\end{enumerate}\endgroup
\end{theorem}

\proof
The implication \textup{(iii)}$\Rightarrow$\textup{(i)}
is immediate, and
\textup{(i)}$\Rightarrow$\textup{(ii)}
follows from Lemma~\ref{lem:even-maslov}(b).

Assume that \textup{(ii)} holds.
Then $N_L=2n$, $a=n$ and $r=2$, with $N_L>n+1$.

If $n$ is even, the ruling class $\alpha$ is an
integral homogeneous quantum unit of degree $a$.
By Corollary~\ref{prop:integral-periodicity}, $L$ is simply
connected and
$H^*(L;\mathbb F_2)\cong H^*(S^n;\mathbb F_2)$.
For $n=2$, the conclusion follows from the classification of closed surfaces. For $n\geq4$, the same
corollary implies that $L$ is spin and has the
integral cohomology of $S^n$.

If $n$ is odd, $L$ is orientable by
Lemma~\ref{lem:even-maslov}(a).
For $n=3$, it is therefore spin, since every
orientable three-manifold is parallelizable.
By Lemma~\ref{lem:odd-quadric-square}, the top-degree
Floer class is invertible over every coefficient
field. Proposition~\ref{prop:floer-periodicity}(e)
then implies that $L$ is a simply connected
integral homology sphere.
Therefore, in either parity $L$ is a homotopy sphere
by the Hurewicz and Whitehead theorems.
The generalized Poincar\'e conjecture~\cite{Smale61,Freedman82,Perelman02,Perelman03,PerelmanExtinction} implies
that $L$ is homeomorphic to $S^n$.
\proofend 

For $n\geq5$, the topological conclusion implies the smooth one
whenever the Kervaire--Milnor group $\Theta_n$ of homotopy $n$-spheres
is trivial. This is known for $n\in\{5,6,12,56,61\}$
\cite{AppKervaireMilnor63,AppWangXu17,AppBHHM20}, and Wang--Xu
conjecture that these are the only such dimensions above four
\cite{AppWangXu17}. Together with the uniqueness of smooth structures
in dimensions two and three \cite{AppMoise52}, this gives
$L\cong_{\mathrm{diff}}S^n$ for $n\in\{2,3,5,6,12,56,61\}$.

In particular, for $n\geq3$, no integral homology
$n$-sphere with nontrivial fundamental group admits
a Lagrangian embedding into $Q^n$.
In dimension three, the theorem also rules out
Lagrangian embeddings of lens spaces $L(p,q)$
with $p>1$ and $3\nmid p$, including $\R\P^3$.
Indeed, these manifolds satisfy condition~(i)
of Theorem~\ref{thm:quadric-topological}, and the required
spin condition, when applicable, is automatic.

\begin{remark}\label{rem:NL-threshold}
Condition~(ii) of Theorem~\ref{thm:quadric-topological}
can equivalently be stated as $L$ being monotone
with $N_L>n$. Indeed, $N_L$ divides $2N_X=2n$,
since the Maslov index of a spherical class is
twice its Chern number. The following example
shows that this bound is sharp in even dimensions
$n\geq 4$, and that the spin assumption is necessary
in odd dimensions $n\geq5$.
\end{remark}

\begin{example}[Real forms in quadrics]
\label{ex:real-quadrics}
For $k+l=n$, consider the antiholomorphic involution
of $Q^n$ given by
\[
    [z_0:\cdots:z_{n+1}]\longmapsto
    [\bar z_0:\cdots:\bar z_k:
     -\bar z_{k+1}:\cdots:-\bar z_{n+1}].
\]
Writing $z_j=x_j$ for $j\leq k$ and $z_j=ix_j$ for
$j>k$, its fixed point set is the Lagrangian
\[
    L_{k,l}=
    \bigl\{[x]\in\R\P^{n+1}\,\bigm|\,
    x_0^2+\cdots+x_k^2=x_{k+1}^2+\cdots+x_{n+1}^2\bigr\}
    \cong(S^k\times S^l)/(\Z/2),
\]
where $\Z/2$ acts by the antipodal map on both
factors. For $l=0$, this is the vanishing sphere.

Assume that $k,l\geq2$. Then
$\pi_1(L_{k,l})\cong\Z/2$. Let
$x\in H^1(L_{k,l};\Z/2)$ be the restriction
of the generator of $H^1(\R\P^{n+1};\Z/2)$.
Since $L_{k,l}$ is a two-sided hypersurface
of $\R\P^{n+1}$, we have
\[
    w(TL_{k,l})=(1+x)^{n+2}.
\]
In particular, $w_1(L_{k,l})=nx$, so
$L_{k,l}$ is orientable if and only if $n$
is even. Since $H^1(L_{k,l};\R)=0$, the
argument of Lemma~\ref{lem:even-maslov}(b) shows
that $L_{k,l}$ is monotone.
Moreover, the Maslov homomorphism modulo $2n$
descends to $\pi_1(L_{k,l})\cong \Z/2$,
so $N_L\in\{n,2n\}$.

 If $n$ is odd, then $L_{k,l}$ is
      non-orientable and $N_L=n$.
      On the other hand, $H_1(L_{k,l};\Z/n)=0$.
      Thus the spin assumption in
      Theorem~\ref{thm:quadric-topological} cannot be
      dropped for odd $n\geq5$.

If $n$ is even, then $N_L=2n$ would imply,
      by Theorem~\ref{thm:quadric-topological}, that
      $L_{k,l}$ is homeomorphic to a sphere,
      contradicting $\pi_1(L_{k,l})\cong \Z/2$.
      Hence $N_L=n$, which shows that the bound
      in Remark~\ref{rem:NL-threshold} is sharp for
      even $n\geq4$.
\end{example}

\subsection{A Lagrangian Hopf invariant one theorem}
\label{subsec:hopf}

We now determine the integral cohomology ring of a Lagrangian with large
minimal Maslov number when quantum cohomology contains an integral homogeneous
unit. From \cref{prop:integral-periodicity} and classical
cohomology operations, we obtain the following
topological classification.

\begin{theorem}\label{thm:hopf}
Let $L\subset X$ be a closed connected monotone
Lagrangian of dimension $n\geq2$ with $N_L>n+1$.
Set $a:=N_L-n$. Assume that
$\QH^*(X;\Z[q,q^{-1}])$ contains a homogeneous unit
of degree $\pm a$ modulo $N_L$. If $a=2$, assume also that
$L$ is spin. Then $L$ is simply connected and
\[
    H^*(L;\Z)\cong\Z[y]/(y^r),
    \qquad |y|=a,\quad r=N_L/a.
\]
Moreover, at least one of the following holds:
\begingroup\renewcommand{\theenumi}{\roman{enumi}}
\renewcommand{\labelenumi}{\textup{(\theenumi)}}\begin{enumerate}
\item $r=2$, and $L$ is a homotopy sphere;
\item $a=2$, and $L$ is homotopy equivalent to $\C\P^{r-1}$;
\item $a=4$, and $L$ has the integral cohomology ring
      of $\H\P^{r-1}$;
\item $a=8$, $r=3$, and $L$ has the integral cohomology
      ring of $\OP^2$.
\end{enumerate}\endgroup
\end{theorem}

\proof
By Corollary~\ref{prop:integral-periodicity}, $a$ is even,
$a$ divides $N_L$, and $L$ is simply connected.
Moreover, $L$ is spin, either by hypothesis if
$a=2$ or by the same corollary if $a>2$.
It follows that $H^*(L;\Z)\cong\Z[y]/(y^r)$ with $|y|=a$.

If $r=2$, then $L$ is a homotopy sphere by
Proposition~\ref{prop:floer-periodicity}(e).

Assume now that $r\geq3$.
By simple connectivity and successive applications of the Hurewicz theorem, choose a map $S^a\to L$ representing a generator of $H_a(L;\Z)$. Replacing it by a mapping cylinder inclusion, the relative homology of the pair vanishes through degree $2a-1$. Successive applications of relative Hurewicz then realize a generator of $H_{2a}(L,S^a;\Z)$ by a relative disk. Its attaching map $f\colon S^{2a-1}\to S^a$ defines a two-cell complex $S^a\cup_f D^{2a}$ mapping to $L$ and inducing isomorphisms in cohomology in degrees $a$ and $2a$. The square of its bottom generator is a top generator, so $f$ has Hopf invariant $\pm1$.
By Adams' Hopf invariant one theorem
\cite{Adams60}, applied to this two-cell complex,
we have $a\in\{2,4,8\}$.
Moreover, by Adem's theorem
\cite[Theorem~2.2]{Adem53}, if $a=8$,
then $r=3$.

Finally, if $a=2$, then
$L\simeq\C\P^{r-1}$ by
Proposition~\ref{prop:floer-periodicity}(e).
This proves the claim.
\proofend

All four cases occur, with $N_L=2N_X$. The vanishing
sphere in $Q^n$ for even $n$ gives~(i). The antidiagonal
$\C\P^k\subset\C\P^k\times\C\P^k$, the fixed point set of
$(x,y)\mapsto(\bar y,\bar x)$, gives~(ii); it is spin
for odd $k$, and the hyperplane class of either factor
is a unit of degree two. The cases~(iii) and~(iv)
are discussed in Remark~\ref{rem:hopf-examples}.

\medskip
\proofof{Corollary~\ref{cor:intro-Fano-product}}
Theorem~\ref{main:hopf} gives $L\simeq\C\P^m$. By homotopy
invariance of $w_2$, we have $0=w_2(L)=(m+1)y\bmod 2$, so $m$ is odd.
Since $\pi_1(L)=0$, every relative disk class comes from a sphere.
Thus the Fano index is $N_X=N_L/2=m+1$.

We claim that $b_2(X)\geq2$. Write $c=c_1(X)$ and work over $\Q$.
Up to inversion and multiplication by a power of $q$, the given
unit $u$ has degree two. Since $|q|=2m+2$ and $\dim_{\R}X=4m$,
$$
    u=\alpha+q^{-1}\gamma,\qquad \mbox{for some }\,
    \alpha\in H^2(X;\Q), \;\; \gamma\in H^{2m+4}(X;\Q).
$$
As $c$ is a K\"ahler class, hard Lefschetz gives $\gamma=c\smile\beta$
for some $\beta\in H^{2m+2}(X;\Q)$. By degree,
$c\star\beta=\gamma+q\delta$ with $\delta\in H^2(X;\Q)$.
If $b_2(X)=1$, then $\alpha-\delta$ is a multiple of $c$, so
$u=(\alpha-\delta)+q^{-1}c\star\beta$ lies in the ideal generated
by $c$. But $\CO_L^0(c)=i_L^*c=0$ since $2<N_L$ and $L$ is
Lagrangian, whereas $\CO_L^0(u)$ is a unit in the non-zero algebra
$\HF^*(L,L)$ (Lemma~\ref{lem:cover-module}). This proves the claim.
Wi\'sniewski's theorem for Fano $2m$-folds of index $m+1$ \cite{Wisniewski90}
now gives $X\cong\C\P^m\times\C\P^m$.

Each hyperplane class $h_j$ satisfies $h_j^{\star(m+1)}=q$.
As $2<N_L$, its closed--open image $i_L^*h_j$ is non-zero modulo
every prime, hence generates $H^2(L;\Z)$ as in the proof of
Corollary~\ref{prop:integral-periodicity}. Since $c=(m+1)(h_1+h_2)$,
we may take $y=i_L^*h_1=-i_L^*h_2$. 
Since $L$ is Lagrangian, $TX|_L=TL \oplus JTL \cong TL \otimes_{\R} \C$.
Together with $c(T\C\P^m)=(1+h)^{m+1}$, we obtain
$$
c(TL\otimes\C) \,=\, i_L^*c(TX)
       \,=\, (1+y)^{m+1}(1-y)^{m+1} \,=\, (1-y^2)^{m+1}.
$$
Thus $p_j(TL)=(-1)^j c_{2j}(TL\otimes\C)=\binom{m+1}{j}y^{2j}$.

Since $L\simeq\C\P^m$ and $p(TL)$ is standard, a remark of Dessai--Wilking
\cite[Remark~1.4(a)]{DessaiWilking04} gives a tangential homotopy equivalence
$f\colon L\to\C\P^m$, i.e.\ $TL$ and $f^*T\C\P^m$ are stably
isomorphic. By the same remark, this is equivalent to the existence
of a diffeomorphism $L\times\R^k\to\C\P^m\times\R^k$ for some $k$.
For $m=1$ we use the classification of surfaces. For $m=3$,
$p_1(TL)=4y^2$ gives the diffeomorphism by Wall's classification \cite{Wall66}.
For $m=5,7$, Kasilingam's theorem \cite[Theorem~C(1)]{Kasilingam26} applied to the
tangential homotopy equivalence gives the homeomorphism.
\proofend

For Grassmannians of planes, the periodicity
generator can be identified with the restriction
of a Schubert class. This allows us to determine
the first Pontryagin class of the Lagrangian
and, in low dimensions, to strengthen the
topological conclusion of Theorem~\ref{thm:hopf}.

\begin{corollary}\label{cor:Gr-HP}
Let $m\geq2$, and consider $\Gr(2,2m)$ with its standard Kähler form,
up to scaling. Let $L\subset\Gr(2,2m)$ be a closed
connected Lagrangian. Assume that $H_1(L;\Z/2m)=0$,
or that $L$ is monotone with $N_L>4m-3$. Then $L$ is
simply connected, spin and monotone with $N_L=4m$,
and
\[
    H^*(L;\Z)\cong\Z[y]/(y^m),
    \qquad |y|=4,
    \qquad
    p_1(L)=\pm(2m-4)\,y.
\]
Moreover, there is a homeomorphism~$f \colon L \to P$ onto the real form
$P := \H\P^{m-1}$ of \cref{rem:hopf-examples} with
$TL \cong f^*TP$ and~$i \simeq j \circ f$, where~$i,j$ are the
inclusions of~$L,P$ in~$\Gr(2,2m)$. For~$m = 3,4$ the manifolds~$L,P$
are diffeomorphic, and for~$m = 4$ we may take~$f$ to be a
diffeomorphism.
For every~$m$ the unit sphere bundle of the tautological bundle
restricted to~$L$ is diffeomorphic to~$S^{4m-1}$.
\end{corollary}

\proof
Write $X=\Gr(2,2m)$, so that $N_X=2m$ and
$n=\dim_\C X=4m-4$.

Assume first that $H_1(L;\Z/2m)=0$. Then $H_1(L;\Z)$
is finite of order prime to $2m$, and in particular
of odd order. Hence $L$ is orientable, and the
argument of Lemma~\ref{lem:even-maslov}(b) shows that
$L$ is monotone with $N_L=2N_X=4m$.
If instead $L$ is monotone with $N_L>4m-3$, then
$N_L=4m$ by Remark~\ref{rem:NL-threshold}, since every
proper divisor of $4m$ is at most $2m\leq4m-4$.

Thus $N_L=4m>n+1$, the number $a=N_L-n=4$ divides
$N_L$, and $r=m$. The Schubert class $\sigma_{11}$ is
an integral homogeneous unit of degree four, since
$\sigma_{11}\star\sigma_{2m-2}=q$ \cite{Bertram97}.
By Theorem~\ref{thm:hopf}, $L$ is simply connected and spin,
and $H^*(L;\Z)\cong\Z[y]/(y^m)$ with $|y|=4$.

We may take $y=i_L^*\sigma_{11}$. Indeed, by the proof
of Corollary~\ref{prop:integral-periodicity}, the invertible
class $\sigma_{11}\bullet1_L$ is represented by a
class in $H^4(L;\Z)$ whose reduction modulo every
prime is non-zero, hence by a generator. Since
$4<N_L$, this class is the classical restriction of
$\sigma_{11}$, as in Subsection~\ref{subsec:pearl}.

Let $i=i_L$ and $j$ be the inclusions in $X$ of $L$ and of the real form
$P:=\H\P^{m-1}$ discussed in \cref{rem:hopf-examples}. Since~$P$ is also Lagrangian, we have
$TX|_K = TK \oplus JTK \cong TK \otimes_{\R} \C$ for~$K = L,P$.
Let~$S$ be the tautological bundle, $E = i^*S$ and~$\ga = j^*S$
the tautological quaternionic line. We have already seen that
$$
 H^*(L;\Z) \,\cong\, \Z[y]/(y^m), \qquad y \,=\, i^*\sigma_{11} \,=\, c_2(E) .
$$
Since~$H^2(L;\Z) = 0$, we can fix a unit section~$\kappa$ of~$\det E$.
This reduces the structure group to~$\SU(2) \cong \Sp(1)$, making~$E$
a quaternionic line.

In dimension~$4m - 4$, $P$ classifies quaternionic lines and~$X$
complex two-plane bundles.
Thus~$E \cong f^*\ga$ for some~$f \colon L \to P$, and
$i \simeq j \circ f$ since both maps classify~$E$.
Since~$f^*c_2(\ga) = y$, $f$ induces an isomorphism on integral
cohomology. By simple connectivity it is a homotopy
equivalence.

We show that $f$ is tangential, that is, $TL$ and~$f^*TP$ are stably
isomorphic. Recall that $TX\cong S^\vee\otimes Q$, where $[Q]=2m-[S]$. In complex $K$-theory, this yields
\[
[TX]=2m[S^\vee]-[\operatorname{End}S]\in K^0(X).
\]
Since $L$ and $P$ are both Lagrangian, we have $TL\otimes\mathbb{C}\cong i_L^*TX$ and
$TP\otimes\mathbb{C}\cong j^*TX$, and therefore
\[
[TL\otimes\mathbb{C}]=f^*[TP\otimes\mathbb{C}] \in K^0(L).
\]
This shows that the class
$\delta:=[TL]-f^*[TP]\in KO^0(L)$ becomes trivial after complexification. Complexification followed by realification is multiplication by two, and hence $2\delta=0$. Since $KO^0(L)\cong KO^0(P)$ is torsion-free \cite[\S5]{BKHP}, it follows that
$\delta=0$.

We orient~$L$ so that~$\deg f = 1$.
Both Euler numbers then equal~$m$, so~$TL \cong f^*TP$.
For~$m \geq 3$, $f$ is homotopic to a homeomorphism by Basu--Kasilingam~\cite[Theorem~5.5]{BKHP}. For~$m = 2$, $L$ is
homeomorphic to~$S^4$~\cite{Freedman82} and degree
classifies self-maps of~$S^4$.

Since $L$ is Lagrangian, we have
$TX|_L\cong TL\otimes\C$, and hence
\[
    p_1(L)=-i_L^*c_2(X).
\]
Writing $TX=S^\vee\otimes Q$ in terms of the
tautological and quotient bundles, we have
\[
    c_2(S^\vee)=\sigma_{11},
    \qquad c_2(Q)=\sigma_2
                  =\sigma_1^2-\sigma_{11}.
\]
Since $H^2(L;\Z)=0$, the first Chern classes
of both bundles vanish upon restriction to $L$.
The formula for the second Chern class of a
tensor product then gives
\[
    i_L^*c_2(X)=(2m-2)i_L^*\sigma_{11}+2i_L^*\sigma_2=(2m-4)i_L^*\sigma_{11}.
\]
Therefore, $p_1(L)=-(2m-4)y$ for this choice of generator.

For $m=2$, this is also the case $n=4$ of
\cref{thm:quadric-topological}, since $\Gr(2,4)\cong Q^4$.
For $m=3$, $L$ is a closed simply connected smooth
eight-manifold with $H_*(L;\Z)\cong\Z^3$. Orient $L$
so that $y^2[L]=1$. Then
\[
    p_1(L)^2[L]=4=p_1(\H\P^2)^2[\H\P^2].
\]
Such manifolds are determined up to diffeomorphism
by this Pontryagin number \cite[Corollary~B]{KramerStolz07}.
Hence $L$ is diffeomorphic to $\H\P^2$.

We now take~$f$ to be a homeomorphism. Since~$E \cong f^*\ga$,
it lifts to a homeomorphism of disc bundles~$D(E) \to D(\ga)$
with boundary map~$\gS = S(E) \to S^{4m-1}$.
The lift is tangential since the tangent bundles are pulled back
from~$TL \oplus E$ and~$TP \oplus \ga$. Now~$D(\ga)$ is the spin
manifold~$\H\P^m$ minus an open ball. In this situation
Brumfiel~\cite[pp.~381, 384 and Corollary~5.5\textup{(i)}]{Brumfiel}
shows that~$\gS$ is standard if it bounds a parallelisable manifold.

The unitary frame bundle~$F(E)$ is Lagrangian in~$\C^{2m \times 2}$
as the inverse image of~$L$ under symplectic reduction
$\{B \mid B^*B = I_2\} \to X$, $B \mapsto \im B$.
A frame is determined by its first vector and its determinant,
so our section~$\kappa$ gives a diffeomorphism
$$
 F(E) \,\longrightarrow\, \gS \times S^1,
 \qquad (v,w) \,\longmapsto\, (v,z),
 \qquad v \wedge w \,=\, z\kappa .
$$
The loop~$z \mapsto (v,zw)$ generates~$\pi_1(F(E))$.
It moves the tangent planes by~$A_z = \operatorname{diag}(I_{2m},zI_{2m})$,
so~$\det(A_z)^2 = z^{4m}$ gives minimal Maslov number~$4m$.
Ekholm, Kragh and Smith~\cite[end of \S2.3]{EKSExotic} therefore
give the required filling, so~$\gS$ is standard.

For~$m = 4$ the Hopf map~$S^{15} \to P$ induces an injection on
concordance classes of smooth structures~\cite[Theorem~4.6\textup{(ii)}]{BKHP}.
It sends the class of~$(L,f)$ to that of the pulled-back sphere
bundle~$\gS$~\cite[(4.1) and Proposition~4.4]{BKHP}.
Thus~$(L,f)$ represents the standard smooth structure on~$P$,
so~$f$ is homotopic to a diffeomorphism~\cite[Definition~2.2]{BKHP}.
\proofend

The tautological sequence~$0 \to S \to X \times \C^{2m} \to Q \to 0$
has fibre
\[
 0 \,\longrightarrow\, V \,\longrightarrow\, \C^{2m}
 \,\longrightarrow\, \C^{2m}/V \,\longrightarrow\, 0
\]
at a two-plane~$V$. It splits orthogonally. Since
$T_V X = \Hom(V,\C^{2m}/V)$, tensoring by~$S^\vee$ and restricting
to~$L$ gives
\[
 \End E \oplus (TL \otimes_{\R} \C) \,\cong\, (E^\vee)^{\oplus 2m} .
\]
The Chern roots of~$E$ are~$x,-x$ with~$x^2 = -y$, and those
of~$\End E$ are~$0,0,2x,-2x$. Thus
$c(TL \otimes_{\R} \C) = (1 + y)^{2m}/(1 + 4y)$.
Since~$p_k(L) = (-1)^k c_{2k}(TL \otimes_{\R} \C)$, we obtain
\[
 p(L) \,=\, \frac{(1 - y)^{2m}}{1 - 4y} ,
 \qquad p_1(L) \,=\, -(2m - 4)y .
\]

\begin{corollary}\label{cor:Cayley}
Consider $E_6/P_1$ with its standard K\"ahler form, up to scaling.
Let $L\subset E_6/P_1$ be a closed connected
Lagrangian. Assume that $H_1(L;\Z/12)=0$, or that $L$ is monotone
with $N_L>17$.
Then $L$ is monotone with $N_L=24$, $L$ is simply connected and spin,
and $L$ is diffeomorphic to the real Cayley plane $\OP^2$.
\end{corollary}

\proof
The complex Cayley plane $X=E_6/P_1$ has complex
dimension $16$ and minimal Chern number $12$.
If~$H_1(L;\Z/12) = 0$, then~$H^1(L;R) = 0$ for~$R = \R$ and~$\Z/24$.
Thus~$H^2(X,L;R) \to H^2(X;R)$ is injective. Since~$\mu_L$ maps
to~$2c_1(X)$, it is proportional to area and vanishes modulo~$24$.
Hence~$N_L = 24$ as~$N_L$ divides~$2N_X$.
Since $N_L$ divides $24$, the hypothesis $N_L>17$ also forces
$N_L=24$. Thus $a=8$ and $r=3$.

By \cite[Theorem~3.3]{CMP07}, the point class
is invertible in
$\QH^*(E_6/P_1;\Z[q,q^{-1}])$.
Its degree is $32\equiv8\pmod{24}$, so the
cohomology-ring and simple-connectivity conclusions follow from \cref{thm:hopf}.

Let $P=\OP^2$ be the real form discussed in \cref{rem:hopf-examples}. As in the
proof of \cref{cor:Gr-HP}, we have $TX|_K = TK \oplus JTK \cong TK \otimes_{\R} \C$
for $K = L,P$. The ring~$H^*(X;\Q)$ has generators~$h,s$ of degrees~$2,8$
\cite[Proposition~2.2]{CMPI}. Since~$h$ vanishes on~$L$ and~$P$,
only the monomial~$s^2$ can pair nontrivially with either fundamental
class. Thus~$[L]$ and~$[P]$ are proportional. For~$K = L,P$ the normal
bundle is~$JTK$, so~$|[K] \cdot [K]| = \chi(K) = 3$.
Hence~$[L] = \pm [P]$. Since~$p_2(TK) = c_4(X)|_K$,
$|\int_K p_2(K)^2|$ is the same for~$L$ and~$P$.
They are therefore diffeomorphic by Kramer--Stolz~\cite[Corollary~B]{KramerStolz07}.
\proofend

\begin{remark}\label{rem:hopf-examples}
The cases~(iii) and~(iv) of Theorem~\ref{thm:hopf} are
realized by real forms.
Identify $\C^{2m}$ with $\H^m$, with the complex
structure given by right multiplication by~$i$.
Right multiplication by~$j$ is complex antilinear,
so it induces an antiholomorphic isometric involution
of $\Gr(2,2m)$. Its fixed point set is the space
$\H\P^{m-1}$ of quaternionic lines, a Lagrangian
of dimension $4m-4$.
Since $\H\P^{m-1}$ is simply connected, it satisfies
the hypotheses of Corollary~\ref{cor:Gr-HP}, and it realizes
case~(iii) with $N_L=2N_X=4m$.
Similarly, the Cayley plane
$\OP^2=F_4/\mathrm{Spin}(9)$ is the fixed point set
of an antiholomorphic involution of $E_6/P_1$
\cite{Leung79,Takeuchi84}. It is simply connected,
so the argument of Lemma~\ref{lem:even-maslov}(b) shows
that it is monotone with $N_L=2N_X=24$, and it
realizes case~(iv).

Both ambient manifolds have semisimple quantum
cohomology: for $\Gr(2,2m)$ see the proof of
Corollary~\ref{cor:cubic-products}; for $E_6/P_1$
see \cite{CMP10}.
\end{remark}

\section{Maslov characters and grading symmetry}
\label{sec:maslov}

The preceding section used invertible quantum
classes to constrain Lagrangian topology.
We now study a different consequence of the
grading of quantum cohomology.

The grading defines an automorphism $\sigma$
which permutes the primitive idempotents of
quantum cohomology. We show that this action
corresponds, on the Lagrangian side, to twisting
the local system on a brane by a character
determined by its Maslov class.

This correspondence gives restrictions on which
idempotents a brane can detect. Combined with
the Cardy relation and the periodicity arguments
of Section~\ref{sec:topology}, it also yields topological
restrictions on Lagrangians with large minimal
Maslov number.

Throughout this section, we assume $N_X\geq2$.

\subsection{The grading automorphism and homogeneous units}
\label{subsec:sigma}

We first study the action of the grading
automorphism on primitive idempotents and
determine which degrees admit invertible classes
in the sum of the factors belonging to an orbit.

Set $\eta=e^{\pi i/N_X}$. For a homogeneous
class $x\in H^a(X;\Lambda)$, define
\[
    \sigma(x):=\eta^a x.
\]
Since the quantum product is homogeneous modulo $2N_X$,
for homogeneous classes $x,y$ we have
\[
    \sigma(x\star y)
    =\eta^{|x|+|y|}(x\star y)
    =\sigma(x)\star\sigma(y).
\]
Thus $\sigma$ is a unital $\Lambda$-algebra
automorphism of $\QH^*(X;\Lambda)$ satisfying $\sigma^{2N_X}=\id$.

Since every idempotent of a supercommutative algebra
in characteristic zero is even, the induced action
on primitive idempotents factors through $\Z/N_X$.

Since $\sigma(c_1)=\eta^2c_1$, for every
$k\geq1$ we have
\[
    \sigma\bigl((c_1-w\one_X)^{\star k}\star x\bigr)
    =
    \eta^{2k}(c_1-\eta^{-2}w\one_X)^{\star k}
        \star\sigma(x).
\]
It follows that
\[
    \sigma(Q_w(X))=Q_{\eta^{-2}w}(X).
\]
In particular, every primitive idempotent with
nontrivial stabilizer belongs to $Q_0(X)$, and
every brane detecting it has curvature zero.

For a primitive idempotent $e$, write
$\Stab(e)\subset\Z/N_X$ for its stabilizer and
$s(e)=\lvert\Stab(e)\rvert$ for its order.
An orbit $O$ with stabilizer order $s=s(O)$ has
size $r=N_X/s$. Put
\[
    1_O:=\sum_{e'\in O}e'.
\]
\begin{lemma}
\label{lem:orbit-units}
Let $O$ be an orbit of primitive idempotents and
set $s=N_X/|O|$. Then $1_O\QH^*(X;\Lambda)$
admits a homogeneous unit of degree $b$ modulo
$2N_X$ if and only if $2s\mid b$.
\end{lemma}

\proof
Let $u$ be such a unit and fix $e\in O$.
Since $\sigma^r(e)=e$, the automorphism
$\sigma^r$ preserves the local algebra
$e\QH^*(X;\Lambda)$ and acts trivially on its
residue field $\Lambda$.
The invertible element $e\star u$ satisfies
$\sigma^r(e\star u)=\eta^{rb}(e\star u)$.
Passing to the residue field gives $\eta^{rb}=1$,
which is equivalent to $2s\mid b$.

Conversely, assume $b=2sk$ modulo $2N_X$. Then
\[
    f_k:=\sum_{j=0}^{r-1}
        \eta^{-2sjk}\sigma^j(e)
\]
satisfies $\sigma(f_k)=\eta^{2sk}f_k$ and
$f_k\star f_{-k}=1_O$. Thus $f_k$ is a homogeneous
unit of degree $b$.
\proofend

Writing $n:=\frac12\dim_\R X$, the grading
automorphism acts on the quantum Poincar\'e
pairing by
\[
    \langle\sigma(x),\sigma(y)\rangle_X
    =\eta^{2n}\langle x,y\rangle_X.
\]
It follows that $\theta_{\sigma(e)}=\eta^{2n}\theta_e$.
If $e$ is a field factor and $s=\lvert\Stab(e)\rvert$,
then $\sigma^{N_X/s}(e)=e$ and $\theta_e\neq0$,
so $\eta^{2nN_X/s}=1$. Therefore, $s\mid n$.

\subsection{Maslov characters and local systems}
\label{subsec:maslov-char}\label{subsec:wide-varieties}

We now describe the effect of the grading
automorphism on individual branes.
The idea is to modify the holonomy weight of
each disk by a root of unity determined by
its Maslov index. Our assumption on fundamental
groups allows us to realize this modification
by twisting the local system on $L$.

Let $L\subset X$ be a closed connected spin monotone
Lagrangian with minimal Maslov number $N_L=2d$.
Put
\[
    H_2^D(X,L):=
    \operatorname{im}\bigl(
        \pi_2(X,L)\longrightarrow H_2(X,L;\Z)
    \bigr),
\]
and denote by
\[
    \partial_D:H_2^D(X,L)\longrightarrow H_1(L;\Z)
\]
the boundary homomorphism.
Since $L$ is orientable, its Maslov homomorphism
$\mu_L:H_2^D(X,L)\to\Z$ takes values in $2\Z$.

By assumption, the inclusion $i:L\hookrightarrow X$
induces the trivial homomorphism on fundamental groups.
The relative homotopy sequence
\[
    \pi_2(X) \xrightarrow{j} \pi_2(X,L)
    \xrightarrow{\partial_\pi} \pi_1(L) \xrightarrow{i_*} \pi_1(X)
\]
therefore gives $\im\partial_\pi=\pi_1(L)$ and $\ker\partial_\pi=\im j$. Since the Maslov index restricts to twice the first
Chern number on spherical classes, we have
\[
    \mu_L\circ j=2c_1(X),
    \qquad
    \mu_L(\ker\partial_\pi)=2N_X\Z.
\]
The induced homomorphism $\bar\mu_L:H_1(L;\Z)
    \longrightarrow 2\Z/2N_X\Z$ is defined via the following commutative diagram:
\[
    \begin{CD}
    \pi_2(X,L) @>{h_D}>> H_2^D(X,L) @>{\mu_L}>> 2\Z \\
    @V{\partial_\pi}VV @V{\partial_D}VV @VV{\mathrm{mod}\;2N_X}V \\
    \pi_1(L) @>>{\mathrm{ab}}> H_1(L;\Z) @>>{\bar\mu_L}> 2\Z/2N_X\Z.
    \end{CD}
\]
Let $\mathcal X(L):=
    \Hom(H_1(L;\Z),\C^\times)$
be the rank-one character group, including characters
which are nontrivial on torsion.
We define the \emph{Maslov character} of $L$ by
\[
    \chi_L:=\eta^{\bar\mu_L}
    \in\mathcal X(L).
\]
Our assumption on fundamental groups ensures
that every loop in $L$ bounds a disk in $X$,
and the ambiguity in its Maslov index is a
multiple of $2N_X$.

By construction, $ \chi_L(\partial_D A)=\eta^{\mu_L(A)}$ for all $A\in H_2^D(X,L)$.
Since $\im\mu_L=2d\Z$ and $d\mid N_X$, we have $\im\chi_L=\langle\eta^{2d}\rangle$ and $\ord(\chi_L)=N_X/d$.
Therefore,
\[
    \ker\bigl(
        \Z/N_X\longrightarrow\mathcal X(L),
        \ j\longmapsto\chi_L^j
    \bigr)
    =\langle N_X/d\rangle.
\]
In particular, $\chi_L=1$ if and only if $N_L=2N_X$.
Therefore, $H_1(L;\Z)=0$ implies $N_L=2N_X$.
More generally, if $H_1(L;\Z)$ has finite exponent
$M$, then $N_X/d\mid M$.

\begin{remark}[Gradings]
\label{rem:gradable}
Assume that $X$ admits a $2N_X$-fold Maslov cover,
equivalently that $2c_1(X)$ vanishes in
$H^2(X;\Z/2N_X)$; see \cite[Lemma~2.2]{Seidel00}.
The obstruction to grading $L$ with respect to
such a cover is a class in $H^1(L;\Z/2N_X)$.
Since the inclusion induces the trivial homomorphism
on fundamental groups, this obstruction is independent
of the choice of ambient Maslov cover and agrees
with the reduced Maslov class $\bar\mu_L$.
Therefore, $L$ admits a $\Z/2N_X$-grading if and only if $\chi_L=1$.

When the ambient Maslov cover exists, we call such
a Lagrangian \emph{gradable}.
More generally, reducing the ambient cover modulo
$N_L$ gives a Maslov cover with respect to which
$L$ admits a $\Z/N_L$-grading. The construction of $\chi_L$ itself, and the
equivariance identities below, do not require
the existence of an ambient Maslov cover.
\end{remark}

The Maslov character defines an action of $\Z/N_X$
on $\mathcal X(L)$ by multiplication.
We shall be interested in its restriction to the
rank-one wide variety
\[
    \mathcal W(L):=
    \{\rho\in\mathcal X(L)\mid
        (L,\rho)\text{ is wide}\}.
\]
Its intersection with the identity component of
$\mathcal X(L)$ is the wide variety of
Biran--Cornea \cite[Section~3]{BirCor12}.
Their algebraicity argument applies equally on
each component of the character group.

We now describe the effect of Maslov twisting on
the Floer operations and the length-zero closed--open
map. Fix a valuation-zero rank-one local system $\rho$
on $L$, and define $\rho_j:=\rho\chi_L^j$, for $j\in\Z$.
We use the same auxiliary data for all the local
systems $\rho_j$, and write
\[
    C^*:=C^*_{\mathrm{Morse}}(L)\otimes\Lambda,
    \qquad
    C_X^*:=C^*_{\mathrm{Morse}}(X)\otimes\Lambda,
\]
with their classical $\Z$-gradings. A pearly configuration with disk components in
classes $A_1,\ldots,A_l$ has total class
\[
    A=\sum_{i=1}^l A_i\in H_2^D(X,L)
\]
and weight
\[
    \prod_{i=1}^l
        T^{\omega(A_i)}\rho(\partial_D A_i)
    =T^{\omega(A)}\rho(\partial_D A).
\]
Replacing $\rho$ by $\rho_j$ multiplies this weight
by a scalar depending only on the total Maslov index:
\begin{equation}\label{eq:twisted-weight}
    \rho_j(\partial_D A)
    =\eta^{j\mu_L(A)}\rho(\partial_D A).
\end{equation}
For the pearl differential and product, write
\[
    \mu_\rho^k
    =\sum_{A\in H_2^D(X,L)}
        T^{\omega(A)}
        \rho(\partial_D A)\mu_A^k,
    \qquad k=1,2,
\]
where the unweighted operations $\mu_A^k$ are
independent of $\rho$ and satisfy
\[
    \mu_A^k
    (C^{a_1}\otimes\cdots\otimes C^{a_k})
    \subseteq
    C^{a_1+\cdots+a_k+2-k-\mu_L(A)}.
\]
The same notation applies to the curvature
$\mu_\rho^0=w(L,\rho)\one_L$, whose contributions
have Maslov index two.
Similarly, a pearl representative of the length-zero
closed--open string map is given by
\[
    \operatorname{co}_\rho^0
    =\sum_{A\in H_2^D(X,L)}
        T^{\omega(A)}
        \rho(\partial_D A)\operatorname{co}_A^0, 
        \qquad \operatorname{co}_A^0:
    C_X^a\longrightarrow C^{a-\mu_L(A)}.
\]
Under the module-compatible PSS identification,
this induces the length-zero closed--open string map
$\CO^0_{(L,\rho)}$ on cohomology
\cite{Zap15}.

By monotonicity and degree counting, only finitely
many Maslov indices occur for each operation.
Compactness then gives finite weighted counts of
rigid configurations.

For $j\in\Z$, define a degree-preserving
$\Lambda$-linear automorphism
\[
    S_\eta^j:C^*\longrightarrow C^*,
    \qquad
    S_\eta^j|_{C^a}=\eta^{-ja}\id.
\]
On the ambient Morse complex, we also write
$\sigma^j$ for multiplication by $\eta^{ja}$
in classical degree $a$.
Although this rescaling commutes with the Morse
differential only up to a scalar, it preserves
cocycles and coboundaries and induces the grading
automorphism of quantum cohomology defined in
Subsection~\ref{subsec:sigma}.

The following theorem relates Maslov twisting
to the cyclic grading of quantum cohomology.
The identities in~(a) parallel the computation of Chow--Leung \cite{ChowLeung}, who use it to construct a twisted $A_\infty$-functor under a stronger ambient divisibility assumption. Part~(c) is the analogous computation for the closed--open string map, with an interior marked point.
A related symmetry, based on Novikov monodromy and twisting by prequantum holonomy, was introduced by Fukaya \cite{FukayaGalois03}. Equivariance of the closed--open map for this symmetry is established in \cite[Lemma~7.14]{FukayaGalois26}. With the monotone normalization $\omega(\beta)=\mu_L(\beta)/(2N_X)$, the prequantum character, whenever the construction is available, agrees with the Maslov character on disk boundaries. Fukaya's identity is semilinear with respect to Novikov monodromy, whereas the identity in (c) below is $\Lambda$-linear and relates the Maslov character directly to the grading automorphism of quantum cohomology.

\begin{theorem}\label{prop:equivariance}
Set $K=(L,\rho)$ and
$K_j=(L,\rho_j)$. Then the following hold
for every $j\in\Z$.

\begingroup\renewcommand{\theenumi}{\alph{enumi}}
\renewcommand{\labelenumi}{\textup{(\theenumi)}}\begin{enumerate}

\item The self-Floer operations satisfy
\begin{equation}\label{eq:equivariance}
    \mu_{\rho_j}^k\circ(S_\eta^j)^{\otimes k}
    =\eta^{j(2-k)}S_\eta^j\circ\mu_\rho^k
\end{equation}
for $k=0,1,2$.

\item The curvatures satisfy
\[
    w(L,\rho_j)=\eta^{2j}w(L,\rho),
\]
and $S_\eta^j$ induces an isomorphism of
$\Z/N_L$-graded unital algebras
\[
    S_\eta^j:
    \HF^*(K,K)\xrightarrow{\cong}
    \HF^*(K_j,K_j).
\]

\item The diagram
\[
    \begin{CD}
    \QH^*(X;\Lambda) @>{\sigma^j}>> \QH^*(X;\Lambda) \\
    @V{\CO^0_{(L,\rho_j)}}VV @VV{\CO^0_{(L,\rho)}}V \\
    \HF^*(K_j,K_j) @<<{S_\eta^j}< \HF^*(K,K)
    \end{CD}
\]
commutes. In particular,
\begin{equation}\label{eq:detected-sets}
    \mathcal D(L,\rho_j)
    =\sigma^{-j}\mathcal D(L,\rho),
\end{equation}
and $\mathcal D(L,\rho)$ is invariant under the
subgroup $H_d:=\langle N_X/d\rangle\subseteq\Z/N_X$, acting on primitive idempotents by powers of $\sigma$.

\end{enumerate}\endgroup
\end{theorem}

\proof
\textup{(a)}
Let $x_i\in C^{a_i}$ be homogeneous inputs and
put $a=\sum_i a_i$.
The contribution in class $A$ has output of
classical degree $a+2-k-\mu_L(A)$. Using \eqref{eq:twisted-weight}, we obtain
\[
\begin{aligned}
    &\mu_{\rho_j}^k
        (S_\eta^j x_1,\ldots,S_\eta^j x_k)
    \\
    &\quad=
    \sum_A T^{\omega(A)}
        \rho(\partial_D A)
        \eta^{j(\mu_L(A)-a)}
        \mu_A^k(x_1,\ldots,x_k)
    \\
    &\quad=
    \eta^{j(2-k)}
        S_\eta^j\mu_\rho^k(x_1,\ldots,x_k),
\end{aligned}
\]
where the last equality follows from the classical
degree of $\mu_A^k(x_1,\ldots,x_k)$.
This proves \eqref{eq:equivariance}.

\medskip
\noindent\textup{(b)}
Taking $k=0,1,2$ in \eqref{eq:equivariance} gives,
respectively,
\[
    w(L,\rho_j)\one_L
    =\eta^{2j}w(L,\rho)\one_L,\qquad
    \mu_{\rho_j}^1 S_\eta^j
    =\eta^j S_\eta^j\mu_\rho^1,\qquad
    \mu_{\rho_j}^2(S_\eta^j\otimes S_\eta^j)
    =S_\eta^j\mu_\rho^2.
\]
The second identity shows that $S_\eta^j$ maps
cocycles to cocycles and coboundaries to
coboundaries, and hence induces an isomorphism
on cohomology.
The third identity gives multiplicativity,
and the isomorphism is unital since
$S_\eta^j(\one_L)=\one_L$.

\medskip
\noindent\textup{(c)}
Let $x\in C_X^a$ be homogeneous.
Since $\operatorname{co}_A^0(x)$ has classical
degree $a-\mu_L(A)$, we have
\[
\begin{aligned}
    S_\eta^j\operatorname{co}_\rho^0
        (\sigma^j x)
    &=
    \sum_A T^{\omega(A)}
        \rho(\partial_D A)
        \eta^{ja}
        \eta^{-j(a-\mu_L(A))}
        \operatorname{co}_A^0(x)
    \\
    &=
    \sum_A T^{\omega(A)}
        \rho(\partial_D A)
        \eta^{j\mu_L(A)}
        \operatorname{co}_A^0(x)
    \\
    &=
    \sum_A T^{\omega(A)}
        \rho_j(\partial_D A)
        \operatorname{co}_A^0(x)
    \\
    &=\operatorname{co}_{\rho_j}^0(x).
\end{aligned}
\]
Passing to cohomology gives
\[
    \CO^0_{(L,\rho_j)}
    =S_\eta^j\circ\CO^0_{(L,\rho)}
        \circ\sigma^j.
\]
Since $S_\eta^j$ is invertible, a primitive
idempotent $e$ is detected by $(L,\rho_j)$ if and
only if $\sigma^j(e)$ is detected by
$(L,\rho)$. This proves \eqref{eq:detected-sets}.
Finally, $\rho_{N_X/d}=\rho$ gives the
$H_d$-invariance.
\proofend

In particular, the wide variety $\mathcal W(L)$
is invariant under Maslov twisting.
The induced action of $\Z/(N_X/d)$ on the character
group, and hence on the wide variety, is free.

If $N_L=2N_X$, then
$\chi_L=1$ and \eqref{eq:detected-sets} implies
that every detected set is a union of full
$\sigma$-orbits.
We obtain a topological restriction in terms of the stabilizer of a field factor detected by a brane, via this equivariance and the mixed-object Cardy relation.

\begin{corollary}\label{thm:support}
If a brane $(L,\rho)$ detects a field factor $e$, then $H^*(L;\chi_L^j)\neq0$ for every $j\in\Stab(e)$.
\end{corollary}

\proof
Fix $j\in\Stab(e)$ and put $K=(L,\rho)$ and
$K_j=(L,\rho\chi_L^j)$.
By \eqref{eq:detected-sets}, both branes detect $e$
and hence have the same curvature.

The mixed Cardy relation as after \cref{cor:field-factor-rigidity} gives $\HF^*(K,K_j)\ne0$.
Since the relative local system is $\chi_L^j$,
Lemma~\ref{lem:filtered-orthogonality} gives
$H^*(L;\chi_L^j)\neq0$.
\proofend

\subsection{Lagrangians with large minimal Maslov number}
\label{subsec:gradable}

We now study Lagrangians with $N_L>\dim L$
that detect a field factor.
In this range, the degree-zero part of Floer
cohomology is one-dimensional, while the Cardy
relation imposes strong restrictions on the
Floer algebra.
The following elementary algebraic lemma allows
us to combine these two observations and obtain
invertible homogeneous Floer classes.

\begin{lemma}
\label{lem:graded-division}
Let $M$ be a positive integer and let $A$ be a
finite-dimensional $\Z/M$-graded $\Lambda$-algebra.
Assume that the underlying ungraded algebra is
semisimple and that $A^0=\Lambda\cdot1$.
Then every non-zero homogeneous element of $A$
is invertible.

In particular, there are a divisor $c$ of $M$,
an element $z\in A^c$ and $\lambda\in\Lambda^\times$
such that
\[
    A\cong\Lambda[z]/(z^{M/c}-\lambda)
\]
as graded algebras, and
\[
    \dim_\Lambda A^b=
    \begin{cases}
        1,&c\mid b,\\
        0,&c\nmid b.
    \end{cases}
\]
\end{lemma}

\proof
Let $a\in A$ be homogeneous and non-zero.
Since $A$ is semisimple, the graded left ideal
$I=Aa$ admits a left $A$-linear projection
$\pi:A\to I$.
Setting $\varepsilon=\pi(1)\in I$, we have $a=\pi(a)=a\varepsilon$.
Taking the component of degree $|a|$ gives
$a=a\varepsilon_0$, where $\varepsilon_0$ is
the degree-zero component of $\varepsilon$.
Since $A^0=\Lambda\cdot1$ and $a\neq0$, we obtain
$\varepsilon_0=1$.
As $I$ is graded, this implies $1\in I=Aa$.
Thus $a$ has a left inverse and, by finite
dimensionality, is invertible.

If $u,v\in A^b$ are non-zero, then
$u^{-1}v\in A^0=\Lambda\cdot1$.
Hence every non-zero homogeneous component is
one-dimensional.

Moreover, the degrees of the non-zero homogeneous
components form a subgroup of $\Z/M$, since
products and inverses of homogeneous units
are homogeneous units.
Write this subgroup as $\langle c\rangle$,
where $c\mid M$, and choose $0\neq z\in A^c$.

The powers $1,z,\ldots,z^{M/c-1}$ form a
homogeneous basis of $A$, and
$z^{M/c}=\lambda$ for some
$\lambda\in\Lambda^\times$, proving the claim.
\proofend

\begin{theorem}
\label{thm:gradable}
Let $L\subset X$ be a closed connected spin monotone
Lagrangian of dimension $n\geq2$ with $N_L=2d>n$.
Set $H_d:=\langle\sigma^{N_X/d}\rangle$.
Assume that a brane $K=(L,\rho)$ detects a field
factor. Then:
\begingroup\renewcommand{\theenumi}{\alph{enumi}}
\renewcommand{\labelenumi}{\textup{(\theenumi)}}\begin{enumerate}
\item $K$ is wide, and $\mathcal D(K)$ is a single
      $H_d$-orbit $O$ consisting of field factors.

\item If $n$ is even, then $L$ is simply connected
      and $N_L=2N_X$. Moreover, $O$ is a full
      $\sigma$-orbit with stabilizer order
      $s=s(O)$ satisfying $2s=2N_X-n$.
      We have
      \[
          \HF^*(K,K)\cong\Lambda^{N_X/s},
          \qquad
          \HF^*(K^e,K^e)\cong\Lambda
          \quad(e\in O),
      \]
      as algebras, and
      \[
          H^*(L;\C)\cong\C[y]/(y^{N_X/s}),
          \qquad |y|=2s.
      \]

\item If $n$ is odd, then $N_L=2n$, $O=\{e\}$
      for a single field factor $e$, and
      $\HF^*(K,K)\cong\Cl_1$ as superalgebras.
      Moreover, $\pi_1(L)$ is finite and
      \[
          H^*(L;\C)\cong H^*(S^n;\C).
      \]
      Moreover $N_X=n$ and $\sigma(e)=e$.
\end{enumerate}\endgroup
In particular, the theorem applies to every non-zero
brane with $N_L>n$ whenever the zero sector of
$\QH^*(X;\Lambda)$ is semisimple.
\end{theorem}

\proof
Set $A=\HF^*(K,K)$.
Since $N_L>n\geq2$ and $N_L$ is even, we have
$N_L\geq4$. Thus $K$ has zero curvature and
detects only factors in the zero sector.

Since $N_L>n$, the only possible non-zero differential
in the Oh spectral sequence occurs when $N_L=n+1$
and maps $H^n(L;\Lambda)$ to $H^0(L;\Lambda)$.
Such a differential would kill the unit,
contradicting $A\neq0$.
Hence $K$ is wide, and
\[
    A^b\cong H^b(L;\Lambda),
    \qquad 0\leq b<N_L.
\]
In particular, $A^0=\Lambda\cdot1_K$.
The closed--open map intertwines
$\sigma^{N_X/d}$ with the grading automorphism
$R$ of $A$ given by
\[
    R(x)=e^{\pi i|x|/d}x.
\]
Thus $\mathcal D(K)$ is invariant under $H_d$.
For each orbit $O'\subseteq\mathcal D(K)$,
the idempotent
\[
    p_{O'}=\CO_K^0\left(\sum_{e\in O'}e\right)
\]
is non-zero and fixed by $R$, so it belongs to
$A^0=\Lambda\cdot1_K$.
Hence $p_{O'}=1_K$.
Since distinct orbits give orthogonal idempotents,
$\mathcal D(K)$ consists of a single orbit $O$.
The grading automorphism identifies the
quantum factors along $O$, so all of them
are fields by hypothesis.
This proves (a).

In fact $d=N_X$. To see this, assume $N_X>n$. The sum of the primitive idempotents in the full $\sigma$-orbit of the detected field factor is a nonzero $\sigma$-fixed class in $Q_0(X)$. Since $2N_X>2n$, the fixed subspace of $\QH^*(X;\Lambda)$ is $H^0(X;\Lambda)=\Lambda\one_X$. Hence this idempotent is $\one_X$. As $c_1(X)$ annihilates every field factor in this orbit, it follows that $c_1(X)=0$, contradicting the finiteness of $N_X$. Therefore $N_X\leq n$. Since $d\mid N_X$ and $d>n/2$, necessarily $d=N_X$. In particular, $O$ is a full $\sigma$-orbit.

By Corollary~\ref{cor:field-factor-rigidity}, we have
\[
    A=\bigoplus_{e\in O}A_e,
\]
where each $A_e=\CO_K^0(e)A$ is a simple superalgebra.
In particular, $A$ is semisimple as an
ungraded algebra.
Since $A^0=\Lambda\cdot1_K$,
Lemma~\ref{lem:graded-division} gives
\[
    A\cong\Lambda[z]/(z^k-\lambda),
    \qquad |z|=c,\quad k=N_L/c,
    \quad\lambda\in\Lambda^\times.
\]
The non-zero homogeneous components occur
in degrees $0,c,\ldots,N_L-c$.
By wideness and orientability, the largest
such degree is $n$. Therefore, $c=N_L-n$.

Since $N_L$ is even, $c$ and $n$ have the same
parity. If $c$ is odd and $k\geq3$, then
$2c<N_L$, so the Floer square of $z$ admits
no positive-Maslov corrections and agrees
with its classical cup square.
The latter vanishes by graded commutativity,
contradicting invertibility.
Thus, when $c$ is odd, we have $k=2$ and
$c=n$.

In particular, $c\geq2$ in either parity,
so $N_L>n+1$.
Applying the rank-one brane version of
Proposition~\ref{prop:floer-periodicity} to the
homogeneous unit $z$ of degree $c=N_L-n$,
we obtain
\[
    H^*(L;\C)\cong\C[y]/(y^k),
    \qquad |y|=c,
\]
and $\pi_1(L)$ is finite.
Moreover, $L$ is simply connected if $c$ is even.

Assume first that $n$ is even.
Then $c$ is even, so $A$ is purely even.
Since $\Lambda$ is algebraically closed of
characteristic zero, its presentation gives $A\cong\Lambda^k$.
Each simple factor $A_e$ is therefore
isomorphic to $\Lambda$, and $|O|=k$.
Since $L$ is simply connected, the relative
homotopy sequence gives $N_L=2N_X$.
Thus $d=N_X$ and $O$ is a full $\sigma$-orbit.
Writing $s=s(O)$, we have
\[
    \frac{N_X}{s}=|O|=k=\frac{2N_X}{c}.
\]
Hence $c=2s=2N_X-n$, proving (b).

Assume now that $n$ is odd.
Then $k=2$, $c=n$ and $N_L=2n$.
After rescaling $z$, the presentation of $A$
gives $A\cong\Cl_1$.
Since $\Cl_1$ is a simple superalgebra,
$O$ consists of a single field factor $e$.
The cohomology ring of $L$ is that of $S^n$
by the above application of
Proposition~\ref{prop:floer-periodicity}.

Finally, since $d=N_X$ by the argument above and $d=n$, we have $N_X=n$ and $\sigma(e)=e$.
This proves (c).

The last claim follows because every
non-zero brane under consideration has zero
curvature and therefore detects a field factor
whenever the zero sector is semisimple.
\proofend

With the hypotheses of Theorem~\ref{thm:gradable}, the Floer algebra
of $K$ is $\Lambda^{N_X/s}$ in even dimension and $\Cl_1$ in odd
dimension. Therefore, if two such branes detecting a common
factor are to be isomorphic up to shift, their Lagrangians must
intersect in at least $N_X/s$ points in even dimension and at least
two in odd dimension, provided the intersection is transverse.

\begin{corollary}
\label{cor:gradable-uniqueness}
Let $K=(L,\rho)$ and $K'=(L',\rho')$ satisfy the hypotheses of
Theorem~\ref{thm:gradable}, and assume that they detect a common primitive
idempotent. Then $K'\cong K$ or $K'\cong K[1]$ in $D^\pi\Fuk(X)$, and
$K'\cong K$ if $n$ is odd. Therefore, $L\cap L'\neq\emptyset$. If $L$ and
$L'$ intersect transversally, then
\[
    \#(L\cap L')\geq\dim_\Lambda\HF^*(K,K)=
    \begin{cases}
      N_X/s, & n\text{ even},\\
      2, & n\text{ odd},
    \end{cases}
\]
where $s$ is the stabilizer order of the detected orbit.
\end{corollary}

\proof
By Theorem~\ref{thm:gradable}, $N_L=N_{L'}$, and $\mathcal D(K)$,
$\mathcal D(K')$ are orbits of the same group which share an element. Hence
they coincide; call this orbit $O$.

If $n$ is odd, then $O=\{e\}$ and $eD^\pi\Fuk(X)\simeq\Perf(\Cl_1)$ by
Theorem~\ref{thm:field-rigidity}. This category is semisimple, and its
objects with endomorphism algebra $\Cl_1$ are isomorphic to the simple
module, which is isomorphic to its own shift. Hence $K'\cong K$.

Let $n$ be even. Then $eD^\pi\Fuk(X)\simeq\Perf(\Lambda)$ for every $e\in O$. By
Theorem~\ref{thm:gradable}(b), the summands $K^e$ and $K'^e$ have
endomorphism algebra $\Lambda$. An object of $\Perf(\Lambda)$ with endomorphism
algebra $\Lambda$ is $\Lambda$ or $\Lambda[1]$. Hence $K'^e\cong K^e[\varepsilon_e]$, and
$\HF^*(K^e,K'^e)$ is one-dimensional of parity $\varepsilon_e$.

It remains to show that $\varepsilon_e$ is independent
of $e$. By Theorem~\ref{thm:gradable}(b), both Lagrangians
are simply connected and have minimal Maslov number
$2N_X$.

If $X$ admits a $2N_X$-fold Maslov cover, choose
gradings on $L$ and $L'$ with respect to this cover.
Otherwise, work with the universal cover
$p\colon\widetilde X\to X$.
Since $\widetilde X$ is simply connected and has
the same spherical Chern numbers as $X$, the
Hurewicz and universal coefficient theorems give
$2c_1(T\widetilde X)=0$ in
$H^2(\widetilde X;\Z/2N_X)$.
Thus $\widetilde X$ admits a $2N_X$-fold Maslov cover.
The lifts of $L$ and $L'$ are simply connected
and hence admit gradings compatible with their
orientations.

Fixing a lift $\widetilde L$ of $L$, the intersection
generators of the mixed Floer complex decompose
according to the lifts $\widetilde L'_\gamma$ of
$L'$ which they meet.
Floer strips lift with boundary on the same pair
of lifted Lagrangians, so the differential
preserves this decomposition.
The chosen gradings induce a $\Z/2N_X$-grading
on each corresponding subcomplex, refining
its parity grading.

Similarly, the triangles defining the right
$\HF^*(K,K)$-module action lift to $\widetilde X$
with boundary on the corresponding lifted
Lagrangians.
The graded Floer product has degree zero, and
the cyclic grading on the self-Floer input
agrees with its original grading modulo
$N_L=2N_X$.
Since $\CO_K^0$ preserves this grading, the
resulting $\Z/2N_X$-grading on $\HF^*(K,K')$
is compatible with the quantum module structure.

Write
\[
    \HF^*(K,K')
    =\bigoplus_{e\in O}e\cdot\HF^*(K,K'),
\]
where $e\cdot\HF^*(K,K')
    =\HF^*(K^e,K'^e)$. The degree rescaling $S(x)=\eta^{|x|}x$ preserves parity and satisfies
\[
    S(a\cdot x)=\sigma(a)\cdot S(x).
\]
It therefore induces a parity-preserving
isomorphism
\[
    \HF^*(K^e,K'^e)
    \cong
    \HF^*(K^{\sigma(e)},K'^{\sigma(e)}).
\]
Since these spaces are one-dimensional, we obtain
$\varepsilon_e=\varepsilon_{\sigma(e)}$.
As $O$ is a single orbit, all the shifts agree.
Therefore,
\[
    K'\cong\bigoplus_{e\in O}K'^e
       \cong\bigoplus_{e\in O}K^e[\varepsilon]
       \cong K[\varepsilon].
\]
In the odd case, the isomorphism $K'\cong K$ gives $\dim_\Lambda\HF^*(K,K')=2$. In the even case, the preceding decomposition gives $\dim_\Lambda\HF^*(K,K')=|O|=N_X/s$. In either case the mixed Floer cohomology is nonzero, so the Lagrangians intersect. When the intersection is transverse, its points give the generators of the Floer complex, and hence their number is at least this dimension.
\proofend

The following recovers and extends the categorical identification and intersection consequences obtained by Smith \cite[\S5.4]{SmithProlegomenon} for simply connected Lagrangians in even-dimensional quadrics.

\begin{corollary}
\label{cor:quadric-uniqueness}
Let $L\subset Q^n$ satisfy the equivalent
conditions of Theorem~\ref{thm:quadric-topological},
and let $S\subset Q^n$ be a Lagrangian sphere. Then $L \cong S$ or
$L\cong S[1]$ in $D^\pi\Fuk(Q^n)$, and $L \cong S$ if $n$ is odd. In
particular, $L$ meets $S$, in at least two points if the intersection is
transverse.
\end{corollary}

\proof
By Theorem~\ref{thm:quadric-topological}, $L$ is homeomorphic
to $S^n$. In particular, both $L$ and $S$ are
simply connected and spin.
By the relative homotopy sequence and the vanishing
of their real first cohomology, both are monotone
with $N_L=N_S=2n$.
Hence both are wide, and their spin structures
and rank-one local systems are unique.

For odd $n$, we have $Q_0(Q^n)=\Lambda e_0$,
as computed in the proof of
Lemma~\ref{lem:odd-quadric-square}.
For even $n=2m$, the quantum cohomology
presentation preceding
Theorem~\ref{thm:quadric-topological} gives
\[
    H^{\star(n+1)}=4qH.
\]
Therefore, multiplication by $H$ vanishes on $Q_0(Q^n)$
and is invertible on its complement, so
\[
    Q_0(Q^n)\cong\QH^*(Q^n;\Lambda)/(H)
    \cong
    \frac{\Lambda[\alpha]}
         {(\alpha^2-(-1)^{m+1}q)}.
\]
This is a product of two fields exchanged by
$\sigma$, since $\sigma(\alpha)=-\alpha$.

In either parity, the primitive idempotents
of $Q_0$ form a single orbit under $\sigma$.
Both branes have zero curvature and maximal
Maslov number, so by Theorem~\ref{thm:gradable} they
detect every primitive idempotent of $Q_0$.
The result now follows from
Corollary~\ref{cor:gradable-uniqueness}.
\proofend

Combined with the theorem of Kobayashi--Ochiai
\cite{KobayashiOchiai73}, Theorem~\ref{thm:gradable}
characterizes quadrics among Fano manifolds by
the existence of Lagrangians with sufficiently
large minimal Maslov number.

\begin{corollary}
\label{cor:quadric-characterization}
Let $X$ be a Fano manifold of complex dimension
$n\geq2$ with a monotone K\"ahler form, and let
$L\subset X$ be a closed connected spin monotone
Lagrangian. Assume that a brane on $L$ detects a
field factor, and that $N_L>n$ if $n$ is odd, and $N_L>\frac{3}{2}n$ if $n$ is even.
Then $X$ is biholomorphic to $Q^n$, and $L$ is
homeomorphic to $S^n$.
\end{corollary}

\proof
Since $X$ is Fano, it is simply connected, and
its minimal Chern number $N_X$ coincides with
its Fano index. By the theorem of
Kobayashi--Ochiai \cite{KobayashiOchiai73},
we have $N_X\leq n+1$, with $N_X=n$ if and
only if $X$ is biholomorphic to $Q^n$.

Since $N_L$ divides $2N_X$ and $N_L>n\geq2$,
we have $N_X\geq2$, so Theorem~\ref{thm:gradable}
applies.

If $n$ is odd, then $N_X\leq n+1<2n$, and
Theorem~\ref{thm:gradable}(c) gives $N_L=2N_X=2n$.

If $n$ is even, put $r=N_X/s$, with $s$ as in
Theorem~\ref{thm:gradable}(b). Since $2s=2N_X-n$,
we have
\[
    N_L=2N_X=\frac{r}{r-1}\,n.
\]
In particular, $r\geq2$, and the assumption
$N_L>3n/2$ forces $r=2$. Thus again
$N_L=2N_X=2n$.
It follows that $X$ is biholomorphic to $Q^n$.
After rescaling the symplectic form, Moser's
argument identifies $X$ symplectically with
$Q^n$ equipped with its standard monotone
K\"ahler form. Since $N_L=2n$,
Theorem~\ref{thm:quadric-topological} implies that
$L$ is homeomorphic to $S^n$.
\proofend

\begin{remark}\label{rem:quadric-characterization}
If $Q_0(X)$ is semisimple and $N_L>n+1$,
then the assumption that a brane on $L$
detects a field factor is automatic: every
brane on $L$ is wide, hence non-zero, and
has curvature zero. In particular, the bound $N_L>3n/2$ in even
dimensions is sharp, as shown by the
Lagrangians $\H\P^2\subset\Gr(2,6)$ and
$\OP^2\subset E_6/P_1$, for which
$N_L=3n/2$ and the ambient quantum cohomology
is semisimple (see Remark~\ref{rem:hopf-examples}).

The argument also gives a purely symplectic
obstruction to the existence of Lagrangians
with $H_1(L;\Z) = 0$.
Assume that $Q_0(X)$ is semisimple and that
$X$ contains a closed connected spin Lagrangian
$L$ with $H_1(L;\Z)=0$. Then $L$ is monotone
with $N_L=2N_X$, by the argument in the proof
of Lemma~\ref{lem:even-maslov}(b).
If $\frac{n+1}{2}<N_X<n$ for odd $n$, and $ \frac{3n}{4}<N_X<n$ for even $n$,
every brane on $L$ is wide and detects a
field factor, and the preceding argument
forces $N_X=n$, a contradiction.
Compare \cite[Corollary~6.5.5]{BirCor07}.
\end{remark}

\section{Lagrangian superpotentials}
\label{sec:monotone-tori}

In contrast to the preceding section, we now study Lagrangians whose
cohomology is generated in degree one, such as tori. We relate the
critical locus of the superpotential to the quantum factors detected
by the corresponding branes, and use the grading symmetry of quantum
cohomology to obtain a criterion for the non-constancy of the
superpotential.

Throughout this section, we assume that $N_X\geq2$.
Unless otherwise stated, $L\subset X$ denotes a closed connected spin
monotone Lagrangian of positive dimension with torsion-free $H_1(L;\Z)$
and cohomology generated in degree one:
\[
    H^*(L;\C)=\langle H^1(L;\C)\rangle_{\mathrm{alg}}.
\]

\subsection{Critical loci and the wide variety}
\label{subsec:superpotential-wide}

We denote by $K_\rho=(L,\rho)$ the brane associated to a character $\rho$.
The normalized Maslov-two superpotential is a regular function
\[
    W_L: \mathcal X(L)\to \C, \qquad W_L(\rho):=\sum_{\mu_L(A)=2}n_A\rho(\partial_D A),
\]
where $n_A$ is the signed count of Maslov-two disks in class $A$ through
a generic point of $L$. By monotonicity, the curvature is
\[
    w(L,\rho)=T^{a_L}W_L(\rho),
\]
where $a_L$ is the area, fixed by monotonicity for Maslov index two. If $N_L>2$, there
are no such disks and $W_L=0$.

Choose a basis $\gamma_1,\ldots,\gamma_r$ of $H_1(L;\Z)$, with dual
basis $x_1,\ldots,x_r$ of $H^1(L;\Z)$. The corresponding multiplicative
coordinates on $\mathcal X(L)$ are $z_i(\rho)=\rho(\gamma_i)$.
Writing $D_i$ for the logarithmic derivatives, we put
\[
    \operatorname{Crit}(W_L)
    :=\{\rho\in\mathcal X(L)\mid
        D_iW_L(\rho)=0\text{ for all }i\}.
\]

Work in the positive pearl model transferred to
$H^*(L;\C)\otimes\Lambda_0$.
For $N_L=2$, the identities of Biran--Cornea
\cite[Propositions~3.3.1 and~3.3.4]{BirCor12}
give, up to the fixed sign conventions,
\begin{equation}
\label{eq:BC-potential-differential}
    d_\rho x_i=T^{a_L}D_iW_L(\rho)\,1_{K_\rho}.
\end{equation}
At a wide character,
\begin{equation}
\label{eq:BC-potential-hessian}
    x_i\star_\rho x_j+x_j\star_\rho x_i
    =\varepsilon\,T^{a_L}D_iD_jW_L(\rho)\,1_{K_\rho},
\end{equation}
where $\varepsilon\in\{\pm1\}$ depends only on the product conventions.
For $N_L>2$, the positive-Maslov contributions to the differential of
degree-one classes and to their pairwise products vanish by degree
counting.

Thus the first derivatives of $W_L$ determine whether a brane is wide,
while its Hessian determines the Clifford relations in its Floer
algebra. We use these relations to describe the quantum support of the
wide variety.

\begin{proposition}
\label{prop:wide-critical}
\label{prop:wide-support}
The following hold:
\begingroup\renewcommand{\theenumi}{\alph{enumi}}
\renewcommand{\labelenumi}{\textup{(\theenumi)}}\begin{enumerate}
\item For every $\rho\in\mathcal X(L)$, the brane $K_\rho$ is non-zero if
and only if it is wide, and this
holds if and only if $\rho\in\operatorname{Crit}(W_L)$. In particular,
\[
    \mathcal W(L)=\operatorname{Crit}(W_L)\subseteq\mathcal X(L).
\]

\item For every $\rho\in\mathcal W(L)$, the degree-one classes induce a
surjective homomorphism of superalgebras
\[
    \operatorname{Cl}(H^1(L;\Lambda),q_\rho)
    \longrightarrow\HF^*(K_\rho,K_\rho),
\]
which is injective on $H^1(L;\Lambda)$, where $q_\rho$ is proportional
to the logarithmic Hessian of $W_L$ at $\rho$.
If $L$ is a torus, this homomorphism is an isomorphism.

\item Every $\rho\in\mathcal W(L)$ detects a unique primitive quantum
idempotent $e_\rho$. The assignment $\rho\mapsto e_\rho$ is constant on
every connected component $Z$ of $\mathcal W(L)$, and satisfies
\[
    e_{\rho\chi_L^j}=\sigma^{-j}(e_\rho).
\]
In particular, if $Z$ is invariant under the Maslov twist
$\rho\mapsto\rho\chi_L^j$, then its common idempotent $e_Z$ satisfies
$\sigma^j(e_Z)=e_Z$.
\end{enumerate}\endgroup
\end{proposition}

\proof
If $N_L=2$ and $\rho$ is not critical, then
\eqref{eq:BC-potential-differential} shows that the differential of some
degree-one generator is a non-zero multiple of the unit. Over $\Lambda$
this multiple is invertible, so the unit is exact and
$\HF^*(K_\rho,K_\rho)=0$.

Conversely, if $\rho$ is critical, all degree-one classes are Floer
cocycles. This also holds when $N_L>2$, by degree counting, in which
case $W_L=0$. Since the classical cohomology ring is generated in
degree one, Lemma~\ref{lem:wide}(a) implies that $K_\rho$ is wide and that
these classes generate its Floer algebra. This proves (a).

For $\rho\in\mathcal W(L)$, put $V=H^1(L;\Lambda)$ and
$A_\rho=\HF^*(K_\rho,K_\rho)$. When $N_L=2$, define $q_\rho$ by
\[
    q_\rho(x_i,x_j):=\frac{\varepsilon T^{a_L}}{2}
        D_iD_jW_L(\rho),
\]
and when $N_L>2$, put $q_\rho=0$. In either case, the degree-one
classes satisfy the Clifford relations
\[
    x_i\star_\rho x_j+x_j\star_\rho x_i
    =2q_\rho(x_i,x_j)\,1_{K_\rho}.
\]
Since they generate $A_\rho$, there is a surjective homomorphism
$\operatorname{Cl}(V,q_\rho)\to A_\rho$. It is injective on $V$,
since the differential in the transferred pearl model vanishes.
If $L$ is a torus, both algebras have dimension $2^n$, even when
$q_\rho$ is degenerate, so the homomorphism is an isomorphism.
This proves (b).

To prove (c), let
\[
    R_\rho:=\{v\in V\mid q_\rho(v,w)=0\text{ for every }w\in V\}
\]
be the kernel of $q_\rho$. Choosing a nondegenerate complement gives
\[
    \operatorname{Cl}(V,q_\rho)
    \cong B\widehat{\otimes}\bigwedge R_\rho,
\]
where $B$ is a nondegenerate Clifford algebra and hence a simple
superalgebra. The graded two-sided ideal
\[
    J:=B\widehat{\otimes}\bigwedge\nolimits^{\geq1}R_\rho
\]
is nilpotent, and the quotient by $J$ is $B$.
Let $N$ be the image of $J$ in $A_\rho$. Since $A_\rho$ is non-zero and
unital and $N$ is nilpotent, $A_\rho/N$ is non-zero. The induced surjection
$B\to A_\rho/N$ is thus an isomorphism by graded simplicity.

An even central idempotent $p$ of $A_\rho$ therefore maps to zero or
one in $A_\rho/N$. Thus either $p$ or $1-p$ belongs to $N$.
Since a nilpotent ideal contains no non-zero idempotent, we have
$p=0$ or $p=1$. The closed--open images of the primitive quantum
idempotents are orthogonal even central idempotents summing to the
unit. Hence exactly one of them is non-zero.

It remains to show that $e_\rho$ does not change when $\rho$ varies in a connected component of
$\mathcal{W}(L)$. We choose the same auxiliary data for all $\rho$, both for the pearl complex and for
its transfer to $H^*(L;\mathbb{C})\otimes\Lambda_0$. Given a primitive idempotent $f$, we denote by
$c_f(\rho)\in\Lambda$ the coefficient of $1\in H^0(L;\mathbb{C})$ in
$\mathcal{CO}^0_{K_\rho}(f)$. By monotonicity and for degree reasons, only finitely many disk classes
contribute to $c_f(\rho)$. Since $\rho$ only appears through the holonomies of these classes, $c_f$ is a
Laurent polynomial on $\mathcal{X}(L)$ with coefficients in $\Lambda$. For $\rho\in\mathcal{W}(L)$, the transferred differential vanishes and $1$ represents the unit
$\mathbf{1}_{K_\rho}$. By what we have just proved, this means that $c_f(\rho)=1$ if $K_\rho$ detects
$f$ and $c_f(\rho)=0$ if it does not.

It suffices to see that both of these conditions are closed in $\mathcal{W}(L)$. This is not immediate, since the coefficients of $c_f$ lie in $\Lambda$ and not in $\mathbb{C}$. However, there are only
finitely many of them, so we can choose
$\lambda_0=1,\lambda_1,\dots,\lambda_k\in\Lambda$, linearly independent over $\mathbb{C}$, whose
complex span contains them all. Thus we can write $c_f=\sum_i\lambda_ic_{f,i}$, where the
$c_{f,i}$ are Laurent polynomials with complex coefficients. On $\mathcal{W}(L)$, the condition $c_f=0$
is equivalent to $c_{f,i}=0$ for all $i$, and $c_f=1$ is equivalent to $c_{f,0}=1$ and $c_{f,i}=0$ for
$i\geq1$. Both are closed conditions, and $\mathcal{W}(L)$ is the disjoint union of the two
corresponding subsets. Therefore, every connected component is contained in one of the two, and $e_\rho$ is constant on it. The equivariance follows from \cref{prop:equivariance}.
\proofend

The proposition also holds for local systems with holonomy in $\Lambda_0^\times$. For (a), (b) and
the uniqueness of $e_\rho$ the proof is the same, since \eqref{eq:BC-potential-differential} and \eqref{eq:BC-potential-hessian} are identities of
Laurent polynomials in the holonomies. For the last part of (c), let $Z$ be a connected component
of $\mathcal{W}(L)$. By the proof above, $c_{f,0}$ is constant on $Z$, equal to $0$ or $1$, and
$c_{f,i}$ vanishes on $Z$ for $i\geq1$. These are polynomial identities on $Z$, so they
also hold at its $\Lambda$-valued points, and $e_\rho$ is the same for all of them.

We now show that detection of a field factor forces the Clifford form
to be nondegenerate and determines the classical cohomology ring of $L$.

\begin{corollary}
\label{cor:degree-one-rigidity}
\label{cor:torus-field}
Assume that a rank-one brane $K=(L,\rho)$ detects a field factor $e$.
Then $N_L=2$, the character $\rho$ is a nondegenerate critical point
of $W_L$, and
\[
    H^*(L;\C)\cong H^*(T^n;\C),
    \qquad
    \HF^*(K,K)\cong\Cl_n(\Lambda),
\]
as graded rings and superalgebras, respectively.
In particular, $W_L$ is nonconstant.
If $L$ is a torus, then the $\sigma$-orbit of $e$ is free.
\end{corollary}

\proof
By Proposition~\ref{prop:wide-critical}, $K$ is wide, detects only $e$, and the
Clifford algebra surjects onto $A=\HF^*(K,K)$, with the surjection
injective on $V=H^1(L;\Lambda)$.
By Corollary~\ref{cor:field-factor-rigidity}, $A$ is a simple superalgebra.
The image in $A$ of the graded nilpotent ideal generated by $R_\rho$
in the Clifford algebra must therefore vanish. By injectivity on
$V$, this gives $R_\rho=0$.
Hence $q_\rho$ is nondegenerate, and the surjection
$\operatorname{Cl}(V,q_\rho)\to A$ is an isomorphism by graded simplicity
of the Clifford algebra.

Putting $r=\dim_\Lambda V$, wideness gives
$\dim_\C H^*(L;\C)=\dim_\Lambda A=2^r$.
Since the classical cohomology ring is generated in degree one, the
natural surjection
\[
    \bigwedge H^1(L;\C)\longrightarrow H^*(L;\C)
\]
is an isomorphism by dimensional reasons. Comparing top degrees, we obtain
$r=n$, and hence the claimed descriptions of both algebras.
Since $V\neq0$ and $q_\rho=0$ when $N_L>2$, nondegeneracy forces
$N_L=2$. The Hessian identity then gives the nondegeneracy
of the critical point and non-constancy of $W_L$.

If $L$ is a torus, the Maslov character $\chi_L$ has order $N_X$,
since $N_L=2$. For every $j\in\Stab(e)$, Corollary~\ref{thm:support} gives
$H^*(L;\chi_L^j)\neq0$. By Lemma~\ref{lem:twisted-torus}, this implies
$\chi_L^j=1$, so $j\equiv0\pmod{N_X}$ and $\Stab(e)$ is trivial.
\proofend

In particular, every connected component of $\mathcal W(L)$ detecting
a field factor consists of a single nondegenerate critical point.

\subsection{Non-constancy of superpotentials}

Tonkonog asks whether every monotone Lagrangian torus has nonconstant
superpotential \cite[Hypothesis~3.2]{Tonkonog19}, and establishes this
when quantum cohomology is semisimple
\cite[Corollary~3.7]{Tonkonog19}.
The nontriviality of the quantum period provides another criterion
\cite[Lemma~3.4]{Tonkonog19}, via the period identity of
\cite{TonkonogDesc}.
The following criterion uses only the graded algebra $\QH^*(X;\Lambda)$
and is independent of the period identity.

\begin{theorem}
\label{thm:vanishing-potential}
\label{thm:maslov-degree-one}
Assume that $W_L$ is constant. Then $W_L=0$, every brane $K_\rho=(L,\rho)$
is wide, and its Floer algebra is a local supercommutative algebra
generated by the images of $H^1(L;\Lambda)$, with a non-zero graded
nilpotent two-sided ideal. If $L$ is a torus, then
\[
    \HF^*(K_\rho,K_\rho)\cong\bigwedge H^1(L;\Lambda).
\]
Moreover, all these branes detect the same primitive quantum idempotent
$e$ with
\[
    \sigma(e)=e,\qquad e\QH^*(X;\Lambda)\neq\Lambda e.
\]
In particular, if every primitive quantum idempotent fixed by $\sigma$
is a field factor, then $W_L$ is nonconstant and $N_L=2$. Moreover, for every tame almost complex structure $J$, each point of $L$ lies on the boundary of a $J$-holomorphic disk of Maslov index two.
\end{theorem}

\proof
By Theorem~\ref{prop:equivariance}(b), we have
$W_L(\rho\chi_L)=\eta^2W_L(\rho)$. Since $N_X\geq2$, we have
$\eta^2\neq1$, so a constant superpotential must vanish.
By Proposition~\ref{prop:wide-critical}, we obtain
\[
    \mathcal W(L)=\mathcal X(L),
    \qquad
    \bigwedge H^1(L;\Lambda)\longrightarrow\HF^*(K_\rho,K_\rho),
\]
where the displayed homomorphism is surjective, and is an isomorphism
when $L$ is a torus. These claims also hold for valuation-zero
Novikov-valued local systems.

As a quotient of the exterior algebra, $A_\rho=\HF^*(K_\rho,K_\rho)$
is local and supercommutative. The image $N_\rho$ of the positive-degree
ideal is graded and nilpotent, with $A_\rho/N_\rho\cong\Lambda$.
Since $L$ has positive dimension and is wide, $\dim_\Lambda A_\rho>1$,
so $N_\rho\neq0$.

Since $H_1(L;\Z)$ is torsion-free, $\mathcal X(L)$ is connected.
By Proposition~\ref{prop:wide-support}, all branes detect the same primitive
idempotent $e$, including after scalar extension to $\Lambda$.
The character variety is invariant under Maslov twisting, so
$\sigma(e)=e$. By Corollary~\ref{cor:degree-one-rigidity}, detection of a field
factor would imply that $W_L$ is nonconstant. Hence $e$ is not a field
factor.

Therefore, if every $\sigma$-fixed primitive idempotent is a field
factor, then $W_L$ cannot be constant. In particular, $N_L=2$, since
otherwise $W_L=0$.

We now prove the statement about $J$-holomorphic disks. Since $W_L\neq0$, there is a class
$B\in H_2^D(X,L)$ of Maslov index two with $n_B\neq0$. We first consider the case where $J$ is regular.
Let $\mathcal{M}_1(B;J)$ be the moduli space of $J$-holomorphic disks in the class $B$ with one boundary
marked point. Recall that nonconstant disks have Maslov index at least two and that nonconstant spheres
contribute at least $2N_X\geq4$. Since $B$ has Maslov index two,
there is no bubbling, and all the disks in the class $B$ are simple. Therefore, $\mathcal{M}_1(B;J)$ is a closed manifold of
dimension $n$, and by definition the evaluation map $\mathcal{M}_1(B;J)\to L$ has degree $n_B$, which is
independent of $J$. Since $n_B\neq0$, this map is surjective, and thus every point of $L$ lies on the
boundary of a $J$-holomorphic disk of Maslov index two.

If $J$ is any tame almost complex structure, we approximate it by regular ones. More precisely, let
$x\in L$ and let $J_k$ be a sequence of regular almost complex structures converging to $J$. By the first
case, there are $J_k$-holomorphic disks $u_k$ in the class $B$ whose boundary passes through $x$. By
Gromov compactness, see \cite{FZdisk}, a subsequence of the $u_k$ converges to a stable $J$-holomorphic disk
in the class $B$ whose marked point is mapped to $x$. By the same index argument as above, exactly one of
its components is nonconstant, namely a disk $u$ of Maslov index two. The marked point may lie on a
constant component. In that case, however, $x$ is also the image of the boundary node through which this
part of the stable disk is attached to $u$. Thus, in both cases, $x$ lies on the boundary of $u$.
\proofend

The hypothesis of the theorem holds whenever the zero sector $Q_0(X)$
is split semisimple (possibly zero), since every $\sigma$-fixed
primitive idempotent belongs to the zero sector.
It also holds whenever $\sigma$ has no fixed primitive idempotents,
for instance if quantum cohomology contains a homogeneous unit of
non-zero degree modulo $2N_X$, by Lemma~\ref{lem:orbit-units}.
Thus, over $\Lambda$, our criterion extends
\cite[Proposition~4.6]{Smi21}, which gives $N_L=2$ for monotone tori
when quantum cohomology admits a homogeneous unit of degree two.

\medskip
\noindent\textit{Nonsemisimple examples.}
The preceding criterion applies to manifolds whose zero sector is
nonsemisimple and whose quantum cohomology has no homogeneous unit of
degree two.

For $m\geq2$, let $V_m\subset\C\P^{2m+2}$ be a smooth cubic hypersurface
of complex dimension $2m+1$, and put
\[
    X_m:=\Gr(2,2m)\times V_m.
\]
We scale the symplectic forms on the two factors to have the same
monotonicity constant, and use untwisted quantum cohomology.

\begin{corollary}
\label{cor:cubic-products}
For every $m\geq2$, the following hold:
\begingroup\renewcommand{\theenumi}{\alph{enumi}}
\renewcommand{\labelenumi}{\textup{(\theenumi)}}\begin{enumerate}
\item Every monotone Lagrangian torus in $X_m$ has nonconstant
superpotential and minimal Maslov number two.
\item $Q_0(X_m)$ is nonsemisimple.
\item The degrees of homogeneous quantum units are precisely the
multiples of four modulo $4m$.
\end{enumerate}\endgroup
\end{corollary}

\proof
By adjunction,
\[
    c(V_m)=\frac{(1+H)^{2m+3}}{1+3H},
    \qquad c_1(V_m)=2mH.
\]
By the Lefschetz hyperplane theorem, $H$ is primitive and $V_m$ is simply
connected. Therefore,
\[
    N_{V_m}=N_{\Gr(2,2m)}=N_{X_m}=2m.
\]

The quantum cohomology of $\Gr(2,2m)$ is split semisimple, with primitive
idempotents indexed by unordered pairs $\{x_1,x_2\}$ of distinct roots
of $x^{2m}=-q$. The grading automorphism acts on these pairs by
simultaneous multiplication by a primitive $2m$-th root of unity
$\zeta$. Since this action on individual roots is free, a pair has
stabilizer of order at most two. In particular, no pair is fixed by
$\sigma$ when $m\geq2$.

By the quantum K\"unneth isomorphism
\cite{BehrendProduct}, the primitive idempotents of
$\QH^*(X_m;\Lambda)$ are the products $e\otimes f$ of primitive
idempotents of the two factors. Since the minimal Chern numbers of the
factors agree, the grading automorphism acts diagonally. It therefore
has no fixed primitive idempotents on $\QH^*(X_m;\Lambda)$.
By Theorem~\ref{thm:maslov-degree-one}, this proves (a).

For (b), the Lefschetz hyperplane theorem and the Euler characteristic
computed from $c(V_m)$ give
\[
    \dim_\C H^{2m+1}(V_m;\C)=\frac{2^{2m+3}-2}{3}>0.
\]
Quantum multiplication by $c_1(V_m)$ annihilates this group: the
classical target degree $2m+3$ has vanishing odd cohomology, and every
positive quantum correction has degree at most
$2m+3-4m=3-2m<0$. Hence $Q_0(V_m)$ contains non-zero odd classes,
each of which generates a non-zero square-zero ideal by graded
commutativity. Thus $Q_0(V_m)$ is nonsemisimple.

On the Grassmannian side, an antipodal pair $\{x,-x\}$ determines a
field factor in $Q_0(\Gr(2,2m))$, since the corresponding eigenvalue of
quantum multiplication by $c_1$ is proportional to $x+(-x)=0$.
The tensor product of this field factor with $Q_0(V_m)$ is a direct
factor of $Q_0(X_m)$, so $Q_0(X_m)$ is nonsemisimple.

Finally, the even quantum cohomology of $V_m$ is generated by the
hyperplane class.
Indeed, its quantum powers have the ordinary powers of $H$ as their leading terms, so they span the even quantum cohomology. Since $H$ is nilpotent on $Q_0(V_m)$, the latter has
a unique primitive idempotent $f_0$, which is therefore fixed by
$\sigma$. For an antipodal pair $\{x,-x\}$, the idempotent
\[
    e=e_{\{x,-x\}}\otimes f_0
\]
is fixed by $\sigma^m$, since $\zeta^m=-1$.
As every stabilizer in the Grassmannian has order at most two, the
same holds in $X_m$, and $s(e)=2$.
By Lemma~\ref{lem:orbit-units}, a homogeneous quantum unit of degree $b$
therefore satisfies $4\mid b$.
Conversely, if $4\mid b$, then $2s(O)\mid b$ for every orbit $O$.
By the same lemma, each orbit summand admits a homogeneous unit $u_O$
of degree $b$. Their sum $u=\sum_O u_O$ is a homogeneous quantum unit of degree $b$, with inverse
$\sum_O u_O^{-1}$. This proves (c).
\proofend

The first member of this family is $X_2\cong Q^4\times V_2$, where
$V_2\subset\C\P^6$ is a smooth cubic fivefold. These examples show
that the absence of primitive idempotents fixed by $\sigma$ gives a
criterion beyond both the semisimplicity of $Q_0$ and the existence
of a degree-two quantum unit.

\section{Field summands of the Fukaya category}
\label{sec:categories}

We now pass from the Floer cohomology of
individual branes to the structure of the
Fukaya category.

We first use the Cardy relation to classify
the non-zero Fukaya summands corresponding
to field factors of quantum cohomology.
We then combine this classification with Maslov
equivariance, and show that a single Lagrangian
split-generates the summands of an entire grading
orbit. As an application, we determine the
curvature-zero summand of $\Gr(2,2m)$.

\subsection{Structure of field summands}
\label{subsec:ainfty-morita}
We show that the Fukaya summand associated to
a field factor, if non-zero, is determined up
to equivalence by the parity of $\dim_\C X$.
The argument combines the simplicity of the
Floer algebra established in
Corollary~\ref{cor:field-factor-rigidity} with the
split-generation criterion and the formality
of simple superalgebras.

We first observe that every non-zero object
of such a summand split-generates it.

\begin{lemma}
\label{lem:field}
Let $e$ be a field factor. Then every non-zero object $K$ of $eD^\pi\Fuk(X)$
split-generates $eD^\pi\Fuk(X)$. In particular, any two non-zero objects of this summand have
non-zero Floer cohomology.
\end{lemma}

\proof
Let $\mathcal G=\langle K\rangle$. Since $e\QH^*(X;\Lambda)=\Lambda e$, the restricted closed--open
map is injective as soon as $\CO_{\mathcal G}(e)\neq0$. This holds, since
\[
\operatorname{ev}_K\CO_{\mathcal G}(e)=\CO^0_K(e)=\one_K\neq0.
\]
By Proposition~\ref{prop:generation}, $K$ split-generates $eD^\pi\Fuk(X)$.

For the second statement, let $K'$ be another non-zero object, and assume that
$\HF^*(K,K')=0$. Then the cohomological functor $\HF^*(-,K')$ vanishes on the split closure
of $K$, which contains $K'$. This contradicts $\one_{K'}\neq0$.
\proofend

We now explain how to pass from the Floer cohomology of a Lagrangian to a description of the
summand of the Fukaya category which it generates. The main point is that, over $\Lambda$, a
semisimple cohomology algebra forces the $A_\infty$-endomorphism algebra to be formal, so
that the summand is equivalent to perfect modules over an ordinary superalgebra. In this
subsection, $A_\infty$-algebras and categories are $\Z/2$-graded and strictly unital, and we
use cohomological conventions, so that $\mu^k$ has degree $2-k$. For an $A_\infty$-algebra
$A$, we denote by $\Perf(A)$ the split-closed triangulated category of perfect right
$A_\infty$-modules, that is, the idempotent completion of the triangulated category generated
by the free module $A$.

Recall that if an object $L$ split-generates
$D^\pi\mathcal C$, then the $A_\infty$-Yoneda
embedding induces an equivalence
\[
    D^\pi\mathcal C\simeq\Perf(A_L),
    \qquad A_L:=\hom_{\mathcal C}(L,L).
\]
An $A_\infty$-algebra $A$ is called \emph{formal} if it is $A_\infty$-quasi-isomorphic to its
cohomology algebra $H(A)$, equipped with the induced product and with all higher operations
equal to zero. In particular, if $A_L$ is formal, then
\[
    D^\pi\mathcal C\simeq\Perf(H^*(A_L)).
\]
The obstructions to formality lie in Hochschild
cohomology, and they vanish for semisimple algebras.

\begin{lemma}
\label{lem:sep-formal}
Let $A$ be a finite-dimensional $\Z/2$-graded $\Lambda$-algebra whose underlying ungraded
algebra is semisimple.
\begingroup\renewcommand{\theenumi}{\alph{enumi}}
\renewcommand{\labelenumi}{\textup{(\theenumi)}}\begin{enumerate}
\item $A$ is projective as a graded $A$-bimodule. Hence the graded Hochschild cohomology groups
$\HH^k(A,M)$ vanish in every positive
Hochschild degree $k$ and every graded bimodule $M$.
\item Every strictly unital minimal $A_\infty$-structure on $A$ inducing its
  product is $A_\infty$-isomorphic to $A$. Thus $A$ is intrinsically formal in
  the $\Z/2$-graded sense. In particular, every strictly unital $A_\infty$-algebra with
  cohomology algebra $A$ is formal.
\item There are $p,p'\ge0$ with
  \[  \Perf(A)\simeq\Perf(\Lambda)^{\oplus p}\oplus\Perf(\Cl_1)^{\oplus p'} ,
  \]
  where $p+p'$ is the number of simple graded factors of $A$. In particular,
\[
\Perf(\Cl_n)\simeq 
\begin{cases}
    \Perf(\Lambda), \qquad n \textnormal{ even}\\
    \Perf(\Cl_1), \qquad n \textnormal{ odd.}
\end{cases}
\]
\end{enumerate}\endgroup
\end{lemma}

\proof

The statements (a) and (b) are standard. For completeness, we recall the argument.

(a) Since $A$ is semisimple and $\Lambda$ has characteristic zero, $A$ is separable, that is, the multiplication map $A\otimes A^{\mathrm{op}}\to A$ admits a section $s$ as a map of $A$-bimodules. If
$s$ does not respect the grading, we can replace it by
$\tfrac12\bigl(s+(\gamma\otimes\gamma)\,s\,\gamma\bigr)$, where $\gamma$ is the parity automorphism of
$A$. This shows that $A$ is a direct summand of a free graded bimodule, i.e.\ projective. The
vanishing of $\mathrm{HH}^k(A,M)$ for $k>0$ follows.

(b) Let $(\mu^k)_{k\geq2}$ be a strictly unital minimal $A_\infty$-structure on $A$, where $\mu^2$ is the
given product. We remove the higher products inductively. Assume that $\mu^i=0$ for
all $3\leq i<k$. Then the $A_\infty$-equations imply that $\mu^k$ is a Hochschild cocycle, which is
normalized by strict unitality. By (a), it is the coboundary of a normalized cochain $\varphi$ with
$k-1$ inputs. Up to a sign, $\varphi$ defines a formal change of coordinates, which is strictly unital,
does not affect $\mu^i$ for $i<k$ and kills $\mu^k$. We can now repeat the argument with $k+1$. Since only
finitely many of these changes of coordinates contribute in every given arity, their infinite composition is well-defined; see \cite[Section~(3a)]{Seidel08}.

(c) Since $\Lambda$ is algebraically closed, a simple superalgebra over $\Lambda$ is either a matrix
superalgebra $M_{p|q}(\Lambda)$ or $M_m(\Lambda)\otimes\Cl_1$~\cite{Wall64}, and by Morita theory,
these are Morita equivalent to $\Lambda$ and $\Cl_1$, respectively. For the last claim, note that
$\Cl_2\cong M_{1|1}(\Lambda)$ and $\Cl_{m+2}\cong\Cl_m\widehat\otimes\Cl_2$.
\proofend

\begin{theorem}
\label{thm:field-rigidity}
Let $X$ be a closed monotone symplectic manifold
of dimension $2n$, and let $e$ be a field
factor of $\QH^*(X;\Lambda)$. If a brane $K$ detects $e$, then the algebra
\[
    A_e:=\CO_K^0(e)\HF^*(K,K)
\]
is a simple superalgebra, of matrix type if
$n$ is even and of queer type if $n$ is odd.

In particular, either $eD^\pi\Fuk(X)=0$, or
there is a $\Z/2$-graded $\Lambda$-linear
equivalence
\[
    eD^\pi\Fuk(X)\simeq\Perf(\Cl_n).
\]
Moreover, the cohomological endomorphism algebra
of every non-zero object of this summand is a
simple superalgebra, and its $A_\infty$-
endomorphism algebra is formal.
\end{theorem}

\proof
By Corollary~\ref{cor:field-factor-rigidity}, the algebra
$A_e$ is a simple superalgebra.
Since $A_e$ is a direct factor of the Floer
algebra, its complementary factor is orthogonal
to it with respect to the Floer pairing.
Therefore, the restriction of the pairing
to $A_e$ is nondegenerate, and the restriction
of the Floer trace is non-zero.

On a matrix superalgebra, every graded cyclic
trace is proportional to the supertrace, which
is even. On a queer superalgebra
$M_r(\Lambda)\otimes\Cl_1$, writing $u$ for the
odd Clifford generator, graded cyclicity forces
the trace to vanish on the even part and to
be proportional to the ordinary matrix trace
on $M_r(\Lambda)u$.
Since the Floer trace has parity $n$,
$A_e$ has matrix type if $n$ is even and
queer type if $n$ is odd.

If $eD^\pi\Fuk(X)\neq0$, then some brane $K$
detects $e$. Indeed, $D^\pi\Fuk(X)$ is split-generated
by geometric branes, so $K^e\neq0$ for some brane $K$.
By Lemma~\ref{lem:field}, $K^e$ split-generates
$eD^\pi\Fuk(X)$.
Its cohomological endomorphism algebra is $A_e$,
so Lemma~\ref{lem:sep-formal} and Morita theory
give
\[
    eD^\pi\Fuk(X)
    \simeq\Perf(A_e)
    \simeq\Perf(\Cl_n).
\]
For the last statement, recall that $\mathrm{Cl}_n$ is graded semisimple. Therefore, every perfect module over it is quasi-isomorphic to its cohomology, which is a finite direct sum of shifts of the
simple module. If the module is nonzero, then its endomorphism algebra is a graded matrix algebra
over $\Lambda$ or over $\Cl_1$. This is a simple superalgebra, and formality follows from \cref{lem:sep-formal}(b).
\proofend

\subsection{Orbits of field summands}
\label{subsec:orbit-summands}

We now combine the classification of field
summands with Maslov equivariance. This allows
us to construct split-generators for all the
summands in a grading orbit from a single
Lagrangian, by twisting its local system.

\begin{corollary}\label{cor:orbit-generation}
Assume $N_X\geq2$. Let $K=(L,\rho)$ be a brane detecting a field factor
$e$, and set $K_j=(L,\rho\chi_L^j)$ for $j\in\Z$.
Then $K_j$ detects the field factor $\sigma^{-j}(e)$,
and $K_j^{\sigma^{-j}(e)}$ split-generates
\[
    \sigma^{-j}(e)D^\pi\Fuk(X)\simeq\Perf(\Cl_n).
\]
Therefore, the split-closed span of the finitely many $K_j$ contains all these summands.
\end{corollary}

\proof
By Theorem~\ref{prop:equivariance}(c),
\[
    \mathcal D(K_j)=\sigma^{-j}\mathcal D(K).
\]
In particular, $K_j$ detects $\sigma^{-j}(e)$,
and the first claim follows from
Lemma~\ref{lem:field} and Theorem~\ref{thm:field-rigidity}.
The second follows since $\chi_L$ has finite order.
\proofend

For complex projective space, an analogous generation result using Novikov monodromy is obtained by Fukaya \cite[Theorem~7.15(3)]{FukayaGalois26}. The preceding corollary applies to each orbit of field factors separately, and we do not need semisimplicity.

For Lagrangians with large minimal Maslov
number, no twisting is needed: a single
brane split-generates all the summands in
its detected orbit.

\begin{corollary}\label{cor:large-maslov-generation}
Let $K$ satisfy the hypotheses of Theorem~\ref{thm:gradable}
with $n$ even, and let $O$ be its detected
$\sigma$-orbit, of stabilizer order $s$. Then $K$
split-generates
\[
    \bigoplus_{e\in O}eD^\pi\Fuk(X)
    \simeq\Perf(\Lambda)^{\oplus N_X/s}.
\]
\end{corollary}

\proof
By Theorem~\ref{thm:gradable}(b), $\mathcal D(K)=O$
consists of $N_X/s$ field factors, and
\[
    K \cong\bigoplus_{e\in O}K^e,
    \qquad \HF^*(K^e,K^e)\cong\Lambda.
\]
By Lemma~\ref{lem:field}, each $K^e$ split-generates
the corresponding summand. Its endomorphism
algebra is formal by Lemma~\ref{lem:sep-formal},
so the Yoneda embedding gives
\[
    eD^\pi\Fuk(X)\simeq\Perf(\Lambda).
\]
Taking the direct sum over $e\in O$ proves
the claim.
\proofend

We now apply this to Grassmannians of planes, where
the zero sector is invisible to monotone tori.

\begin{corollary}\label{cor:Gr-zero}
Let $m\geq2$. The Lagrangian $\H\P^{m-1}\subset\Gr(2,2m)$
split-generates the curvature-zero summand of the
Fukaya category, and
\[
    D^\pi\Fuk(\Gr(2,2m))_0\simeq\Perf(\Lambda)^{\oplus m}.
\]
No brane supported on a monotone Lagrangian torus
has a non-zero component in this summand.
\end{corollary}

\proof
As recalled in the proof of
Corollary~\ref{cor:cubic-products}, the primitive
idempotents of $\QH^*(\Gr(2,2m);\Lambda)$ are indexed by
unordered pairs $\{x_1,x_2\}$ of distinct roots
of $x^{2m}=-q$. The corresponding eigenvalue
of $c_1(\Gr(2,2m))$ is $2m(x_1+x_2)$.
Thus $Q_0(\Gr(2,2m))$ consists of the $m$ field factors
indexed by antipodal pairs $\{x,-x\}$.
Under the grading automorphism, these form
a single orbit with stabilizer of order two.

Now let $K$ be a brane supported on $\mathbb{HP}^{m-1}$. Recall from Remark~\ref{rem:hopf-examples} that
$\mathbb{HP}^{m-1}$ has minimal Maslov number $4m$. Since its dimension is $4m-4$, Lemma~\ref{lem:filtered-generation}(b) implies that $K$ is wide. In particular, it is
nonzero. All the factors of $Q_0(\mathrm{Gr}(2,2m))$ are fields, so Theorem~\ref{thm:gradable}
applies to $K$, and it follows that $K$ detects a full $\sigma$-orbit of them. Since there is only one such
orbit, $K$ detects all of the $m$ factors. The first claim now follows from Corollary~\ref{cor:large-maslov-generation}.

Moreover, by Corollary~\ref{cor:degree-one-rigidity}, monotone tori only detect field factors with trivial stabilizer. Since the
factors of $Q_0(\mathrm{Gr}(2,2m))$ have stabilizer of order two, no monotone torus detects them.
\proofend

More precisely, the equivalence in
Corollary~\ref{cor:Gr-zero} can be chosen so that the
brane supported on $\H\P^{m-1}$ corresponds to
$(\Lambda,\ldots,\Lambda)$, the direct sum of
the rank-one generators of the $m$ factors.
This follows from the identification
$\HF^*(K^e,K^e)\cong\Lambda$ in
Theorem~\ref{thm:gradable}(b).

For $m=2$, the Grassmannian $\Gr(2,4)$ is the quadric $Q^4$, and the split-generation and categorical equivalence above recover Smith's description of the zero summand \cite[\S5.4]{SmithProlegomenon}.

\subsection{Homological mirror symmetry for $\Gr(2,2m)$}
\label{subsec:Gr-HMS}

Castronovo--Gorsky--Simental--Speyer prove
homological mirror symmetry for $\Gr(2,n)$
when $n$ is odd \cite[Theorem~7.2]{CGSS}.
Their argument relies on two facts: the spectrum
of quantum multiplication by $c_1$ is simple,
and every critical point of the mirror
superpotential lies in a cluster chart.

For $\Gr(2,2m)$, both properties fail precisely
at the eigenvalue zero. We show that the
remaining summand is accounted for by the
quaternionic projective space of
Corollary~\ref{cor:Gr-zero}, extending their
result to even Grassmannians.
For $m\geq3$, the Grassmannian $\Gr(2,2m)$ is not a complete
intersection in projective space, so it is not covered by Sheridan's
work on Fano hypersurfaces \cite{She16}. Indeed, by the Lefschetz
hyperplane theorem, a smooth complete intersection of dimension $d>4$
has $b_4=1$, whereas $b_4(\Gr(2,2m))=2$, with basis
$\sigma_2,\sigma_{11}$ in degree four.

We first fix the normalization of the mirror. This works more generally for
$X=\mathrm{Gr}(2,N)$ for any $N\geq3$. Let $(Y_{\mathbb{C}},W_1)$ be the Landau--Ginzburg mirror of
Marsh--Rietsch \cite{MarshRietsch20}, where we have set the quantum parameter to be equal to one. Denote by $A$ the
symplectic area of a disk of Maslov index two and set $t:=T^A$. Since $N_X=N$, a line in $X$ has area $NA$, and thus the quantum parameter of $X$ is $q=t^N$. The mirror we consider is
\[
W:=tW_1\colon Y\longrightarrow\mathbb{A}^1_\Lambda,\qquad Y:=Y_{\mathbb{C}}\times_{\mathbb{C}}\Lambda.
\]
We check that this is the correct choice, in the sense that the Jacobian ring of $W$ is isomorphic to
$\mathrm{QH}^*(X;\Lambda)$ and that $W$ corresponds to $c_1(X)$ under this isomorphism. For $W_1$ and the
quantum cohomology ring at $q=1$, see \cite{MarshRietsch20}. To pass from $q=1$ to $q=t^N$, we
multiply every Schubert class of degree $2r$ by $t^r$. This defines a $\Lambda$-linear map from
$\mathrm{QH}^*(X;\Lambda)$ to the quantum cohomology ring at $q=1$ with coefficients in $\Lambda$. In
fact, it is a ring isomorphism: in a quantum product of Schubert classes, the terms containing $q^d$ have
their classical degree lowered by $2Nd$, and this is exactly compensated by $q^d=t^{Nd}$. Since $c_1(X)$
is mapped to $t\,c_1(X)$, it corresponds to $tW_1=W$.

Finally, we recall how the critical points in a cluster chart give rise to branes. Let $L\subset X$ be the
monotone torus corresponding to a cluster chart of $Y$. By \cite{NU20,Cas23}, its normalized superpotential
$W_L$ is the restriction of $W_1$ to this chart. This means that the coordinates of a critical point of
$W_1$ in this chart define a local system $\rho$ on $L$ which is a critical point of $W_L$. By~\cref{prop:wide-support}(a), the brane $(L,\rho)$ is nonzero and its curvature is equal to $tW_L(\rho)$,
which is the corresponding critical value of $W$.

From now on, we again restrict to the case $N=2m$.

Since $\QH^*(\Gr(2,2m);\Lambda)$ is semisimple of
dimension $\binom{2m}{2}$, the potential has
$\binom{2m}{2}$ critical points, all nondegenerate,
and the critical value at the point corresponding to
a primitive idempotent $e$ is the eigenvalue of
$c_1(\Gr(2,2m))$ on $e$.

\begin{lemma}\label{lem:Gr-simple}
Every non-zero eigenvalue of quantum
multiplication by $c_1$ on
$\QH^*(\Gr(2,n);\Lambda)$ is simple.
The eigenvalue zero occurs if and only if
$n$ is even, in which case its multiplicity
is $n/2$.
\end{lemma}

\proof
Write $\zeta:=e^{2\pi i/n}$ and fix a root $x_0$ of
$x^n=-q$, so that the roots are $\zeta^jx_0$.
As in the proof of Corollary~\ref{cor:cubic-products}, the
primitive idempotents are indexed by unordered pairs
of distinct roots. Since $c_1(\Gr(2,n))=n\sigma_1$, it acts on
the idempotent of the pair $\{\zeta^ax_0,\zeta^bx_0\}$
by $nx_0(\zeta^a+\zeta^b)$.

Since quantum cohomology is
split semisimple, it suffices to show that a non-zero
sum $s=\zeta^a+\zeta^b$ of two distinct roots of unity
determines the pair $\{\zeta^a,\zeta^b\}$.

The points $\zeta^a$ and $\zeta^b$ lie on the unit
circle, and their midpoint is $s/2$. Since
$|\zeta^a|=|\zeta^b|$, the chord joining them is
perpendicular to $s$. Hence $\{\zeta^a,\zeta^b\}$ is
the intersection of the unit circle with the line
through $s/2$ perpendicular to $s$.

Finally, $\zeta^a+\zeta^b=0$ if and only if
$\zeta^b=-\zeta^a$. This requires $-1$ to be an $n$th
root of unity, that is, $n$ to be even. In that case,
the pairs with eigenvalue zero are the $n/2$ antipodal
pairs $\{\zeta^ax_0,-\zeta^ax_0\}$.%
\ifpaperfigures
\space Figure~\ref{fig:root-chords} illustrates both cases for $n=6$.%
\fi
\proofend

\ifpaperfigures
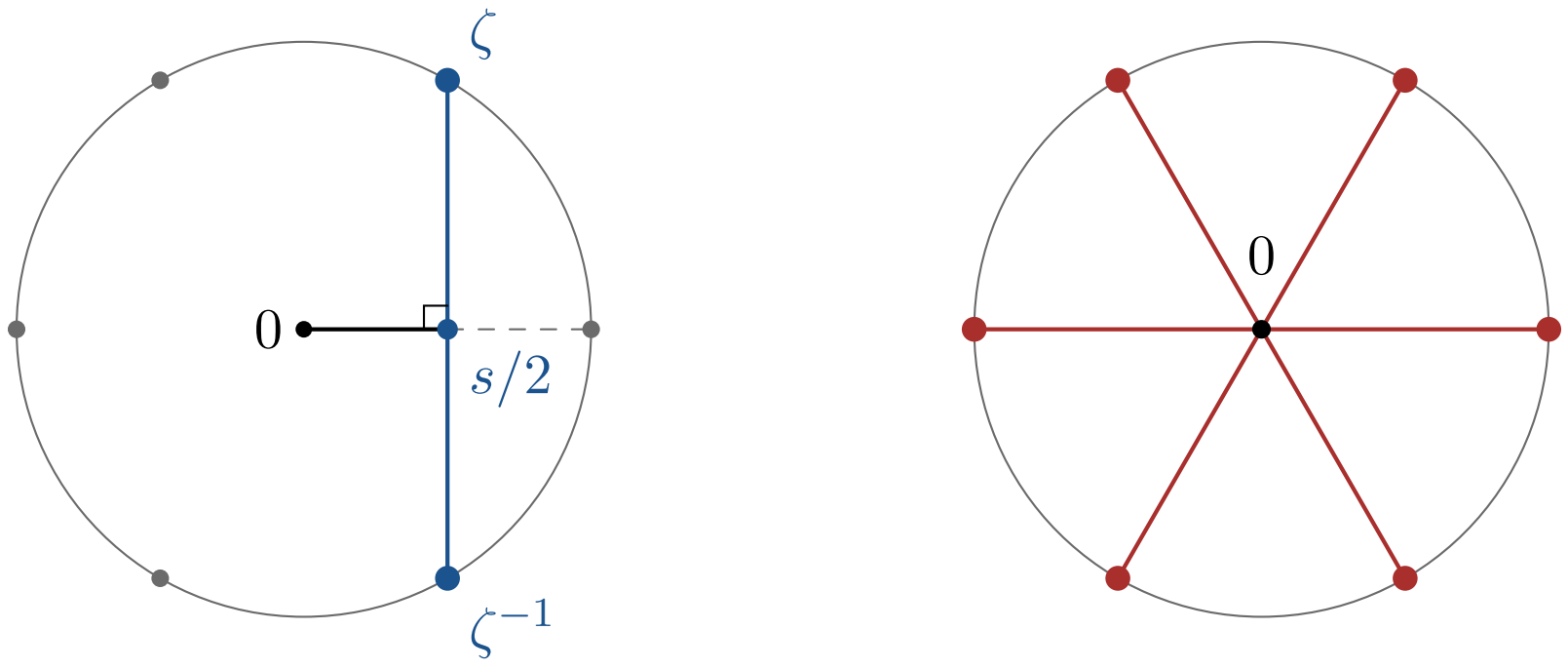
\begin{figure}[htbp]
\centering
\begin{tikzpicture}[font=\small,line cap=round]
  \foreach \offset in {0,6.5}{
    \begin{scope}[xshift=\offset cm]
      \draw[orbitline] (0,0) circle (1.95);
      \foreach \j in {0,60,...,300}
        \fill[orbitline] (\j:1.95) circle (1.7pt);
    \end{scope}
  }
  \draw[orbitline,dashed] (.975,0) -- (1.95,0);
  \draw[orbitblue,thick] (60:1.95) -- (-60:1.95);
  \draw (.815,0) -- (.815,.16) -- (.975,.16);
  \draw[thick] (0,0) -- (.975,0);
  \fill (0,0) circle (1.6pt) node[left] {$0$};
  \fill[orbitblue] (.975,0) circle (2pt) node[below right] {$s/2$};
  \fill[orbitblue] (60:1.95) circle (2.4pt) node[above right] {$\zeta$};
  \fill[orbitblue] (-60:1.95) circle (2.4pt) node[below right] {$\zeta^{-1}$};
  \begin{scope}[xshift=6.5cm]
    \foreach \j in {0,60,120}
      \draw[orbitred,thick] (\j:1.95) -- ({\j+180}:1.95);
    \foreach \j in {0,60,...,300}
      \fill[orbitred] (\j:1.95) circle (2.4pt);
    \fill (0,0) circle (1.8pt);
    \node at (0,.5) {$0$};
  \end{scope}
\end{tikzpicture}
\caption{Pairs of sixth roots of unity, with $\zeta=e^{2\pi i/6}$.
Left, the non-zero sum $s=\zeta+\zeta^{-1}$ determines a unique
chord with midpoint $s/2$. Right, all three diameters have midpoint
zero, giving the three pairs with eigenvalue zero for $\Gr(2,6)$.}
\label{fig:root-chords}
\end{figure}
\fi

In particular, the eigenvalue zero is the only
repeated eigenvalue, and its generalized eigenspace
is $Q_0(\Gr(2,2m))$.

\begin{lemma}
\label{lem:Gr-deep}
A critical point of $W$ lies in the deep locus of $Y$
if and only if its critical value is zero.
\end{lemma}

\proof
By the normalization above, it suffices to work at $q=1$. Indeed, $W=tW_1$ has the same critical points as $W_1$, and its critical values are those of $W_1$ multiplied by~$t$.

By the proof of \cite[Proposition~4.5]{Cas23}, the
critical point corresponding to a pair
$I=\{x_1,x_2\}$ of distinct roots of $x^{2m}=-1$ is
the point of the dual Grassmannian $\Gr(2m-2,2m)$
spanned by the Vandermonde vectors
\[
    v(\xi):=(1,\xi,\xi^2,\ldots,\xi^{2m-1}),
    \qquad \xi\in-I^c,
\]
where $I^c$ denotes the set of the remaining $2m-2$
roots. Since $2m$ is even, $-I^c$ consists of the
roots other than $-x_1$ and $-x_2$.

For two roots $\xi$ and $\xi'$, the product $\xi\xi'$
is a $2m$-th root of unity, so
\[
    \sum_{j=0}^{2m-1}(\xi\xi')^j=
    \begin{cases}
        2m, & \xi\xi'=1,\\
        0, & \text{otherwise}.
    \end{cases}
\]
Hence the orthogonal complement of this plane,
with respect to the standard bilinear pairing
on $\C^{2m}$, is spanned by $v(y_1)$ and $v(y_2)$,
where $y_i=-x_i^{-1}=-\bar x_i$.
Under the identification of $\Gr(2m-2,2m)$ with
$\Gr(2,2m)$ by orthogonal complements, possibly
composed with the sign change
$\operatorname{diag}((-1)^j)$ (cf.\ \cite[Lemma~3.8]{Karp19} for the signed identification), the critical point
is therefore represented by the matrix
\[
    \begin{pmatrix}
        1&y_1&y_1^2&\cdots&y_1^{2m-1}\\
        1&y_2&y_2^2&\cdots&y_2^{2m-1}
    \end{pmatrix},
\]
where $\{y_1,y_2\}$ is $\{-\bar x_1,-\bar x_2\}$ or
$\{\bar x_1,\bar x_2\}$. In either case, the pair
$\{y_1,y_2\}$ is antipodal if and only if
$\{x_1,x_2\}$ is.

By \cite[Remark~5.4]{CGSS}, a point of $Y$
lies in the deep locus if and only if the
odd-numbered columns of its representing
matrix are proportional, as are the
even-numbered columns.

For the matrix above, the first and third
columns are proportional if and only if
$y_1^2=y_2^2$, or equivalently $y_2=-y_1$.
Conversely, if $y_2=-y_1$, then alternate
columns are proportional. Thus the critical
point lies in the deep locus if and only if
the pair $\{x_1,x_2\}$ is antipodal, which
is equivalent to its critical value being zero.
\proofend

\begin{theorem}
\label{thm:Gr-HMS}
Let $m\geq2$. For every $\lambda\in\Lambda$, there is
a $\Z/2$-graded $\Lambda$-linear equivalence
\[
    D^\pi\Fuk(\Gr(2,2m))_\lambda
    \simeq D^\pi_{\mathrm{Sg}}(W^{-1}(\lambda)),
\]
where the right-hand side denotes the idempotent
completion of the category of singularities.
At each nonzero critical value $\lambda$, the left-hand side is
split-generated by a monotone Lagrangian torus with
a local system. For $\lambda=0$, it is split-generated
by $\H\P^{m-1}$. At all other values both categories vanish.
\end{theorem}

\proof
Since $\QH^*(\Gr(2,2m);\Lambda)$ is semisimple,
all critical points of $W$ are nondegenerate.
In particular, the number of critical points
with critical value $\lambda$ is exactly 
$d_\lambda:=\dim_\Lambda Q_\lambda(\Gr(2,2m))$.

Assume first that $\lambda\neq0$ is an
eigenvalue of $c_1$. By Lemma~\ref{lem:Gr-simple},
$d_\lambda=1$, and by Lemma~\ref{lem:Gr-deep},
the unique critical point with critical
value $\lambda$ lies in a cluster chart.
The construction in \cite[Section~7.6]{CGSS}
therefore gives a non-zero brane supported on
a monotone Lagrangian torus in the
$\lambda$-summand.
By Theorem~\ref{thm:field-rigidity}, this brane
split-generates the summand, and
\[
    D^\pi\Fuk(\Gr(2,2m))_\lambda\simeq\Perf(\Lambda).
\]

For $\lambda=0$, Corollary~\ref{cor:Gr-zero} shows
that the corresponding summand is
split-generated by $\H\P^{m-1}$ and is
equivalent to $\Perf(\Lambda)^{\oplus m}$. If $\lambda$ is not in the spectrum of quantum multiplication by $c_1(X)$, then $c_1(X)-\lambda\one_X$ is invertible, but its closed--open image vanishes on each object of curvature $\lambda$. Thus every such object is zero.
It follows that for every $\lambda\in\Lambda$,
\[
    D^\pi\Fuk(\Gr(2,2m))_\lambda
    \simeq\Perf(\Lambda)^{\oplus d_\lambda}.
\]
On the mirror side, the singularities of
$W^{-1}(\lambda)$ are precisely the
$d_\lambda$ nondegenerate critical points
with critical value $\lambda$.
If $d_\lambda=0$, the fibre is smooth or empty and its category of singularities vanishes. 

Now assume that $d_\lambda>0$. By Orlov's theorem \cite[Theorem 2.10]{Orlov11}, the
idempotent-completed category of singularities of $W^{-1}(\lambda)$ only depends on the formal completion
along the singular points. In particular, it splits into a direct sum with one summand for every singular
point. To compute these summands, we use the description in terms of matrix factorizations. Since $Y$ is smooth and affine, it follows from \cite[Theorem 3.9]{OrlovMF} that the category of singularities of
$W^{-1}(\lambda)$ is equivalent to the homotopy category of matrix factorizations of $W-\lambda$. This is
also what we use to define its $\mathbb{Z}/2$-graded enhancement. By the formal Morse lemma, $W-\lambda$
is a nondegenerate quadratic form in $\dim Y=4m-4$ variables on the completion at a critical point. It was
proved in \cite{Dyckerhoff11} that the matrix factorizations of such a form are split-generated by the stabilized
residue field and that the cohomology of its endomorphism algebra is $\mathrm{Cl}_{4m-4}$. Since this
algebra is formal by Lemma~\ref{lem:sep-formal}(b), every critical point contributes a summand
$\mathrm{Perf}(\mathrm{Cl}_{4m-4})\simeq\mathrm{Perf}(\Lambda)$, and we obtain
\[
D^\pi_{\mathrm{Sg}}(W^{-1}(\lambda))\simeq\mathrm{Perf}(\Lambda)^{\oplus d_\lambda}.
\]
\proofend

Therefore, the zero summand is different already on the symplectic side, and
not only because of the cluster charts.
Indeed, no monotone Lagrangian torus has a
non-zero component in the curvature-zero
summand. On the mirror side, the corresponding
critical points are precisely those in the
deep locus.

\end{document}